\documentclass[11pt, letterpaper, oneside,reqno]{amsart}

\usepackage{latexsym, amsmath, amssymb, amsfonts, amscd,bm}
\usepackage{amsthm}
\usepackage{t1enc}
\usepackage[mathscr]{eucal}
\usepackage{indentfirst}
\usepackage{graphicx, pb-diagram}
\usepackage{fancyhdr}
\usepackage{fancybox}
\usepackage{enumerate}

\usepackage[all]{xy}
\usepackage{hyperref}
\usepackage{tikz-cd}
\usepackage{mathtools}
\usepackage{blkarray}
\usepackage{url}
\usepackage{float}
\usepackage{bm}
\usepackage[makeroom]{cancel}
\usepackage{xcolor}
\usepackage{xfrac}
\usepackage{mdframed}

\theoremstyle{plain}
\newtheorem{thm}{Theorem}[section]

\newtheorem*{theorem*}{Theorem}
\newtheorem*{prop*}{Proposition}
\newtheorem{prop}[thm]{Proposition}

\newtheorem{lemma}[thm]{Lemma}
\newtheorem{cor}[thm]{Corollary}

\newtheoremstyle{underline}
{}        
{}              
{}              
{}    
{\large}              
{:}             
{1mm}         
{{\underline{\thmname{#1}\thmnumber{ #2}}}}  

\theoremstyle{underline}
\newtheorem*{claim*}{Claim}

\theoremstyle{definition}
\newtheorem{defi}[thm]{Definition}

\theoremstyle{remark}
\newtheorem{remark}[thm]{Remark}

\newtheorem*{ack}{Acknowledgements}

\newcommand\scalemath[2]{\scalebox{#1}{\mbox{\ensuremath{\displaystyle #2}}}}

\definecolor{forest}{rgb}{0,0.5,0}

\allowdisplaybreaks

\begin{document}
	
	\title{Remarks on $L_{\infty}[1]$-algebras of coisotropic submanifolds}

	\author{Stephane Geudens}
	\address{{\scriptsize Institute of Mathematics, Polish Academy of Sciences,  ul. Sniadeckich 8, 00-656 Warsaw, Poland}}
	\email{stephane\_geudens@hotmail.com}


	\begin{abstract}
	Let $C$ be a coisotropic submanifold of a symplectic manifold $(M,\omega)$. Upon choosing a distribution $G$ complementary to the characteristic foliation $\mathcal{F}$ of $C$, we get an $L_{\infty}[1]$-algebra $(\Omega^{\bullet}(\mathcal{F})[1],\{\lambda_k\})$ constructed by Cattaneo-Felder. In this note, we provide convenient formulas for the multibrackets of this $L_{\infty}[1]$-algebra. These formulas are then used to recover and refine in a systematic way some results that were obtained before, often via computations in local coordinates. We discuss the structure of the $L_{\infty}[1]$-algebra $(\Omega^{\bullet}(\mathcal{F})[1],\{\lambda_k\})$ for involutive complements $G$, we describe its Kuranishi map and check convergence of the Maurer-Cartan series. At last, we prove in an invariant way that the Cattaneo-Felder $L_{\infty}[1]$-algebra  coincides with another $L_{\infty}[1]$-algebra due to Oh-Park.
\end{abstract}

	\maketitle
	
	\setcounter{tocdepth}{1} 
	\tableofcontents
	
	\section*{Introduction}
	
	Lagrangian submanifolds are fundamental objects in symplectic geometry with a simple deformation theory. Given a Lagrangian submanifold $L\subset(M,\omega)$, Weinstein's Lagrangian neighborhood theorem \cite{lagr} states that one can identify a neighborhood of $L$ in $(M,\omega)$ with a neighborhood of the zero section in $(T^{*}L,\omega_{can})$. As a consequence, Lagrangian deformations of $L$ correspond with closed one-forms on $L$. In particular, the deformation problem is linear.
	
	This note is devoted to the class of coisotropic submanifolds, which includes in particular Lagrangian submanifolds. Coisotropic submanifolds show up naturally in various situations, for instance as constraints in mechanics or as zero level sets of moment maps. Compared to the Lagrangian case, the deformation theory of coisotropic submanifolds is significantly more complicated. Recall that a coisotropic submanifold $C\subset(M,\omega)$ carries a characteristic foliation $\mathcal{F}$, which plays an important role in the coisotropic deformation problem of $C$. Gotay's theorem \cite{gotay} provides an extension of Weinstein's Lagrangian neighborhood theorem, showing that one can identify a neighborhood of $C\subset(M,\omega)$ with a neighborhood $U$ of the zero section in $T^{*}\mathcal{F}$ endowed with a symplectic form $\Omega_{G}$. The latter is constructed out of a choice of distribution $G$ complementary to the characteristic foliation $\mathcal{F}$. In contrast to the Lagrangian case, coisotropic sections of $(U,\Omega_{G})$ are given by a highly non-linear equation, which is the Maurer-Cartan equation of a suitable $L_{\infty}[1]$-algebra. The latter was first constructed by Oh-Park \cite{oh-park}. A different description in terms of derived brackets was provided by Cattaneo-Felder \cite{cattaneo-felder}. Actually, it is far from trivial that both constructions yield the same $L_{\infty}[1]$-algebra. One aim of the present paper is to clarify this fact.
	
	\vspace{0.2cm}
	The bulk of this paper consists of a detailed study of the Cattaneo-Felder $L_{\infty}[1]$-algebra $(\Omega^{\bullet}(\mathcal{F})[1],\{\lambda_k\})$ of a coisotropic submanifold $C\subset(M,\omega)$. Its multibrackets are defined on the graded vector space $\Omega^{\bullet}(\mathcal{F})[1]$, which is the space of leafwise differential forms on the characteristic foliation $\mathcal{F}$ up to a degree shift. The definition of this $L_{\infty}[1]$-algebra relies on a choice of complement $G$ to the characteristic foliation $\mathcal{F}$, which yields the corresponding Gotay local model $(U,\Omega_G)$ as explained above. Explicitly, the $\lambda_k$ are given by the formula
	\[
	\hspace{3.5cm}\lambda_k(\xi_1\odot\cdots\odot\xi_k)=P\left([[\cdots[\Pi_G,\xi_1],\cdots,\xi_{k-1}],\xi_k]\right).
	\hspace{2.5cm}(\ast)
	\]
	Some explanation regarding this formula is in order. First, $\Pi_G:=-\Omega_{G}^{-1}$ is the Poisson structure corresponding with $\Omega_G$. Next, we view the sections $\xi_{i}\in\Gamma(\wedge^{\bullet}T^{*}\mathcal{F})$ as vertical, fiberwise constant multivector fields on $U\subset T^{*}\mathcal{F}$ and the bracket $[-,-]$ is the Schouten-Nijenhuis bracket of multivector fields. At last, we denote by $P:\mathfrak{X}^{\bullet}(U)\rightarrow\Gamma(\wedge^{\bullet}T^{*}\mathcal{F})$ the map which first restricts multivector fields to $C$ and then applies the vertical projection $\Gamma(\wedge^{\bullet}T(T^{*}\mathcal{F})|_{C})\rightarrow\Gamma(\wedge^{\bullet}T^{*}\mathcal{F})$ coming from the splitting $T(T^{*}\mathcal{F})|_{C}=TC\oplus T^{*}\mathcal{F}$.
	
	While conceptually elegant, one often has to resort to local coordinates when using this $L_{\infty}[1]$-algebra in practice, because its definition involves some implicit identifications. Moreover, note that the multibrackets $\lambda_k$ are expressed in terms of the geometry of the Poisson manifold $(U,\Pi_G)$. In turn, the latter is constructed out of $(C,\omega_C,G)$, i.e. the presymplectic manifold $(C,\omega_C)$ along with the complement $G$ to the characteristic foliation of $(C,\omega_C)$. One would expect that there is another description for the multibrackets in terms of the geometry of the triple $(C,\omega_C,G)$. In Thm.~\ref{thm:first-formulas}, we show that this is indeed the case.
	
	\vspace{0.2cm}
	\textbf{Theorem.} \emph{Let $C\subset(M,\omega)$ be a coisotropic submanifold with characteristic foliation $\mathcal{F}$. Pick a distribution $G$ complementary to $T\mathcal{F}$. The multibrackets of the resulting Cattaneo-Felder $L_{\infty}[1]$-algebra  $\big(\Omega^{\bullet}(\mathcal{F})[1],\{\lambda_k\}\big)$ can be described by the following formulas.}
	
	\emph{(1) The unary bracket is the leafwise de Rham differential up to sign, i.e.}
	\[
	\lambda_{1}(\xi)=-d_{\mathcal{F}}\xi.
	\]
	
	\emph{(2) The multibrackets of arity} $k\geq 2$ \emph{are given by}
	\[
	\lambda_{k}(\xi_1\odot\cdots\odot\xi_k)=(-1)^{k}\sum_{1\leq i < j \leq k} \left(e^{R_{Z}}\right)_{k}\big(d_{2,-1}\xi_1\odot\cdots\odot d_{1,0}\xi_i\odot \cdots\odot d_{1,0}\xi_j\odot \cdots\odot d_{2,-1}\xi_{k}\big).
	\]
	
	In the formula above, the bivector field $Z\in\Gamma(\wedge^{2}G)$ is defined inverting the presymplectic form $\omega_{C}$ on the distribution $G$. It gives rise to a degree zero coderivation $R_{Z}$ of the reduced symmetric coalgebra $\overline{S}(\Omega^{\bullet}(C)[2])$, which extends the second Koszul bracket
	\[
	\mathcal{K}(\iota_{Z})_{2}:S^{2}\big(\Omega^{\bullet}(C)[2]\big)\rightarrow\Omega^{\bullet}(C)[2]:\alpha\odot\beta\mapsto \iota_{Z}(\alpha\wedge\beta)-\iota_{Z}(\alpha)\wedge\beta-\alpha\wedge\iota_{Z}(\beta).
	\]
	The coderivation $R_{Z}$ exponentiates to a coalgebra automorphism $e^{R_Z}$ of $\overline{S}(\Omega^{\bullet}(C)[2])$, with Taylor coefficients $(e^{R_Z})_{k}$. We also used that the de Rham differential splits into a sum of components $d=d_{0,1}+d_{1,0}+d_{2,-1}$, which are bi-homogeneous with respect to the bi-grading
	\[
	\Omega^{k}(C)=\bigoplus_{u+v=k}\Gamma(\wedge^{u}G^{*}\otimes\wedge^{v}T^{*}\mathcal{F}).
	\]
	In Thm.~\ref{thm:second-formulas}, we also established a variation on the formulas above which separates terms depending on $d_{1,0}$ from terms depending on $d_{2,-1}$. Both sets of formulas are useful in practice because there are effective combinatorial identities describing the action of $(e^{R_Z})_{k}$ on arguments consisting of one-forms and two-forms, see Rem.~\ref{rem:first}. This fact allowed us to recover and refine in an invariant way several results concerning the $L_{\infty}[1]$-algebra $\big(\Omega^{\bullet}(\mathcal{F})[1],\{\lambda_k\}\big)$.
	
	\vspace{0.2cm}
	
	First, recall that the $L_{\infty}[1]$-algebra $\big(\Omega^{\bullet}(\mathcal{F})[1],\{\lambda_k\}\big)$depends on a choice of complement $G$ to the characteristic foliation $\mathcal{F}$. If $G$ is involutive, then the $L_{\infty}[1]$-algebra $\big(\Omega^{\bullet}(\mathcal{F})[1],\{\lambda_k\}\big)$ reduces to a dgL[1]a, meaning that the multibrackets $\lambda_k$ vanish for $k\geq 3$. This fact, which is not obvious from the original description $(\ast)$ for the multibrackets $\lambda_k$, was proved in \cite{equivalences} using coordinates. However, it is immediate if we use the Theorem above, see Cor.~\ref{cor:involutive}.
	
	Next, we address the Kuranishi map of the $L_{\infty}[1]$-algebra $\big(\Omega^{\bullet}(\mathcal{F})[1],\{\lambda_k\}\big)$. This is the map $\text{Kr}:H^{1}(\mathcal{F})\rightarrow H^{2}(\mathcal{F})$ induced in cohomology by the binary bracket $\lambda_2$. The Kuranishi map is of interest because it can be used to detect obstructed first order deformations of the coisotropic submanifold $C$. In \cite{fixed-fol}, an invariant formulation of the Kuranishi map was established via a lengthy ad-hoc computation describing the action of the binary bracket. We easily recover this result using the formulas from our Theorem, see Cor.~\ref{cor:Kur1} and Cor.~\ref{cor:Kur2}.
	
	We then proceed by studying convergence of the Maurer-Cartan series $MC(\alpha)$ associated with a small enough degree zero element $\alpha\in\Gamma(T^{*}\mathcal{F})$ of the $L_{\infty}[1]$-algebra $\big(\Omega^{\bullet}(\mathcal{F})[1],\{\lambda_k\}\big)$. In \cite{fiberwise}, one shows that $MC(\alpha)$ converges pointwise to $P\big((\phi^{\alpha})_{*}\Pi_G\big)$ provided that $\text{Graph}(-\alpha)$ is contained in the Gotay neighborhood $U$. Here $\phi^{\alpha}:T^{*}\mathcal{F}\rightarrow T^{*}\mathcal{F}$ is the translation by	$\alpha\in\Gamma(T^{*}\mathcal{F})$ and $P$ is the projection introduced in the formula $(\ast)$. This is done via an argument in coordinates. We use the Theorem above to prove a variation of this result, showing in a coordinate-free way that the Maurer-Cartan series $MC(\alpha)$ converges for small $\alpha\in\Gamma(T^{*}\mathcal{F})$. On one hand, our restriction on the size of $\alpha$ is more technical, as it involves the spectral radius of the endomorphisms $Z_{x}^{\sharp}(d_{2,-1}\alpha)_{x}^{\flat}:G_{x}\rightarrow G_{x}$. On the other hand, we obtain an explicit expression for the limit of the Maurer-Cartan series $MC(\alpha)$, see Cor.~\ref{cor:convergence}.
	
	At last, we consider another $L_{\infty}[1]$-algebra structure $\big(\Omega^{\bullet}(\mathcal{F})[1],\{\mu_k\}\big)$ which was attached to coisotropic submanifolds $C\subset(M,\omega)$ by Oh-Park \cite{oh-park}. See Def.~\ref{def:oh-park-one} and Def.~\ref{def:oh-park-two} for the precise definition of this $L_{\infty}[1]$-algebra.
	It is widely accepted that the Cattaneo-Felder $L_{\infty}[1]$-algebra $\big(\Omega^{\bullet}(\mathcal{F})[1],\{\lambda_k\}\big)$ and the Oh-Park $L_{\infty}[1]$-algebra $\big(\Omega^{\bullet}(\mathcal{F})[1],\{\mu_k\}\big)$ agree \cite{cattaneo-felder}, \cite{kieserman}, \cite{BFV},  \cite{fiberwise}, \cite{equivalences} but this is highly non-trivial and a proof is hard to find in the literature. The first ArXiv version of the paper \cite{jacobi} argues in Appendix D that these $L_{\infty}[1]$-algebras coincide, via an involved computation in local coordinates. However, that argument does not appear in the published version of \cite{jacobi}. Instead, in \cite[\S5 and Appendix B]{jacobi} a Cattaneo-Felder-like $L_{\infty}[1]$-algebra is assigned to certain coisotropic submanifolds in contact geometry and the authors show that its multibrackets can also be described by Oh-Park-like formulas. The proof in question is again an intricate computation in local coordinates. We use the Theorem above to prove in an invariant way that, given a coisotropic submanifold $C$ of a symplectic manifold $(M,\omega)$, the Cattaneo-Felder $L_{\infty}[1]$-algebra $(\Omega^{\bullet}(\mathcal{F})[1],\{\lambda_k\})$ coincides with the Oh-Park $L_{\infty}[1]$-algebra $(\Omega^{\bullet}(\mathcal{F})[1],\{\mu_k\})$, see Cor.~\ref{cor:agree}. We hope this invariant interpretation of the coordinate computations carried out before will provide more insight into why these $L_{\infty}[1]$-algebra structures agree. Along the way, we pay close attention to the sign conventions that are needed in order to make sure that these $L_{\infty}[1]$-algebras coincide.
	
	\vspace{0.2cm}
	This paper is organised as follows. Section~\ref{sec:one} collects some background information about coisotropic submanifolds and the Gotay normal form. Section~\ref{sec:two} is devoted to the Cattaneo-Felder $L_{\infty}[1]$-algebra $(\Omega^{\bullet}(\mathcal{F})[1],\{\lambda_k\})$ of a coisotropic submanifold. We prove the Theorem mentioned above and use it to study some aspects of the $L_{\infty}[1]$-algebra $(\Omega^{\bullet}(\mathcal{F})[1],\{\lambda_k\})$ as described in the previous paragraph. In Section~\ref{sec:three}, we establish that the Cattaneo-Felder $L_{\infty}[1]$-algebra and the Oh-Park $L_{\infty}[1]$-algebra of a coisotropic submanifold coincide. The Appendix contains some preliminaries about $L_{\infty}[1]$-algebras which are used throughout.

	\begin{ack}
	During the preparation of this article, the author was supported by the Institute of Mathematics of the Polish Academy of Sciences (IMPAN).
	\end{ack}
	
	\section{Background on coisotropic submanifolds}\label{sec:one}
	In this section, we collect some background information about coisotropic submanifolds in symplectic geometry. We will recall the definition, as well as Gotay's normal form around coisotropic submanifolds. We also set some notation that will be used throughout this note.
	
	\subsection{Coisotropic submanifolds}
	Given a submanifold $C$ of a symplectic manifold $(M,\omega)$, we recall what it means for $C$ to be coisotropic. The definition uses the symplectic orthogonal 
	\[
	TC^{\omega}:=\{v\in TM|_{C}:\ \omega(v,w)=0\ \ \forall w\in TC\}.
	\]
	\begin{defi}
	A submanifold $C\subset(M,\omega)$ is called coisotropic if $TC^{\omega}\subset TC$.
	\end{defi}
	
	Coisotropic submanifolds arise naturally in various situations. We list a few examples.
	
	\begin{enumerate}[i)]
		\item Lagrangian submanifolds $C^{n}\subset(M^{2n},\omega)$ are coisotropic.
		\item Hypersurfaces $C^{2n-1}\subset(M^{2n},\omega)$ are coisotropic.
		\item Let  $G\curvearrowright(M,\omega)$ be a Hamiltonian Lie group action with moment map $J:M\rightarrow\mathfrak{g}^{*}$. Assume that $0$ is a regular value of $J$. Then  $J^{-1}(0)\subset(M,\omega)$ is coisotropic.
	\end{enumerate}
	
	Coisotropic submanifolds can also be characterized in terms of the pullback $\omega_{C}\in\Omega^{2}(C)$ of $\omega\in\Omega^{2}(M)$ to the submanifold $C\subset(M,\omega)$. Indeed, we have the following \cite[Lemma~1.2]{fixed-fol}.
	
	\begin{lemma}
		Let $C^{k}\subset(M^{2n},\omega)$ be any submanifold. The following are equivalent:
		\begin{enumerate}[i)]
			\item $C^{k}\subset(M^{2n},\omega)$ is coisotropic.
			\item $\omega_{C}\in\Omega^{2}(C)$ has constant rank $2(k-n)$.
		\end{enumerate}
	\end{lemma}
	
	It follows that a coisotropic submanifold $C\subset(M,\omega)$ carries a presymplectic structure, namely the closed constant rank two-form $\omega_{C}\in\Omega^{2}(C)$. Since the distribution $\ker\omega_{C}=TC^{\omega}$ is involutive, it integrates to a foliation $\mathcal{F}$ which we call the characteristic foliation of $C$.
	
	\vspace{0.2cm}
	
	Below, we denote by $\big(\Omega^{\bullet}(\mathcal{F}),d_{\mathcal{F}}\big)$ the leafwise de Rham complex of the foliation $\mathcal{F}$. Here $\Omega^{\bullet}(\mathcal{F}):=\Gamma(\wedge^{\bullet}T^{*}\mathcal{F})$ is the space of leafwise differential forms and the leafwise de Rham differential $d_{\mathcal{F}}$ is defined by the usual Koszul formula
	\begin{align*}
		d_{\mathcal{F}}\alpha(V_0,\ldots,V_k)&=\sum_{i=0}^{k}(-1)^{i}V_i\big(\alpha(V_0,\ldots,V_{i-1},\widehat{V_i},V_{i+1},\ldots,V_k)\big)\\
		&\hspace{0.5cm}+\sum_{i<j}(-1)^{i+j}\alpha\big([V_i,V_j],V_0,\ldots,\widehat{V_i},\ldots,\widehat{V_j},\ldots,V_k\big).
	\end{align*}
	We get a chain map $r:\big(\Omega^{\bullet}(C),d\big)\rightarrow\big(\Omega^{\bullet}(\mathcal{F}),d_{\mathcal{F}}\big)$ which restricts forms to the leaves of $\mathcal{F}$.

	\subsection{The Gotay normal form}
	Assume that $C\subset(M,\omega)$ is a coisotropic submanifold with characteristic foliation $\mathcal{F}$. A result by Gotay \cite{gotay} provides a normal form for the symplectic structure $\omega$ near the coisotropic submanifold $C$. The local model lives on a neighborhood of the zero section of the vector bundle $p:T^{*}\mathcal{F}\rightarrow C$ and is defined as follows. Choose a distribution $G$ complementary to $T\mathcal{F}$, so that $TC=T\mathcal{F}\oplus G$. Let $j:T^{*}\mathcal{F}\hookrightarrow T^{*}C$ denote the induced inclusion. On the total space of $p:T^{*}\mathcal{F}\rightarrow C$ we can define the closed two-form
	\[
	\Omega_{G}:=p^{*}\omega_{C}+j^{*}\omega_{can},
	\]
	where $\omega_{C}\in\Omega^{2}(C)$ is the presymplectic form on $C$ and $\omega_{can}\in\Omega^{2}(T^{*}C)$ is the canonical symplectic form on the cotangent bundle $T^{*}C$. It turns out that $\Omega_{G}$ is non-degenerate at points of $C$, hence it is a symplectic form on a neighborhood $U$ of the zero section $C\subset T^{*}\mathcal{F}$. The pullback of $\Omega_G$ to $C$ coincides with $\omega_C$, so the zero section $C\subset(U,\Omega_G)$ is coisotropic.
	
	\begin{defi}
	The symplectic manifold $(U,\Omega_{G})$ is called the Gotay local model of the coisotropic submanifold $C\subset(M,\omega)$ associated with the choice of complement $G$.
	\end{defi}
	
	The local model $(U,\Omega_G)$ depends on the choice of complement $G$, but it turns out that different choices of complement lead to local models that are symplectomorphic around $C$, via a symplectomorphism which restricts to the identity on $C$. In fact, every symplectic manifold $(N,\Omega)$ in which $C$ is embedded coisotropically such that the pullback of $\Omega$ to $C$ is  $\omega_C$ looks like the local model $(U,\Omega_G)$ near $C$. This is the content of the following result \cite{gotay}.
	
	\begin{thm}
	If $C\subset(M,\omega)$ is a coisotropic submanifold, then a neighborhood of $C$ in $M$ is symplectomorphic with a neighborhood of $C$ in the Gotay local model $(U,\Omega_G)$. Moreover, this symplectomorphism can be chosen such that it restricts to the identity map along $C$.
	\end{thm}
	
We will look at the Gotay local model $(U,\Omega_G)$ using the Poisson geometry point of view. That is, rather than working with the symplectic form $\Omega_{G}\in\Omega^{2}(U)$, we will consider the associated Poisson structure $\Pi_G\in\mathfrak{X}^{2}(U)$. We introduce it here for future reference.

\begin{defi}
We denote by $\Pi_{G}\in\mathfrak{X}^{2}(U)$ the Poisson structure defined by $\Pi_{G}:=-\Omega_{G}^{-1}$.
\end{defi} 

Also the coisotropic submanifold $C\subset(U,\Omega_G)$ carries a distinguished bivector field which, however, is not Poisson in general. It is defined inverting the presymplectic form $\omega_C$ on the distribution $G$ complementary to $T\mathcal{F}=\ker\omega_C$. This bivector field is key in what follows.

\begin{defi}\label{def:Z}
We let $Z\in\Gamma(\wedge^{2}G)$ be the bivector field on $C$ defined by $Z^{\sharp}:=-\big(\omega_C|_{G}^{\flat}\big)^{-1}$.
\end{defi}

One would expect that the bivector fields  $\Pi_{G}\in\mathfrak{X}^{2}(U)$ and $Z\in\Gamma(\wedge^{2}G)$ are related. To explain that this is indeed the case, first recall that we have a direct sum
\[
T(T^{*}\mathcal{F})|_{C}=TC\oplus T^{*}\mathcal{F}=(T\mathcal{F}\oplus G)\oplus T^{*}\mathcal{F}.
\]
The proof of \cite[Prop.~4.12]{fixed-fol} describes how the restriction $\Pi_{G}|_{C}$ decomposes with respect to this direct sum. It turns out that
\begin{equation}\label{eq:Pi-Z}
\Pi_{G}|_{C}=Z+\Pi_{mix}\in\Gamma(\wedge^{2}G)\oplus\Gamma(T\mathcal{F}\otimes T^{*}\mathcal{F}).
\end{equation}
In particular, we have that $p_{*}(\Pi_{G}|_{C})=Z$. Nevertheless, the bivector field $\Pi_G\in\mathfrak{X}^{2}(U)$ is not projectable under $p:U\rightarrow C$ in general. This happens exactly when the complement $G$ is involutive, in which case the bivector field $Z\in\Gamma(\wedge^{2}G)$ is Poisson \cite[Lemma~1.19]{coiso-presI}. 

The proof of this fact relies on the use of a suitable partial Ehresmann connection for $p:(U,\Omega_G)\rightarrow C$, which was considered in \cite[\S 6]{oh-park} and \cite[\S 5.2]{equivalences}. We now introduce this object, which will be used later on. The following result is \cite[Rem.~5.6 and Lemma~5.7]{equivalences}.
	
\begin{lemma}\label{lem:ehresmann}
Let $C\subset(M,\omega)$ be a coisotropic submanifold with characteristic foliation $\mathcal{F}$. Pick a complement $G$ to  $T\mathcal{F}$ and let $p:(U,\Omega_G)\rightarrow C$ be the associated Gotay local model. Then the subbundle
\begin{equation}\label{eq:ehresmann}
	G^{\sharp}:=\big((dp)^{-1}(T\mathcal{F})\big)^{\Omega_G}\subset TU
\end{equation}
is a partial Ehresmann connection. This means that it projects isomorphically onto $G$ via
\[
d_{x}p:G_{x}^{\sharp}\overset{\sim}{\longrightarrow}G_{p(x)}
\]
for all $x\in U$. In particular, we obtain a direct sum decomposition $TU=G^{\sharp}\oplus(dp)^{-1}(T\mathcal{F})$.
\end{lemma}

\section{Formulas for the Cattaneo-Felder $L_{\infty}[1]$-algebra structure}\label{sec:two}

This section recalls a construction by Cattaneo-Felder \cite{cattaneo-felder} which assigns to a coisotropic submanifold $C\subset(M,\omega)$ an $L_{\infty}[1]$-algebra $\big(\Omega^{\bullet}(\mathcal{F})[1],\{\lambda_k\}\big)$ governing the coisotropic deformation problem of $C$. While conceptually elegant, this $L_{\infty}[1]$-algebra can be hard to use in practice because its multibrackets are defined in a rather non-explicit way. We will provide alternative formulas for these multibrackets, which are more user-friendly. We then use these formulas to recover and refine in a systematic way some properties of  $\big(\Omega^{\bullet}(\mathcal{F})[1],\{\lambda_k\}\big)$ which were obtained before in ad hoc ways, often via coordinate computations.

\subsection{The Cattaneo-Felder $L_{\infty}[1]$-algebra}
We recall a construction due to Cattaneo and Felder \cite{cattaneo-felder}, which attaches an $L_{\infty}[1]$-algebra to a coisotropic submanifold $C\subset(M,\omega)$. 

Let $(U,\Pi_{G})$ be the Gotay local model of $C\subset(M,\omega)$ associated with some choice of complement $G$ to the characteristic foliation $\mathcal{F}$. We will denote by $P:\mathfrak{X}^{\bullet}(U)\rightarrow\Gamma(\wedge^{\bullet}T^{*}\mathcal{F})$ the map which first restricts multivector fields to $C$ and then applies the vertical projection $\Gamma(\wedge^{\bullet}T(T^{*}\mathcal{F})|_{C})\rightarrow\Gamma(\wedge^{\bullet}T^{*}\mathcal{F})$ coming from the splitting $T(T^{*}\mathcal{F})|_{C}=TC\oplus T^{*}\mathcal{F}$.

\begin{prop}\label{prop:cattaneo-felder}
	Let $C\subset(M,\omega)$ be coisotropic with Gotay local model $(U,\Pi_G)$. Then the graded vector space $\Gamma(\wedge^{\bullet}T^{*}\mathcal{F})[1]$ acquires an $L_{\infty}[1]$-algebra structure with multibrackets
	\begin{equation}\label{eq:multibrackets}
	\lambda_k(\xi_1\odot\cdots\odot\xi_k)=P\left([[\cdots[\Pi_G,\xi_1],\cdots,\xi_{k-1}],\xi_k]\right).
	\end{equation}
	Here we consider the sections $\xi_i\in\Gamma(\wedge^{\bullet}T^{*}\mathcal{F})$ as vertical, fiberwise constant multivector fields on $U\subset T^{*}\mathcal{F}$ and the bracket $[-,-]$ is the Schouten-Nijenhuis bracket of multivector fields.
\end{prop}
	
This $L_{\infty}[1]$-algebra depends on the choice of complement $G$, but a result by Cattaneo and Sch\"{a}tz \cite{cattaneo-schatz} implies that different choices of complement lead to isomorphic $L_{\infty}[1]$-algebras. 

The geometric meaning of the $L_{\infty}[1]$-algebra $\big(\Omega^{\bullet}(\mathcal{F})[1],\{\lambda_k\}\big)$ was discussed by Sch\"{a}tz and Zambon in \cite{fiberwise}, who showed that $\big(\Omega^{\bullet}(\mathcal{F})[1],\{\lambda_k\}\big)$ governs the deformation problem of the coisotropic submanifold $C\subset(M,\omega)$. Before stating their result, let us recall that the Maurer-Cartan series of $\alpha\in\Gamma(T^{*}\mathcal{F})$ is given by the infinite sum
\[
MC(\alpha):=\sum_{k\geq 1}\frac{1}{k!}\lambda_{k}(\alpha\odot\cdots\odot\alpha).
\]
Also denote by $\phi^{\alpha}:T^{*}\mathcal{F}\rightarrow T^{*}\mathcal{F}$ the map which is translation by the section $\alpha\in\Gamma(T^{*}\mathcal{F})$. The next result holds by \cite[Thm.~1.12 and Cor.~2.7]{fiberwise}. It states that small coisotropic deformations of $C\subset(M,\omega)$ correspond with small Maurer-Cartan elements of $\big(\Omega^{\bullet}(\mathcal{F})[1],\{\lambda_k\}\big)$.
	
\begin{prop}\label{prop:def-coiso}
	Let $C\subset(M,\omega)$ be coisotropic with Gotay local model $(U,\Pi_G)$. Given $\alpha\in\Gamma(T^{*}\mathcal{F})$ for which $\text{Graph}(-\alpha)$ is contained in $U$, the Maurer-Cartan series $MC(\alpha)$ converges pointwise to $P\big((\phi^{\alpha})_{*}\Pi_G\big)$.
	For such $\alpha\in\Gamma(T^{*}\mathcal{F})$, the following are equivalent:
	\begin{enumerate}
		\item $\text{Graph}(-\alpha)$ is a coisotropic submanifold of $(U,\Omega_G)$,
		\item The Maurer-Cartan series $MC(\alpha)$ converges to zero.
	\end{enumerate} 
\end{prop}

The expression \eqref{eq:multibrackets} for the multibrackets of the $L_{\infty}[1]$-algebra $\big(\Omega^{\bullet}(\mathcal{F})[1],\{\lambda_k\}\big)$ is elegant but hard to use in practice, mainly because it relies on some implicit identifications. Moreover, although the $L_{\infty}[1]$-algebra $\big(\Omega^{\bullet}(\mathcal{F})[1],\{\lambda_k\}\big)$ is constructed out of the data $(C,\omega_C,G)$, the expressions \eqref{eq:multibrackets} involve the geometry of the Poisson manifold $(U,\Pi_G)$. It is natural to expect that there is an alternative description in terms of the geometry of the triple $(C,\omega_C,G)$.

\subsection{Explicit formulas for the multibrackets}
 In this subsection, we provide explicit formulas for the multibrackets of the $L_{\infty}[1]$-algebra $\big(\Omega^{\bullet}(\mathcal{F})[1],\{\lambda_k\}\big)$. As announced before, these alternative formulas rely solely on the geometry of the triple $(C,\omega_C,G)$. We will build on computations done in our previous work \cite{coiso-presI}, where we constructed a morphism between two $L_{\infty}[1]$-algebras that are naturally associated with a coisotropic submanifold $C\subset(M,\omega)$, upon choosing a distribution $G$ complementary to its characteristic foliation $\mathcal{F}$:
\begin{enumerate}[i)]
\item the Cattaneo-Felder $L_{\infty}[1]$-algebra $\big(\Omega^{\bullet}(\mathcal{F})[1],\{\lambda_k\}\big)$ introduced in Prop.~\ref{prop:cattaneo-felder},
\item the Koszul $L_{\infty}[1]$-algebra associated with the presymplectic form $\omega_{C}\in\Omega^{2}(C)$, see \cite{Koszul}.
\end{enumerate}
The construction of this $L_{\infty}[1]$-morphism required us to study the multibrackets \eqref{eq:multibrackets} in more detail and unravel the identifications made in their definition. Incidentally, combining some auxiliary results we obtained along the way leads to a nice description of $\big(\Omega^{\bullet}(\mathcal{F})[1],\{\lambda_k\}\big)$.

\subsubsection{First set of formulas}
Let $C\subset(M,\omega)$ be a coisotropic submanifold with Gotay local model $p:(U,\Pi_G)\rightarrow C$, for some choice of complement $G$ to the characteristic foliation $\mathcal{F}$. In what follows, we will derive convenient expressions for the multibrackets of  $\big(\Omega^{\bullet}(\mathcal{F})[1],\{\lambda_k\}\big)$. Before stating the result, we need to introduce some pieces of notation.

\begin{itemize}

\item Recall that the decomposition $TC=T\mathcal{F}\oplus G$ induces a bi-grading on $\Omega(C)$, namely
\[
\Omega^{k}(C)=\bigoplus_{u+v=k}\Omega^{u,v}(C),
\]
where
\[
\Omega^{u,v}(C):=\Gamma(\wedge^{u}G^{*}\otimes\wedge^{v}T^{*}\mathcal{F}).
\]
The de Rham differential splits into a sum of bi-homogeneous components 
\begin{equation}\label{eq:components}
	d=d_{0,1}+d_{1,0}+d_{2,-1},
\end{equation}
where the subscript $(i,j)$ indicates the bi-degree of $d_{i,j}$. Note that the component $d_{2,-1}$ 
vanishes exactly when the complement $G$ is involutive. Explicit formulae for the $d_{i,j}$ 
can be found in \cite[Chapter 4]{tondeur}. From now on, we tacitly use the inclusions 
\[
\Omega^{\bullet}(\mathcal{F})=\Omega^{0,\bullet}(C)\subset\Omega^{\bullet}(C)
\]
which allow us to apply, for instance, the de Rham differential to elements of $\Omega^{\bullet}(\mathcal{F})$.
\item Let $W\in\mathfrak{X}^{2}(C)$ be any bivector field. It gives rise to a well-defined 
contraction operator $\iota_{W}:\Omega^{\bullet}(C)\rightarrow\Omega^{\bullet-2}(C)$, which is determined by setting
\[
\iota_{W_1\wedge W_2}=\iota_{W_1}\circ\iota_{W_2}\hspace{0.5cm}\text{for}\ W_1,W_2\in\mathfrak{X}(C).
\]
Now consider the second Koszul bracket associated with the contraction $\iota_{W}$, i.e.
\begin{equation}\label{eq:second-koszul}
\hspace{1.2cm}\mathcal{K}(\iota_{W})_{2}:S^{2}\big(\Omega^{\bullet}(C)[2]\big)\rightarrow\Omega^{\bullet}(C)[2]:\alpha\odot\beta\mapsto \iota_{W}(\alpha\wedge\beta)-\iota_{W}(\alpha)\wedge\beta-\alpha\wedge\iota_{W}(\beta).
\end{equation}
As explained in the Appendix, we can extend $\mathcal{K}(\iota_{W})_{2}$ uniquely to a degree zero coderivation $R_{W}$ 
of the reduced symmetric coalgebra $\overline{S}\big(\Omega^{\bullet}(C)[2]\big)$. Since $R_{W}$ acts in a pronilpotent manner, it integrates to a coalgebra automorphism $e^{R_{W}}$ of $\overline{S}\big(\Omega^{\bullet}(C)[2]\big)$.
This construction works in particular for the bivector field $Z\in\Gamma(\wedge^{2}G)$ from Def.~\ref{def:Z}.
\end{itemize}

\begin{thm}\label{thm:first-formulas}
Let $C\subset(M,\omega)$ be a coisotropic submanifold with characteristic foliation $\mathcal{F}$. Pick a distribution $G$ complementary to $T\mathcal{F}$. The multibrackets of the resulting Cattaneo-Felder $L_{\infty}[1]$-algebra  $\big(\Omega^{\bullet}(\mathcal{F})[1],\{\lambda_k\}\big)$ can be described by the following formulas.

\vspace{0.1cm}
\noindent
(1) The unary bracket is given by 
\[
\lambda_1(\xi)=-d_{\mathcal{F}}\xi.
\]

\noindent
(2) The multibrackets of arity $k\geq 2$ are given by
	\[
	\lambda_{k}(\xi_1\odot\cdots\odot\xi_k)=(-1)^{k}\sum_{1\leq i < j \leq k} \left(e^{R_{Z}}\right)_{k}\big(d_{2,-1}\xi_1\odot\cdots\odot d_{1,0}\xi_i\odot \cdots\odot d_{1,0}\xi_j\odot \cdots\odot d_{2,-1}\xi_{k}\big).
	\]
\end{thm}

In the formula above, we applied  $d_{2,-1}$ to the arguments $\xi_1,\ldots,\widehat{\xi_i},\ldots,\widehat{\xi_j},\ldots,\xi_k$ while we applied $d_{1,0}$ to the remaining arguments $\xi_i$ and $\xi_j$. Also, recall that $(e^{R_{Z}})_{k}$ denotes the $k$-th Taylor coefficient of the coalgebra automorphism $e^{R_{Z}}$. See the Appendix for more details.

\begin{proof}[Proof of Thm.~\ref{thm:first-formulas}]
The formula \eqref{eq:multibrackets} for the multibrackets $\lambda_k$ requires us to identify sections $\xi_i\in\Gamma(\wedge^{\bullet}T^{*}\mathcal{F})$ with vertical, fiberwise constant multivector fields on $U\subset T^{*}\mathcal{F}$. According to \cite[Prop.~2.4]{coiso-presI}, making this identification explicit yields the expression
\begin{equation}\label{eq:step1}
\lambda_k(\xi_1\odot\cdots\odot\xi_k)=-r i^{*}\big[\big[\cdots\big[p^{*}d\xi_1,p^{*}\xi_2\big]_{\Pi_G},\cdots,p^{*}\xi_{k-1}\big]_{\Pi_G},p^{*}\xi_k\big]_{\Pi_G}.
\end{equation}
Here $i:C\hookrightarrow U$ is the inclusion and the map $r:\Omega^{\bullet}(C)\rightarrow\Omega^{\bullet}(\mathcal{F})$ restricts forms to $\mathcal{F}$. The bracket $[-,-]_{\Pi_G}$ is the Koszul bracket associated with the bivector field $\Pi_{G}\in\mathfrak{X}^{2}(U)$, as defined in \cite[Def.~4.1]{Koszul}. Next, in \cite[Thm.~2.9]{coiso-presI} we have studied expressions involving nested Koszul brackets like the one appearing in \eqref{eq:step1}, showing that
\[
\big[\big[\cdots\big[p^{*}d\xi_1,p^{*}\xi_2\big]_{\Pi_G},\cdots,p^{*}\xi_{k-1}\big]_{\Pi_G},p^{*}\xi_k\big]_{\Pi_G}=(-1)^{k-1}\big(e^{R_{\Pi_{G}}}\big)_{k}\big(p^{*}d\xi_1\odot\cdots\odot p^{*}d\xi_k\big).
\]
Here $e^{R_{\Pi_G}}$ is the coalgebra automorphism of $\overline{S}\big(\Omega^{\bullet}(U)[2]\big)$ which is defined as in the second bullet point above, replacing the bivector field $W\in\mathfrak{X}^{2}(C)$ by $\Pi_G\in\mathfrak{X}^{2}(U)$. So we get
\begin{equation}\label{eq:step2}
\lambda_k(\xi_1\odot\cdots\odot\xi_k)=(-1)^{k}ri^{*}\big(e^{R_{\Pi_{G}}}\big)_{k}\big(p^{*}d\xi_1\odot\cdots\odot p^{*}d\xi_k\big).
\end{equation}
Recall from \eqref{eq:Pi-Z} that $\Pi_G\in\mathfrak{X}^{2}(U)$ admits a decomposition along the zero section given by
\[
\Pi_{G}|_{C}=Z+\Pi_{mix}\in\Gamma(\wedge^{2}G)\oplus\Gamma(T\mathcal{F}\otimes T^{*}\mathcal{F}).
\]
As a consequence, we observed in \cite[eq.~52]{coiso-presI} that we have the equality
\[
\left.\big(e^{R_{\Pi_G}}\big)_{k}(p^{*}d\xi_1\odot\cdots\odot p^{*}d\xi_k)\right|_{C}=\left.\Big(p^{*}\big(e^{R_{Z}}\big)_{k}(d\xi_1\odot\cdots\odot d\xi_k)\Big)\right|_{C}.
\]
Inserting this equality into equation \eqref{eq:step2}, we obtain
\begin{equation}\label{eq:final}
\lambda_k(\xi_1\odot\cdots\odot\xi_k)=(-1)^{k}r\big(e^{R_{Z}}\big)_{k}(d\xi_1\odot\cdots\odot d\xi_k).
\end{equation}
From this equation, we can easily derive the expressions in the statement of the Theorem.

$(1)$ The expression for the unary bracket $\lambda_1$ holds since the first Taylor coefficient $(e^{R_Z})_1$ is the identity and restriction $r:\big(\Omega^{\bullet}(C),d\big)\rightarrow\big(\Omega^{\bullet}(\mathcal{F}),d_{\mathcal{F}}\big)$ is a chain map. This gives
	\[
	\lambda_1(\xi)=-r(d\xi)=-d_{\mathcal{F}}\xi.
	\]

$(2)$ To obtain the expression for the multibrackets $\lambda_k$ of arity $k\geq 2$, we need to analyse how $(e^{R_{Z}})_{k}(d\xi_1\odot\cdots\odot d\xi_k)\in\Omega^{l}(C)$ decomposes with respect to the direct sum
	\[
	\Omega^{l}(C)=\bigoplus_{u+v=l}\Gamma(\wedge^{u}G^{*}\otimes\wedge^{v}T^{*}\mathcal{F}).
	\]
	This was done in the proof of \cite[Lemma~4.4]{coiso-presI}. To summarize the argument, let us assume that $\xi_1\in\Omega^{n_1}(\mathcal{F}),\ldots,\xi_k\in\Omega^{n_k}(\mathcal{F})$. For $j\in\{1,\ldots,k\}$, the form $d\xi_j\in\Omega^{n_j+1}(C)$ reads
	\[
	d_{0,1}\xi_j+d_{1,0}\xi_j+d_{2,-1}\xi_j\in\Gamma(\wedge^{n_{j}+1}T^{*}\mathcal{F})\oplus\Gamma(G^{*}\otimes\wedge^{n_j}T^{*}\mathcal{F})\oplus\Gamma(\wedge^{2}G^{*}\otimes\wedge^{n_j-1}T^{*}\mathcal{F}).
	\]
	Now consider the expression $(e^{R_{Z}})_{k}(d\xi_1\odot\cdots\odot d\xi_k)$. Because $Z\in\Gamma(\wedge^{2}G)$, the coderivation $R_{Z}$ reduces the total degree in $G^{*}$ by two. This implies that $(e^{R_Z})_{k}$ reduces the total degree in $G^{*}$ by $2(k-1)$. It follows that the component of $(e^{R_{Z}})_{k}(d\xi_1\odot\cdots\odot d\xi_k)$ in $\Gamma(\wedge^{\bullet}T^{*}\mathcal{F})$ is obtained picking $d_{1,0}$ twice and $d_{2,-1}$ otherwise, or picking $d_{0,1}$ once and $d_{2,-1}$ otherwise. Therefore, it a priori consists of two types of contributions:
	\begin{enumerate}[i)]
		\item $\big(e^{R_{Z}}\big)_{k}(d_{2,-1}\xi_1\odot\cdots\odot d_{1,0}\xi_i\odot\cdots\odot d_{1,0}\xi_j\odot\cdots\odot d_{2,-1}\xi_k)$ \hspace{0.5cm}for $1\leq i<j\leq k$,
		\item $\big(e^{R_{Z}}\big)_{k}(d_{2,-1}\xi_1\odot\cdots\odot d_{0,1}\xi_i\odot\cdots\odot d_{2,-1}\xi_k)$ \hspace{0.5cm}for $1\leq i\leq k$.
	\end{enumerate}
	Contributions of type ii) vanish, see Claim 1 in Rem.~\ref{rem:second} below. This finishes the proof.
\end{proof}

The fact that the unary bracket $\lambda_1$ coincides with the leafwise de Rham differential $d_{\mathcal{F}}$ up to sign is well-known, see \cite[Rem.~2.2]{equivalences} and \cite[Proof of Prop.~3.5]{fiberwise}. While the formula for the multibrackets $\lambda_k$ of arity $k\geq 2$ looks complicated at first sight, it is actually quite computationally-friendly. We spell this out in the next two remarks.

\begin{remark}\label{rem:first}
It is clear that the $L_{\infty}[1]$-algebra $\big(\Omega^{\bullet}(\mathcal{F})[1],\{\lambda_k\}\big)$ is in fact a $P_{\infty}[1]$-algebra, i.e. the multibrackets $\lambda_k$ satisfy the derivation rule
\begin{align*}
&\lambda_{k}(\alpha_1\odot\cdots\odot\alpha_{k-1}\odot\beta\wedge\gamma)\\
&\hspace{1cm}=\lambda_{k}(\alpha_1\odot\cdots\odot\alpha_{k-1}\odot\beta)\wedge\gamma+(-1)^{\big(\sum_{i}|\alpha_i|+2-k\big)|\beta|}\beta\wedge\lambda_{k}(\alpha_1\odot\cdots\odot\alpha_{k-1}\odot\gamma),
\end{align*}
where degrees are taken in $\Omega^{\bullet}(\mathcal{F})$. This implies that $\lambda_k$ is completely determined by its evaluation on arguments belonging to $C^{\infty}(C)$ or $\Omega^{1}(\mathcal{F})$. Moreover, note that $\lambda_{k}(\xi_1\odot\cdots\odot\xi_k)$ is a leafwise de Rham form of degree $\sum_{i}|\xi_i|+2-k$, hence it vanishes whenever $\sum_{i}|\xi_i|<k-2$. In particular, $\lambda_{k}(\xi_1\odot\cdots\odot\xi_k)$ vanishes whenever the tuple $(\xi_1,\ldots,\xi_k)$ consists of $k-j$ elements in $\Omega^{1}(\mathcal{F})$ and $j$ elements in $C^{\infty}(C)$ with $j\geq 3$. In conclusion, the multibrackets $\lambda_k$ are determined by their evaluation on $(\xi_1,\ldots,\xi_k)$ belonging to any of the following sets:
\begin{enumerate}
	\item $\Omega^{1}(\mathcal{F})\times\cdots\times\Omega^{1}(\mathcal{F})$,
	\item $C^{\infty}(C)\times\Omega^{1}(\mathcal{F})\times\cdots\times\Omega^{1}(\mathcal{F})$,
	\item $C^{\infty}(C)\times C^{\infty}(C)\times \Omega^{1}(\mathcal{F})\times\cdots\times\Omega^{1}(\mathcal{F})$.
\end{enumerate}
Using the formula provided by Thm.~\ref{thm:first-formulas}, it follows that $\lambda_k$ for $k\geq 2$ is determined by the evaluation of $(e^{R_Z})_{k}$ on tuples $(\beta_1,\ldots,\beta_k)$ belonging to any of the following sets:
\begin{enumerate}
	\item $\Omega^{2}(C)\times\cdots\times\Omega^{2}(C)$,
	\item $\Omega^{1}(C)\times\Omega^{2}(C)\times\cdots\times\Omega^{2}(C)$,
	\item $\Omega^{1}(C)\times \Omega^{1}(C)\times \Omega^{2}(C)\times\cdots\times\Omega^{2}(C)$.
\end{enumerate}
We derived explicit formulas for these evaluations in \cite[Prop.~1.6]{coiso-presI}. In fact, if $W\in\mathfrak{X}^{2}(C)$ is any bivector field, then the following statements hold.
\begin{itemize}
	\item For $\beta_1,\ldots,\beta_{k}\in\Omega^{2}(C)$, we have that
	\begin{equation}\label{eq:two-forms}
	\big(e^{R_{W}}\big)_{k}(\beta_1\odot\cdots\odot\beta_{k})^{\flat}=(-1)^{k-1}\sum_{\sigma\in S_{k}}\beta_{\sigma(1)}^{\flat}W^{\sharp}\beta_{\sigma(2)}^{\flat}W^{\sharp}\cdots\beta_{\sigma(k-1)}^{\flat}W^{\sharp}\beta_{\sigma(k)}^{\flat}.
	\end{equation}
	\item For $\alpha\in\Omega^{1}(C)$ and $\beta_1,\ldots,\beta_k\in\Omega^{2}(C)$, we have that
	\[
	\big(e^{R_{W}}\big)_{k+1}(\alpha\odot\beta_1\cdots\odot\beta_k)=(-1)^{k}\Big(\sum_{\sigma\in S_k}\beta_{\sigma(1)}^{\flat}W^{\sharp}\beta_{\sigma(2)}^{\flat}W^{\sharp}\cdots\beta_{\sigma(k)}^{\flat}W^{\sharp}\Big)(\alpha).
	\]
	\item For $\alpha_1,\alpha_2\in\Omega^{1}(C)$ and $\beta_1,\ldots,\beta_k\in\Omega^{2}(C)$, we have that
	\begin{equation}\label{eq:one-one-two}
	\hspace{0.5cm}\big(e^{R_W}\big)_{k+2}(\alpha_1\odot\alpha_2\odot\beta_1\odot\cdots\odot\beta_k)=(-1)^{k}\alpha_1 \Big(W^{\sharp}\Big(\sum_{\sigma\in S_k}\beta_{\sigma(1)}^{\flat}W^{\sharp}\cdots\beta_{\sigma(k)}^{\flat}W^{\sharp}\Big)(\alpha_2)\Big).
	\end{equation}
\end{itemize}
\end{remark}

\begin{remark}\label{rem:second}
In Rem.~\ref{rem:first}, we showed that the multibrackets $\lambda_k$ for $k\geq 2$ are determined by three equations. We can do even better if we use the particular form of $\lambda_k$, along with the fact that the bivector field $Z$ belongs to $\Gamma(\wedge^{2}G)$. This will allow us to show that the multibrackets $\lambda_k$ for $k\geq 2$ are determined by a single equation. We first prove two claims.

\vspace{0.2cm}
\underline{Claim 1:} For $\alpha_1,\ldots,\alpha_k\in\Omega^{\bullet}(C)$  and $\eta\in\Omega^{\bullet}(\mathcal{F})$, we have that
\[
\big(e^{R_{Z}}\big)_{k+1}(\alpha_1\odot\cdots\odot\alpha_k\odot\eta)=0.
\]
\noindent
To prove the claim, we proceed by induction. If $k=1$, then we need to show that
\[
\mathcal{K}(\iota_{Z})_{2}(\alpha\odot\eta)=0
\] 
for $\alpha\in\Omega^{\bullet}(C)$ and $\eta\in\Omega^{\bullet}(\mathcal{F})$. Since $Z\in\Gamma(\wedge^{2}G)$, the formula  \eqref{eq:second-koszul} indeed gives that
\begin{align*}
\mathcal{K}(\iota_{Z})_{2}(\alpha\odot\eta)&=\iota_{Z}(\alpha\wedge\eta)-\iota_{Z}(\alpha)\wedge\eta-\alpha\wedge\iota_{Z}(\eta)\\
&=\iota_{Z}(\alpha)\wedge\eta-\iota_{Z}(\alpha)\wedge\eta\\
&=0.
\end{align*}
\noindent
Now assume that for some $l\geq 1$ and for all $\alpha_1,\ldots,\alpha_l\in\Omega^{\bullet}(C)$ and $\eta\in\Omega^{\bullet}(\mathcal{F})$, we have
\[
(R_{Z})^{l}(\alpha_1\odot\cdots\odot\alpha_l\odot\eta)=0.
\]
Take arbitrary forms $\alpha_1,\ldots,\alpha_{l+1}\in\Omega^{\bullet}(C)$ and $\eta\in\Omega^{\bullet}(\mathcal{F})$. We then have that
\begin{align}\label{eq:comp-claim1}
	&\scalemath{0.98}{(R_{Z})^{l+1}(\alpha_1\odot\cdots\odot \alpha_{l+1}\odot \eta)}\nonumber\\
	&\hspace{0.2cm}\scalemath{0.98}{=(R_{Z})^{l}\Big(\sum_{1\leq i<j\leq l+1}\hspace{-0.4cm}\epsilon(\tau_{ij})\mathcal{K}(\iota_{Z})_{2}(\alpha_{i}\odot \alpha_{j})\odot \alpha_{1}\odot\cdots\odot\widehat{\alpha_{i}}\odot\cdots\odot\widehat{\alpha_{j}}\odot\cdots\odot \alpha_{l+1}\odot \eta\Big)}.
\end{align}
Here we used that $\mathcal{K}(\iota_{Z})_{2}(\alpha_{i}\odot\eta)$ vanishes according to the case $l=1$ treated above, and $\epsilon(\tau_{ij})$ denotes the Koszul sign of the permutation
\[
(\alpha_1,\ldots,\alpha_{l+1})\mapsto(\alpha_{i},\alpha_{j},\alpha_1,\ldots,\widehat{\alpha_i},\ldots,\widehat{\alpha_j},\ldots,\alpha_{l+1}).
\]
Because of the induction hypothesis, the expression \eqref{eq:comp-claim1} vanishes. This proves Claim 1.

\vspace{0.2cm}
\underline{Claim 2:} For $\alpha_1,\ldots,\alpha_k,\beta\in\Omega^{\bullet}(C)$ and $\eta\in\Omega^{\bullet}(\mathcal{F})$, we have that
\[
\big(e^{R_{Z}}\big)_{k+1}\big(\alpha_1\odot\cdots\odot\alpha_k\odot(\beta\wedge\eta)\big)=\big(e^{R_{Z}}\big)_{k+1}(\alpha_1\odot\cdots\odot\alpha_k\odot\beta)\wedge\eta.
\]
The proof of the claim relies on \cite[Prop.~1.7]{coiso-presI}, where we established the derivation rule
\begin{align*}
	&\scalemath{0.95}{\big(e^{R_Z}\big)_{k+1}\big(\alpha_1\odot\cdots\odot\alpha_k\odot(\beta\wedge\eta)\big)}\\
	&\hspace{0.3cm}\scalemath{0.95}{=\sum_{i=0}^{k}\sum_{\sigma\in S_{(i,k-i)}}\pm_{\sigma}\big(e^{R_Z}\big)_{i+1}(\alpha_{\sigma(1)}\odot\cdots\odot \alpha_{\sigma(i)}\odot \beta)\wedge \big(e^{R_Z}\big)_{k-i+1}(\alpha_{\sigma(i+1)}\odot\cdots\odot \alpha_{\sigma(k)}\odot\eta)}.
\end{align*}
The sign $\pm_{\sigma}$ appearing in the formula above is the Koszul sign of the permutation
\[
(\alpha_1,\ldots,\alpha_k,\beta,\eta)\mapsto (\alpha_{\sigma(1)},\ldots,\alpha_{\sigma(i)},\beta,\alpha_{\sigma(i+1)},\ldots,\alpha_{\sigma(k)},\eta).
\]
By Claim 1, only the term for $i=k$ survives in the sum above. This proves Claim 2.

\vspace{0.2cm}
We now return to the equation defining the multibrackets $\lambda_k$ of arity $k\geq 2$, i.e.
	\[
\lambda_{k}(\xi_1\odot\cdots\odot\xi_k)=(-1)^{k}\sum_{1\leq i < j \leq k} \left(e^{R_{Z}}\right)_{k}\big(d_{2,-1}\xi_1\odot\cdots\odot d_{1,0}\xi_i\odot \cdots\odot d_{1,0}\xi_j\odot \cdots\odot d_{2,-1}\xi_{k}\big).
\]
Recall that $d_{2,-1}\xi_1,\ldots,\widehat{d_{2,-1}\xi_i},\ldots,\widehat{d_{2,-1}\xi_j},\ldots,d_{2,-1}\xi_k$ belong to  $\Gamma(\wedge^{2}G^{*}\otimes\wedge^{\bullet}T^{*}\mathcal{F})$, whereas the other arguments $d_{1,0}\xi_i$ and $d_{1,0}\xi_j$ belong to $\Gamma(G^{*}\otimes\wedge^{\bullet}T^{*}\mathcal{F})$. Repeatedly using Claim 2 above to pull factors in $\Gamma(\wedge^{\bullet}T^{*}\mathcal{F})$ out of $(e^{R_Z})_{k}$, it follows that $\lambda_k$ for $k\geq 2$ is determined by a single rule which we already encountered in equation \eqref{eq:one-one-two}. The rule in question states that, for
$\alpha_1,\alpha_2\in\Gamma(G^{*})$ and $\beta_1,\ldots,\beta_k\in\Gamma(\wedge^{2}G^{*})$, we have 
\begin{align}\label{eq:rule}
\hspace{1cm}\big(e^{R_Z}\big)_{k+2}(\alpha_1\odot\alpha_2\odot\beta_1\odot\cdots\odot\beta_k)&=(-1)^{k}\alpha_1 \Big(Z^{\sharp}\Big(\sum_{\sigma\in S_k}\beta_{\sigma(1)}^{\flat}Z^{\sharp}\cdots\beta_{\sigma(k)}^{\flat}Z^{\sharp}\Big)(\alpha_2)\Big).\nonumber\\
&=-\alpha_1\wedge\alpha_2\Big(\wedge^{2}Z^{\sharp}\big(e^{R_Z}\big)_{k}(\beta_1\odot\cdots\odot\beta_k)\Big)
\end{align}
\end{remark}

The formula obtained in Thm.~\ref{thm:first-formulas} suffers from a small inconvenience, namely the fact that it mixes the bi-homogeneous components $d_{1,0}$ and $d_{2,-1}$. Below, we describe an alternative formula which separates the $d_{1,0}$-dependencies and $d_{2,-1}$-dependencies from one another.

\subsubsection{Second set of formulas}
We provide an alternative description for the multibrackets of the $L_{\infty}[1]$-algebra $\big(\Omega^{\bullet}(\mathcal{F})[1],\{\lambda_k\}\big)$, which is equivalent to the one from Thm.~\ref{thm:first-formulas}. Before stating the result, we introduce some notation. For $\xi_1\in\Omega^{k}(\mathcal{F})$ and $\xi_2\in\Omega^{l}(\mathcal{F})$, we define
\begin{align}\label{eq:wedges}
(d_{1,0}\xi_{1})^{\flat}&\wedge(d_{1,0}\xi_{2})^{\flat}:\wedge^{2}G\rightarrow\wedge^{k+l}T^{*}\mathcal{F}:\\
v_1&\wedge v_2 \mapsto (d_{1,0}\xi_{1})^{\flat}(v_1)\wedge(d_{1,0}\xi_{2})^{\flat}(v_2) - (d_{1,0}\xi_{1})^{\flat}(v_2)\wedge(d_{1,0}\xi_{2})^{\flat}(v_1).\nonumber
\end{align}
We denote in the same way the natural $\wedge^{\bullet}T^{*}\mathcal{F}$-linear extension of this map, i.e.
\begin{align}\label{eq:extension}
	(d_{1,0}\xi_{1})^{\flat}&\wedge(d_{1,0}\xi_{2})^{\flat}:\wedge^{2}G\otimes\wedge^{\bullet}T^{*}\mathcal{F}\rightarrow\wedge^{\bullet+k+l}T^{*}\mathcal{F}:\\
	v_1&\wedge v_2\otimes\eta \mapsto \big[(d_{1,0}\xi_{1})^{\flat}(v_1)\wedge(d_{1,0}\xi_{2})^{\flat}(v_2) - (d_{1,0}\xi_{1})^{\flat}(v_2)\wedge(d_{1,0}\xi_{2})^{\flat}(v_1)\big]\wedge\eta.\nonumber
\end{align}

\begin{thm}\label{thm:second-formulas}
Let $C\subset(M,\omega)$ be a coisotropic submanifold with characteristic foliation $\mathcal{F}$. Pick a distribution $G$ complementary to $T\mathcal{F}$. The multibrackets of the resulting Cattaneo-Felder $L_{\infty}[1]$-algebra  $\big(\Omega^{\bullet}(\mathcal{F})[1],\{\lambda_k\}\big)$ can be described by the following formulas.

\vspace{0.1cm}
\noindent
(1) The unary bracket is given by 
\[
\lambda_1(\xi)=-d_{\mathcal{F}}\xi.
\]
	
\noindent
(2) The binary bracket is given by
\[
\lambda_{2}(\xi_1\odot\xi_2)=(-1)^{|\xi_1|+1}(d_{1,0}\xi_{1})^{\flat}\wedge(d_{1,0}\xi_{2})^{\flat}(Z).
\]

\noindent
(3) The multibrackets of arity $k\geq 3$ are given by
\begin{align*}
&\hspace{0.2cm}\scalemath{0.95}{\lambda_{k}(\xi_1\odot\cdots\odot\xi_k)}\\
&\hspace{0.4cm}\scalemath{0.95}{=(-1)^{k-1}\hspace{-0.3cm}\sum_{1\leq i < j \leq k}(-1)^{|\xi_i|}\epsilon(\tau_{ij})(d_{1,0}\xi_{i})^{\flat}\wedge(d_{1,0}\xi_{j})^{\flat}}\\[-10pt]
&\hspace{3.1cm}\scalemath{0.95}{(\wedge^{2}Z^{\sharp}\otimes\text{Id})\big(e^{R_Z}\big)_{k-2}(d_{2,-1}\xi_1\odot\cdots\odot\widehat{d_{2,-1}\xi_i}\odot\cdots\odot\widehat{d_{2,-1}\xi_j}\odot\cdots\odot d_{2,-1}\xi_k)}.
\end{align*}
\end{thm}

In the formulas above, degrees are taken in the graded vector space $\Omega^{\bullet}(\mathcal{F})$. On the other hand, we denoted by $\epsilon(\tau_{ij})$ the Koszul sign in $\Omega^{\bullet}(\mathcal{F})[1]$ of the permutation
\[
(\xi_1,\ldots,\xi_k)\mapsto(\xi_i,\xi_j,\xi_1,\ldots,\widehat{\xi_i},\ldots,\widehat{\xi_j},\ldots,\xi_k).
\]

\begin{remark}
It is instructive to break down the formula for $\lambda_k$ with $k\geq 3$ into a few steps.
\begin{enumerate}
	\item Using Claim 2 in Rem.~\ref{rem:second}, we see that
	\[
	\hspace{1cm}\big(e^{R_Z}\big)_{k-2}(d_{2,-1}\xi_1\odot\cdots\odot\widehat{d_{2,-1}\xi_i}\odot\cdots\odot\widehat{d_{2,-1}\xi_j}\odot\cdots\odot d_{2,-1}\xi_k)\in\Gamma(\wedge^{2}G^{*}\otimes\wedge^{\bullet}T^{*}\mathcal{F}).
	\]
	\item We then apply the operator
	\[
	\wedge^{2}Z^{\sharp}\otimes\text{Id}:\wedge^{2}G^{*}\otimes\wedge^{\bullet}T^{*}\mathcal{F}\rightarrow\wedge^{2}G\otimes\wedge^{\bullet}T^{*}\mathcal{F}
	\]
	to obtain an element in $\Gamma(\wedge^{2}G\otimes\wedge^{\bullet}T^{*}\mathcal{F})$.
	\item At this point, we can apply the map \eqref{eq:extension} to obtain a leafwise de Rham form.
\end{enumerate}
As a concrete example, expanding the formula for the ternary bracket $\lambda_{3}(\xi_1\odot\xi_2\odot\xi_3)$ gives
\begin{align*}
&(-1)^{|\xi_1|}(d_{1,0}\xi_1)^{\flat}\wedge(d_{1,0}\xi_2)^{\flat}\big((\wedge^{2}Z^{\sharp}\otimes\text{Id})(d_{2,-1}\xi_3)\big)\\
&\hspace{0.5cm}+(-1)^{|\xi_1|}(-1)^{(|\xi_2|-1)(|\xi_3|-1)}(d_{1,0}\xi_1)^{\flat}\wedge(d_{1,0}\xi_3)^{\flat}\big((\wedge^{2}Z^{\sharp}\otimes\text{Id})(d_{2,-1}\xi_2)\big)\\
&\hspace{0.5cm}+(-1)^{|\xi_2|}(-1)^{(|\xi_1|-1)(|\xi_2|-1)}(-1)^{(|\xi_1|-1)(|\xi_3|-1)}(d_{1,0}\xi_2)^{\flat}\wedge(d_{1,0}\xi_3)^{\flat}\big((\wedge^{2}Z^{\sharp}\otimes\text{Id})(d_{2,-1}\xi_1)\big).
\end{align*}
\end{remark}

Before proving Thm.~\ref{thm:second-formulas} we establish the following auxiliary result, which describes the second Koszul bracket $\mathcal{K}(\iota_{Z})_{2}$ in a compact way using a map defined like the one in \eqref{eq:wedges}.

\begin{lemma}\label{lem:koszul-bracket}
For all $\alpha_1,\alpha_2\in\Omega^{\bullet}(C)$ and any bivector field $W\in\mathfrak{X}^{2}(C)$, we have that
\[
\mathcal{K}(\iota_{W})_{2}(\alpha_1\odot\alpha_2)=(-1)^{|\alpha_1|}(\alpha_{1}^{\flat}\wedge\alpha_{2}^{\flat})(W).
\]
\end{lemma}
\begin{proof}
We may assume that $W\in\Gamma(\wedge^{2}TC)$ is decomposable, meaning that $W=W_1\wedge W_2$ for some $W_1,W_2\in\Gamma(TC)$. Using the formula \eqref{eq:second-koszul}, we compute
\begin{align*}
\mathcal{K}(\iota_{W})_{2}(\alpha_1\odot\alpha_2)&=\iota_{W_1\wedge W_2}(\alpha_1\wedge\alpha_2)-\iota_{W_1\wedge W_2}(\alpha_1)\wedge\alpha_2-\alpha_1\wedge\iota_{W_1\wedge W_2}(\alpha_2)\\
&=\iota_{W_1}\big(\iota_{W_2}\alpha_1\wedge\alpha_2+(-1)^{|\alpha_1|}\alpha_1\wedge\iota_{W_2}\alpha_2\big)-\iota_{W_1}\iota_{W_2}\alpha_1\wedge\alpha_2-\alpha_1\wedge\iota_{W_1}\iota_{W_2}\alpha_2\\
&=\iota_{W_1}\iota_{W_2}\alpha_1\wedge\alpha_2+(-1)^{|\alpha_1|-1}\iota_{W_2}\alpha_1\wedge\iota_{W_1}\alpha_2+(-1)^{|\alpha_1|}\iota_{W_1}\alpha_1\wedge\iota_{W_2}\alpha_2\\
&\hspace{1cm}+\alpha_1\wedge\iota_{W_1}\iota_{W_2}\alpha_2-\iota_{W_1}\iota_{W_2}\alpha_1\wedge\alpha_2-\alpha_1\wedge\iota_{W_1}\iota_{W_2}\alpha_2\\
&=(-1)^{|\alpha_1|}\left(\iota_{W_1}\alpha_1\wedge\iota_{W_2}\alpha_2-\iota_{W_2}\alpha_1\wedge\iota_{W_1}\alpha_2\right)\\
&=(-1)^{|\alpha_1|}(\alpha_{1}^{\flat}\wedge\alpha_{2}^{\flat})(W_1\wedge W_2).\qedhere
\end{align*} 
\end{proof}

\begin{proof}[Proof of Thm.~\ref{thm:second-formulas}]
We first prove the formula for the binary bracket $\lambda_2$. By Thm.~\ref{thm:first-formulas} and Lemma~\ref{lem:koszul-bracket}, we immediately have for $\xi_1,\xi_2\in\Omega^{\bullet}(\mathcal{F})$ that
\begin{align*}
\lambda_{2}(\xi_1\odot\xi_2)=\mathcal{K}(\iota_{Z})_{2}(d_{1,0}\xi_1\odot d_{1,0}\xi_2)
=(-1)^{|\xi_1|+1}(d_{1,0}\xi_{1})^{\flat}\wedge(d_{1,0}\xi_{2})^{\flat}(Z).
\end{align*}
To prove the formula for the multibrackets $\lambda_k$ of arity $k\geq 3$, we first look at the expression provided by Thm.~\ref{thm:first-formulas}. Graded symmetry of $(e^{R_Z})_{k}:S^{k}\big(\Omega^{\bullet}(C)[2]\big)\rightarrow\Omega^{\bullet}(C)[2]$ implies
\begin{align*}
&\left(e^{R_{Z}}\right)_{k}\big(d_{2,-1}\xi_1\odot\cdots\odot d_{1,0}\xi_i\odot \cdots\odot d_{1,0}\xi_j\odot \cdots\odot d_{2,-1}\xi_{k}\big)\\
&\hspace{0.5cm}=\epsilon(\tau_{ij})\left(e^{R_{Z}}\right)_{k}\big(d_{1,0}\xi_i\odot d_{1,0}\xi_j\odot d_{2,-1}\xi_1\odot\cdots\odot\widehat{d_{2,-1}\xi_i}\odot\cdots\odot\widehat{d_{2,-1}\xi_j}\odot\cdots\odot d_{2,-1}\xi_k\big),
\end{align*}
where $\epsilon(\tau_{ij})$ denotes the Koszul sign in $\Omega^{\bullet}(\mathcal{F})[1]$ of the permutation
\[
(\xi_1,\ldots,\xi_k)\mapsto(\xi_i,\xi_j,\xi_1,\ldots,\widehat{\xi_i},\ldots,\widehat{\xi_j},\ldots,\xi_k),
\]
as in the statement of Thm.~\ref{thm:second-formulas}. So we only need to show that the following are equal:

\vspace{0.1cm}
\noindent
 $(a)\hspace{0.1cm} \scalemath{0.9}{(-1)^{|\xi_i|+1}\left(e^{R_{Z}}\right)_{k}\big(d_{1,0}\xi_i\odot d_{1,0}\xi_j\odot d_{2,-1}\xi_1\odot\cdots\odot\widehat{d_{2,-1}\xi_i}\odot\cdots\odot\widehat{d_{2,-1}\xi_j}\odot\cdots\odot d_{2,-1}\xi_k\big)}$,

\vspace{0.1cm}
\noindent
$(b) \hspace{0.1cm}\scalemath{0.9}{(d_{1,0}\xi_i)^{\flat}\wedge(d_{1,0}\xi_j)^{\flat}(\wedge^{2}Z^{\sharp}\otimes\text{Id})(e^{R_Z})_{k-2}(d_{2,-1}\xi_1\odot\cdots\odot\widehat{d_{2,-1}\xi_i}\odot\cdots\odot\widehat{d_{2,-1}\xi_j}\odot\cdots\odot d_{2,-1}\xi_k)}$.

\vspace{0.1cm}
We may assume there exist $\eta_{1,1},\eta_{2,1},\ldots,\widehat{\eta_{1,i}},\widehat{\eta_{2,i}},\ldots,\widehat{\eta_{1,j}},\widehat{\eta_{2,j}},\ldots\eta_{1,k},\eta_{2,k},\gamma_i,\gamma_j\in\Gamma(G^{*})$ and $\alpha_1,\ldots,\alpha_k\in\Gamma(\wedge^{\bullet}T^{*}\mathcal{F})$ such that
\begin{align*}
\left\{
\begin{aligned}
d_{2,-1}\xi_1&=(\eta_{1,1}\wedge\eta_{2,1})\otimes\alpha_1,\\
&\hspace{0.25cm}\vdots\\
d_{2,-1}\xi_k&=(\eta_{1,k}\wedge\eta_{2,k})\otimes\alpha_k,\\
d_{1,0}\xi_i&=\gamma_i\otimes\alpha_i,\\
d_{1,0}\xi_j&=\gamma_j\otimes\alpha_j.
\end{aligned}
\right.
\end{align*}
On one hand, repeatedly using Claim~2 in Rem.~\ref{rem:second} along with graded symmetry of the Taylor coefficient $(e^{R_{Z}})_{k}:S^{k}\big(\Omega^{\bullet}(C)[2]\big)\rightarrow\Omega^{\bullet}(C)[2]$, we get
\begin{align*}
&\scalemath{0.95}{\left(e^{R_{Z}}\right)_{k}\big(d_{1,0}\xi_i\odot d_{1,0}\xi_j\odot d_{2,-1}\xi_1\odot\cdots\odot\widehat{d_{2,-1}\xi_i}\odot\cdots\odot\widehat{d_{2,-1}\xi_j}\odot\cdots\odot d_{2,-1}\xi_k\big)}\\
&\hspace{0.2cm}\scalemath{0.95}{=(-1)^{|\xi_i|}\big(e^{R_{Z}}\big)_{k}\Big(\gamma_i\odot \gamma_j\odot (\eta_{1,1}\wedge\eta_{2,1})\odot\cdots\odot\widehat{(\eta_{1,i}\wedge\eta_{2,i})}\odot\cdots}\\
&\hspace{1.85cm}\scalemath{0.95}{\cdots\odot\widehat{(\eta_{1,j}\wedge\eta_{2,j})}\odot
\cdots\odot(\eta_{1,k}\wedge\eta_{2,k})\Big)\wedge\alpha_i\wedge\alpha_j\wedge\alpha_1\wedge\cdots\wedge\widehat{\alpha_i}\wedge\cdots\wedge\widehat{\alpha_j}\wedge\cdots\wedge\alpha_k}.
\end{align*} 
On the other hand, we obtain by using the same reasoning
\begin{align*}
&\scalemath{0.95}{(d_{1,0}\xi_i)^{\flat}\wedge(d_{1,0}\xi_j)^{\flat}(\wedge^{2}Z^{\sharp}\otimes\text{Id})(e^{R_Z})_{k-2}(d_{2,-1}\xi_1\odot\cdots\odot\widehat{d_{2,-1}\xi_i}\odot\cdots\odot\widehat{d_{2,-1}\xi_j}\odot\cdots\odot d_{2,-1}\xi_k)}\\
&\hspace{0.2cm}\scalemath{0.95}{=(\gamma_i\otimes\alpha_i)^{\flat}\wedge(\gamma_j\otimes\alpha_j)^{\flat}\Big(\wedge^{2}Z^{\sharp}\big(e^{R_Z}\big)_{k-2}\big((\eta_{1,1}\wedge\eta_{2,1})\odot\cdots\odot\widehat{(\eta_{1,i}\wedge\eta_{2,i})}\odot\cdots}\\
&\hspace{2cm}\scalemath{0.95}{\cdots\odot\widehat{(\eta_{1,j}\wedge\eta_{2,j})}\odot\cdots(\eta_{1,k}\wedge\eta_{2,k})\big)\Big)\wedge \alpha_1\wedge\cdots\wedge\widehat{\alpha_i}\wedge\cdots\wedge\widehat{\alpha_j}\wedge\cdots\wedge\alpha_k}\\
&\hspace{0.2cm}\scalemath{0.95}{=\gamma_{i}\wedge\gamma_{j}\Big(\wedge^{2}Z^{\sharp}\big(e^{R_Z}\big)_{k-2}\big((\eta_{1,1}\wedge\eta_{2,1})\odot\cdots\odot\widehat{(\eta_{1,i}\wedge\eta_{2,i})}\odot\cdots}\\
&\hspace{2cm}\scalemath{0.95}{\cdots\odot\widehat{(\eta_{1,j}\wedge\eta_{2,j})}\odot\cdots(\eta_{1,k}\wedge\eta_{2,k})\big)\Big)\wedge \alpha_{i}\wedge\alpha_j\wedge\alpha_1\wedge\cdots\wedge\widehat{\alpha_i}\wedge\cdots\wedge\widehat{\alpha_j}\wedge\cdots\wedge\alpha_k}\\
&\hspace{0.2cm}\scalemath{0.95}{=-\big(e^{R_{Z}}\big)_{k}\Big(\gamma_i\odot \gamma_j\odot (\eta_{1,1}\wedge\eta_{2,1})\odot\cdots\odot\widehat{(\eta_{1,i}\wedge\eta_{2,i})}\odot\cdots}\\
&\hspace{1.85cm}\scalemath{0.95}{\cdots\odot\widehat{(\eta_{1,j}\wedge\eta_{2,j})}\odot
	\cdots\odot(\eta_{1,k}\wedge\eta_{2,k})\Big)\wedge\alpha_i\wedge\alpha_j\wedge\alpha_1\wedge\cdots\wedge\widehat{\alpha_i}\wedge\cdots\wedge\widehat{\alpha_j}\wedge\cdots\wedge\alpha_k},
\end{align*}
using \eqref{eq:rule} in the last equality. Therefore, the expressions in $(a)$ and $(b)$ above are equal.
\end{proof}

To justify the work done in this subsection, we will now demonstrate that the resulting formulas for the multibrackets of $\big(\Omega^{\bullet}(\mathcal{F})[1],\{\lambda_k\}\big)$ are very useful in practice. They allow us to read off and refine some properties of the $L_{\infty}[1]$-algebra $\big(\Omega^{\bullet}(\mathcal{F})[1],\{\lambda_k\}\big)$ which were obtained before, often via rather lengthy arguments involving coordinate computations.

\subsection{Some applications of the formulas}
We will now demonstrate the effectiveness of the formulas obtained in Thm.~\ref{thm:first-formulas} and Thm.~\ref{thm:second-formulas}. First, we use them to analyse the $L_{\infty}[1]$-algebra $\big(\Omega^{\bullet}(\mathcal{F})[1],\{\lambda_k\}\big)$ in case the complement $G$ is involutive. Second, we describe the Kuranishi map of $\big(\Omega^{\bullet}(\mathcal{F})[1],\{\lambda_k\}\big)$. At last, we check directly that the Maurer-Cartan series $MC(\alpha)$ converges for small $\alpha\in\Gamma(T^{*}\mathcal{F})$ and we obtain an explicit expression for its limit.

\subsubsection{The transversally integrable case}
The $L_{\infty}[1]$-algebra  $\big(\Omega^{\bullet}(\mathcal{F})[1],\{\lambda_k\}\big)$ of a coisotropic submanifold $C$ depends on a choice of complement $G$ to the characteristic foliation $\mathcal{F}$. We now consider the special case in which one can choose a complement $G$ that is involutive. In that situation, the coisotropic submanifold carries another foliation $\mathcal{G}$ complementary to its characteristic foliation $\mathcal{F}$. Following \cite[\S 5]{equivalences}, we say that $C$ is transversally integrable.

It was shown in \cite[Prop.~5.3]{equivalences} that the $L_{\infty}[1]$-algebra $\big(\Omega^{\bullet}(\mathcal{F})[1],\{\lambda_k\}\big)$ associated with an involutive complement $G$ reduces to a dgL[1]a, i.e. the multibrackets $\lambda_k$ vanish for $k\geq 3$. This is not immediate from the original description \eqref{eq:multibrackets} of the multibrackets, which states 
\[
\lambda_k(\xi_1\odot\cdots\odot\xi_k)=P\left([[\cdots[\Pi_G,\xi_1],\cdots,\xi_{k-1}],\xi_k]\right).
\]
The proof of \cite[Prop.~5.3]{equivalences} is a computation in coordinates adapted simultaneously to both foliations $\mathcal{F}$ and $\mathcal{G}$. By contrast, if we make use of Thm.~\ref{thm:second-formulas} then the result is immediate.

\begin{cor}\label{cor:involutive}
Let $C\subset(M,\omega)$ be a transversally integrable coisotropic submanifold with characteristic foliation $\mathcal{F}$. Pick an involutive complement $G$. The resulting Cattaneo-Felder $L_{\infty}[1]$-algebra $\big(\Omega^{\bullet}(\mathcal{F})[1],\{\lambda_k\}\big)$ reduces to a dgL[1]a with the following multibrackets.

\vspace{0.1cm}
\noindent
(1) The unary bracket is given by 
\[
\lambda_1(\xi)=-d_{\mathcal{F}}\xi.
\]

\noindent
(2) The binary bracket is given by
\[
\lambda_{2}(\xi_1\odot\xi_2)=(-1)^{|\xi_1|+1}(d_{1,0}\xi_{1})^{\flat}\wedge(d_{1,0}\xi_{2})^{\flat}(Z).
\]
\end{cor}
\begin{proof}
Recall from \cite[Eq.~4.12]{tondeur} that the operator $d_{2,-1}:\Omega^{u,v}(C)\rightarrow\Omega^{u+2,v-1}(C)$ acts as follows on $\alpha\in\Omega^{u,v}(C)$. For $Y_1,\ldots,Y_{u+2}\in\Gamma(G)$ and $V_1,\ldots,V_{v-1}\in\Gamma(T\mathcal{F})$, we have
\begin{align}\label{eq:d2-1}
&(d_{2,-1}\alpha)(Y_1,\ldots,Y_{u+2},V_1,\ldots,V_{v-1})\\
&\hspace{1.6cm}=\sum_{1\leq i<j\leq u+2}(-1)^{i+j+u}\alpha\left(Y_1,\ldots,\widehat{Y_i},\ldots,\widehat{Y_j},\ldots,Y_{u+2},\text{pr}_{T\mathcal{F}}[Y_i,Y_j],V_1,\ldots,V_{v-1}\right).\nonumber
\end{align}
This shows that $d_{2,-1}$ vanishes when $G$ is involutive. So the result follows from Thm.~\ref{thm:second-formulas}.
\end{proof}

\subsubsection{The Kuranishi map}
We now focus our attention on the Kuranishi map of the $L_{\infty}[1]$-algebra $\big(\Omega^{\bullet}(\mathcal{F})[1],\{\lambda_k\}\big)$. It is defined as follows. Recall from the Appendix that the higher Jacobi identities relating the multibrackets of $\big(\Omega^{\bullet}(\mathcal{F})[1],\{\lambda_k\}\big)$ state in particular that
\[
\lambda_1\big(\lambda_2(\xi_1\odot\xi_2)\big)+\lambda_2\big(\lambda_1(\xi_1)\odot\xi_2\big)+(-1)^{(|\xi_1|-1)(|\xi_2|-1)}\lambda_{2}\big(\lambda_1(\xi_2)\odot\xi_1\big)=0.
\]
Since $\lambda_1$ equals the leafwise de Rham differential $d_{\mathcal{F}}$ up to sign, the following is well-defined.

\begin{defi}
The Kuranishi map of the $L_{\infty}[1]$-algebra $\big(\Omega^{\bullet}(\mathcal{F})[1],\{\lambda_k\}\big)$ is given by
\[
\text{Kr}:H^{1}(\mathcal{F})\rightarrow H^{2}(\mathcal{F}):[\xi]\mapsto\big[\lambda_{2}(\xi\odot\xi)\big].
\] 
\end{defi}

The Kuranishi map is useful because it allows one to detect obstructed first order deformations of the coisotropic submanifold $C\subset (M,\omega)$. A first order deformation of $C$ is a solution to the linearized Maurer-Cartan equation of $\big(\Omega^{\bullet}(\mathcal{F})[1],\{\lambda_k\}\big)$, i.e. a leafwise one-form $\alpha\in\Omega^{1}(\mathcal{F})$ that is $d_{\mathcal{F}}$-closed. We say that a first order deformation $\alpha$ is unobstructed if there exists a smooth path of Maurer-Cartan elements $\xi_t$ in $\big(\Omega^{\bullet}(\mathcal{F})[1],\{\lambda_k\}\big)$ such that
\begin{align*}
	\left\{
	\begin{aligned}
	&\hspace{0.2cm}\xi_{0}=0,\\
	&\left.\frac{d}{dt}\right|_{t=0}\xi_{t}=\alpha.
	\end{aligned}
	\right.
\end{align*}
The vanishing of $\text{Kr}([\alpha])$ is a necessary condition for the first order deformation $\alpha\in\Omega^{1}(\mathcal{F})$ to be unobstructed, see \cite[Thm.~11.4]{oh-park}. For this reason, the Kuranishi map of $\big(\Omega^{\bullet}(\mathcal{F})[1],\{\lambda_k\}\big)$ was studied by the author in \cite{fixed-fol}, which is concerned with (un)obstructedness in the coisotropic deformation problem. There, a convenient expression for the binary bracket $\lambda_2$ was obtained in \cite[Prop.~4.12]{fixed-fol} and as a consequence, the Kuranishi map $\text{Kr}$ was described in \cite[Cor.~4.15]{fixed-fol}. We now show that the expression for $\lambda_2$ obtained in \cite[Prop.~4.12]{fixed-fol} can be recovered easily using Thm.~\ref{thm:second-formulas}. We first have to introduce the notation appearing in \cite[Prop.~4.12]{fixed-fol}.

\begin{itemize}
	\item We denote by $\langle\!\langle -,-\rangle\!\rangle$ the duality pairing
	\[
	\hspace{1cm}\Gamma(\wedge^{k}T^{*}\mathcal{F}\otimes G)\times \Gamma(\wedge^{l}T^{*}\mathcal{F}\otimes G^{*})\rightarrow\Gamma(\wedge^{k+l}T^{*}\mathcal{F}):\big(\xi_1\otimes Y,\xi_2\otimes\eta\big)\mapsto \langle Y,\eta\rangle \xi_1\wedge\xi_2. 
	\]
	\item We denote by $\tau:\Gamma(G^{*}\otimes\wedge^{k}T^{*}\mathcal{F})\rightarrow \Gamma(\wedge^{k}T^{*}\mathcal{F}\otimes G^{*})$ the map determined by
	\begin{equation}\label{eq:tau}
	\langle \tau(\alpha)(V_1,\ldots,V_k),Y\rangle = \langle\alpha(Y), V_1\wedge\cdots\wedge V_k\rangle,
	\end{equation}
	for $\alpha\in\Gamma(G^{*}\otimes\wedge^{k}T^{*}\mathcal{F})$, $V_1,\ldots,V_k\in\Gamma(T\mathcal{F})$ and $Y\in\Gamma(G)$.
\end{itemize}

\begin{cor}\label{cor:Kur1}
Let $C\subset(M,\omega)$ be coisotropic with characteristic foliation $\mathcal{F}$ and let $G$ be a complement to $T\mathcal{F}$. The binary bracket $\lambda_2$ of the resulting Cattaneo-Felder $L_{\infty}[1]$-algebra $\big(\Omega^{\bullet}(\mathcal{F})[1],\{\lambda_k\}\big)$ acts as follows on leafwise one-forms $\xi_1,\xi_2\in\Omega^{1}(\mathcal{F})$:
\begin{equation}\label{eq:binary}
\lambda_{2}(\xi_1\odot\xi_2)=\big\langle\!\big\langle \big(\text{Id}\otimes Z^{\sharp}\big)\big(\tau(d_{1,0}\xi_1)\big),\tau(d_{1,0}\xi_2)\big\rangle\!\big\rangle.
\end{equation}
\end{cor}
\begin{proof}
By Thm.~\ref{thm:second-formulas}, we only need to check that
\begin{equation}\label{eq:to-prove}
(d_{1,0}\xi_1)^{\flat}\wedge(d_{1,0}\xi_2)^{\flat}(Z)=\big\langle\!\big\langle \big(\text{Id}\otimes Z^{\sharp}\big)\big(\tau(d_{1,0}\xi_1)\big),\tau(d_{1,0}\xi_2)\big\rangle\!\big\rangle.
\end{equation}
We may assume there exist $\gamma_1,\gamma_2\in\Gamma(G^{*})$, $\alpha_1,\alpha_2\in\Gamma(T^{*}\mathcal{F})$ and $Z_1,Z_2\in\Gamma(G)$ such that
\begin{align*}
	\left\{
	\begin{aligned}
	&d_{1,0}\xi_1=\gamma_1\otimes\alpha_1,\\
	&d_{1,0}\xi_2=\gamma_2\otimes\alpha_2,\\
	&Z=Z_1\wedge Z_2.
	\end{aligned}
	\right.
\end{align*}
It then follows from a straightforward computation that
\begin{align*}
\big\langle\!\big\langle \big(\text{Id}\otimes Z^{\sharp}\big)\big(\tau(d_{1,0}\xi_1)\big),\tau(d_{1,0}\xi_2)\big\rangle\!\big\rangle&=\big\langle\!\big\langle \alpha_1\otimes Z^{\sharp}(\gamma_1),\alpha_2\otimes\gamma_2 \big\rangle\!\big\rangle\\
&=Z(\gamma_1,\gamma_2)\alpha_1\wedge\alpha_2\\
&=\big(\gamma_1(Z_1)\gamma_2(Z_2)-\gamma_1(Z_2)\gamma_2(Z_1)\big)\alpha_1\wedge\alpha_2\\
&=(\gamma_1\otimes\alpha_1)^{\flat}\wedge(\gamma_2\otimes\alpha_2)^{\flat}(Z_1\wedge Z_2)\\
&=(d_{1,0}\xi_1)^{\flat}\wedge(d_{1,0}\xi_2)^{\flat}(Z).
\end{align*}
This shows that the equation \eqref{eq:to-prove} holds, which finishes the proof of the statement.
\end{proof}

The Kuranishi map $\text{Kr}:H^{1}(\mathcal{F})\rightarrow H^{2}(\mathcal{F})$ is induced in cohomology by the binary bracket described in \eqref{eq:binary}. While the latter clearly depends on the choice of complement $G$, it was shown in \cite[Cor.~4.15]{fixed-fol} that one obtains a canonical description for the former after passing to cohomology. We state the result here and refer to \cite{fixed-fol} for details. We need the following.

\begin{itemize}
	\item The cohomology groups $H^{\bullet}(\mathcal{F},N\mathcal{F})$ and $H^{\bullet}(\mathcal{F},N^{*}\mathcal{F})$ are variations with non-trivial coefficients of the leafwise de Rham cohomology introduced in \S\ref{sec:one}. They are defined as follows. The normal bundle $N\mathcal{F}:=TC/T\mathcal{F}$ has a canonical flat $T\mathcal{F}$-connection, called the Bott connection $\nabla$, which is defined by
	\[
	\nabla_{X}\overline{Y}:=\overline{[X,Y]},\hspace{0.5cm}X\in\Gamma(T\mathcal{F}),\overline{Y}\in\Gamma(N\mathcal{F}).
	\]
	We get a complex $\big(\Gamma(\wedge^{\bullet}T^{*}\mathcal{F}\otimes N\mathcal{F},d_{\nabla}\big)$ with cohomology groups $H^{\bullet}(\mathcal{F},N\mathcal{F})$. The Bott connection induces a dual connection $\nabla^{*}$ on $N^{*}\mathcal{F}\cong T\mathcal{F}^{0}$, via the Leibniz rule
	\[
	\hspace{0.5cm}X\langle \overline{Y},\beta\rangle=\langle\nabla_{X}\overline{Y},\beta\rangle+\langle \overline{Y},\nabla^{*}_{X}\beta\rangle,\hspace{0.5cm}X\in\Gamma(T\mathcal{F}),\overline{Y}\in\Gamma(N\mathcal{F}),\beta\in\Gamma(N^{*}\mathcal{F}).
	\]
	This yields a complex $\big(\Gamma(\wedge^{\bullet}T^{*}\mathcal{F}\otimes N^{*}\mathcal{F},d_{\nabla^*}\big)$ with cohomology groups $H^{\bullet}(\mathcal{F},N^{*}\mathcal{F})$. 
	\item The presymplectic form $\omega_C$ defines a bundle isomorphism $\omega_C^{\flat}:N\mathcal{F}\rightarrow N^{*}\mathcal{F}$, which is compatible with the connections $\nabla$ and $\nabla^{*}$. It follows that we get an isomorphism 
	\[
	[\text{Id}\otimes\omega_{C}^{\flat}]:H^{\bullet}(\mathcal{F},N\mathcal{F})\overset{\sim}{\longrightarrow} H^{\bullet}(\mathcal{F},N^{*}\mathcal{F}).
	\]
	We also have a natural pairing $\langle\!\langle -,-\rangle\!\rangle:H^{k}(\mathcal{F},N\mathcal{F})\times H^{l}(\mathcal{F},N^{*}\mathcal{F})\rightarrow H^{k+l}(\mathcal{F})$. 
	\item There is a canonical transverse differentiation map $d_{\nu}:H^{k}(\mathcal{F})\rightarrow H^{k}(\mathcal{F},N^{*}\mathcal{F})$, which is obtained as follows. Given a class $[\xi]\in H^{k}(\mathcal{F})$, the map is defined by taking any extension $\widetilde{\xi}\in\Omega^{k}(C)$ of $\xi$ and projecting $d\widetilde{\xi}\in\Omega^{k+1}(C)$ onto $\Gamma(\wedge^{k}T^{*}\mathcal{F}\otimes N^{*}\mathcal{F})$.
\end{itemize}

\begin{cor}\label{cor:Kur2}
The Kuranishi map of $\big(\Omega^{\bullet}(\mathcal{F})[1],\{\lambda_k\}\big)$ is given canonically by
\[
Kr:H^{1}(\mathcal{F})\rightarrow H^{2}(\mathcal{F}):[\xi]\mapsto -\Big\langle\!\Big\langle \left(\big[\text{Id}\otimes(\omega_{C}^{\flat})^{-1}\big]\circ d_{\nu}\right)[\xi],d_{\nu}[\xi] \Big\rangle\!\Big\rangle.
\]
\end{cor}

In particular, we see that $\ker(d_{\nu})$ is contained in $\ker(\text{Kr})$. This seems to suggest that first order deformations $\xi\in\Omega^{1}(\mathcal{F})$ which give rise to a cohomology class $[\xi]\in\ker(d_{\nu})$ may be unobstructed. In \cite[Thm.~3.5]{fixed-fol}, this was indeed shown to be the case when the coisotropic submanifold $C$ is compact. Geometrically, the first order deformations $\xi\in\Omega^{1}(\mathcal{F})$ for which $[\xi]\in\ker(d_{\nu})$ are the directions along which one can deform the coisotropic submanifold $C$ without changing the diffeomorphism type of its characteristic foliation, see \cite[Def.~2.11]{fixed-fol}.

\subsubsection{Convergence of the Maurer-Cartan series}

In Prop.~\ref{prop:def-coiso} we recalled a result by Sch\"{a}tz-Zambon \cite{fiberwise} showing that the Maurer-Cartan series of a degree zero element $\alpha\in\Gamma(T^{*}\mathcal{F})$ in the $L_{\infty}[1]$-algebra 
$\big(\Omega^{\bullet}(\mathcal{F})[1],\{\lambda_k\}\big)$ converges, provided that $\alpha$ is small enough. In more detail, they showed that the series 
\[
MC(\alpha):=\sum_{k\geq 1}\frac{1}{k!}P\left([[\cdots[\Pi_G,\alpha],\cdots,\alpha],\alpha]\right)
\]
converges pointwise to the  $P\big((\phi^{\alpha})_{*}\Pi_G\big)\in\Gamma(\wedge^{2}T^{*}\mathcal{F})$ provided that $\text{Graph}(-\alpha)$ is contained in the neighborhood $U$. This is done by a computational argument in local coordinates.

In the following, we will use the explicit expressions for the multibrackets $\lambda_k$ obtained in Thm.~\ref{thm:second-formulas} to prove a variation of the above result. We will show in a coordinate-free way that the Maurer-Cartan series $MC(\alpha)$ converges for small $\alpha\in\Gamma(T^{*}\mathcal{F})$. On one hand, our restriction on the size of the section $\alpha\in\Gamma(T^{*}\mathcal{F})$ is of a more technical nature. On the other hand, we obtain an explicit expression for the limit of the Maurer-Cartan series $MC(\alpha)$.

\vspace{0.2cm}

Before stating our result, we recall some well-known facts from matrix analysis which are taken from \cite{matrix}. Let $A\in\text{Mat}(n,\mathbb{R})$ be a square matrix with spectrum $\sigma(A)$. We denote by
\begin{equation}\label{eq:spectral}
\rho(A):=\max\{|\lambda|:\lambda\in\sigma(A)\}
\end{equation}
the spectral radius of the matrix $A$. We say that a sequence of matrices $(A_k)$ converges if it converges for any norm on $\text{Mat}(n,\mathbb{R})$. We say that a series of matrices $\sum_{k\geq 0}A_{k}$ converges if its sequence of partial sums converges. Let us now recall the following auxiliary result.

\begin{lemma}\label{lem:convergence}
Let $A\in\text{Mat}(n,\mathbb{R})$ be a square matrix such that $\rho(A)<1$. Then the series $\sum_{k\geq 0}A^{k}$ converges, the matrix $I-A$ is invertible and we have $\sum_{k\geq 0}A^{k}=(I-A)^{-1}$.
\end{lemma}
\begin{proof}
The scalar power series $\sum_{k\geq 0}z^{k}$ has radius of convergence equal to $1$. It then follows from \cite[Thm.~5.6.15]{matrix} that the matrix series $\sum_{k\geq 0}A^{k}$ converges, because $\rho(A)<1$. Next, the fact that $\rho(A)<1$ implies that $1$ is not an eigenvalue of $A$. Therefore, the matrix $I-A$ is invertible. Finally, note that for all $N\in\mathbb{N}$ we have
\begin{equation}\label{eq:matrices}
(I-A)\Big(\sum_{k= 0}^{N}A^{k}\Big)=\sum_{k= 0}^{N}A^{k}-\sum_{k= 1}^{N+1}A^{k}=I-A^{N+1}.
\end{equation}
Since $\rho(A)<1$, we have that $A^{N}\rightarrow 0$ as $N\rightarrow\infty$. See for instance \cite[Thm.~5.6.12]{matrix}. Hence, taking the limit for $N\rightarrow\infty$ in the equality \eqref{eq:matrices}, we obtain that $\sum_{k\geq 0}A^{k}=(I-A)^{-1}$.
\end{proof}

We now return to the problem of studying the Maurer-Cartan series $MC(\alpha)$ associated with a degree zero element $\alpha\in\Gamma(T^{*}\mathcal{F})$ in the $L_{\infty}[1]$-algebra $\big(\Omega^{\bullet}(\mathcal{F})[1],\{\lambda_k\}\big)$. We restrict to sections $\alpha\in\Gamma(T^{*}\mathcal{F})$ that are small, in a sense we now make precise. Recall from Def.~\ref{def:Z} that we have a bivector field $Z\in\Gamma(\wedge^{2}G)$. Given  $\alpha\in\Gamma(T^{*}\mathcal{F})$, we obtain an endomorphism
\[
Z^{\sharp}(d_{2,-1}\alpha)^{\flat}:G\rightarrow G.
\]
We will require that $\alpha\in\Gamma(T^{*}\mathcal{F})$ is small in the sense that for all $x\in C$, we have
\begin{equation}\label{eq:spectral-radius}
\rho\big(Z^{\sharp}_{x}(d_{2,-1}\alpha)_{x}^{\flat}\big)<1.
\end{equation}
Here $\rho$ denotes the spectral radius, introduced in \eqref{eq:spectral}. By Lemma~\ref{lem:convergence}, it then follows that
\begin{equation}\label{eq:convergence}
\sum_{k\geq0}\big(Z^{\sharp}_{x}(d_{2,-1}\alpha)_{x}^{\flat}\big)^{k}=\big(\text{Id}-Z^{\sharp}_{x}(d_{2,-1}\alpha)_{x}^{\flat}\big)^{-1}.
\end{equation}

\begin{remark}
Note that for $\alpha\in\Gamma(T^{*}\mathcal{F})$, we have that $(d_{2,-1}\alpha)_{x}$ only depends on the value of $\alpha$ at $x\in C$. Hence, the requirement \eqref{eq:spectral-radius} is a pointwise condition on $\alpha\in\Gamma(T^{*}\mathcal{F})$. 
\end{remark}

We can now state our result regarding convergence of the Maurer-Cartan series. Recall that $\tau:\Gamma(G^{*}\otimes\wedge^{k}T^{*}\mathcal{F})\rightarrow \Gamma(\wedge^{k}T^{*}\mathcal{F}\otimes G^{*})$ denotes the natural identification from \eqref{eq:tau}. 

\begin{cor}\label{cor:convergence}
Let $C\subset(M,\omega)$ be coisotropic with characteristic foliation $\mathcal{F}$ and let $G$ be a complement to $T\mathcal{F}$. Let $\big(\Omega^{\bullet}(\mathcal{F})[1],\{\lambda_k\}\big)$ be the resulting Cattaneo-Felder $L_{\infty}[1]$-algebra. Assume that $\alpha\in\Gamma(T^{*}\mathcal{F})$ is such that for all $x\in C$, we have
\[
\rho\big(Z^{\sharp}_{x}(d_{2,-1}\alpha)_{x}^{\flat}\big)<1.
\]
Then the Maurer-Cartan series $MC(\alpha)$ converges pointwise. Its limit $MC(\alpha)\in\Gamma(\wedge^{2}T^{*}\mathcal{F})$ is determined by the fact that $MC(\alpha)^{\flat}:T\mathcal{F}\rightarrow T^{*}\mathcal{F}$ is given by
\[
-(d_{\mathcal{F}}\alpha)^{\flat}+(d_{1,0}\alpha)^{\flat}\big(\text{Id}-Z^{\sharp}(d_{2,-1}\alpha)^{\flat}\big)^{-1}Z^{\sharp}(\tau(d_{1,0}\alpha))^{\flat}.
\]
\end{cor}

Before we prove Cor.~\ref{cor:convergence}, we establish an auxiliary result.

\begin{lemma}\label{lem:flat}
For all $\xi_1,\xi_2\in\Omega^{1}(\mathcal{F})$ and any bivector field $W\in\Gamma(\wedge^{2}G)$, we have
\[
\big((d_{1,0}\xi_1)^{\flat}\wedge(d_{1,0}\xi_2)^{\flat}(W)\big)^{\flat}=(d_{1,0}\xi_1)^{\flat}W^{\sharp}(\tau(d_{1,0}\xi_2))^{\flat}+(d_{1,0}\xi_2)^{\flat}W^{\sharp}(\tau(d_{1,0}\xi_1))^{\flat}.
\]
\end{lemma}
\begin{proof}
If $r:\Omega^{\bullet}(C)\rightarrow\Omega^{\bullet}(\mathcal{F})$ denotes the restriction of forms to the leaves of $\mathcal{F}$, then
\[
(d_{1,0}\xi_1)^{\flat}\wedge(d_{1,0}\xi_2)^{\flat}(W)=r\big((d\xi_1)^{\flat}\wedge(d\xi_2)^{\flat}(W)\big).
\]
It follows that 
\begin{align}\label{eq:pr}
	\big((d_{1,0}\xi_1)^{\flat}\wedge(d_{1,0}\xi_2)^{\flat}(W)\big)^{\flat}&=\text{pr}_{T^{*}\mathcal{F}}\left.\big((d\xi_1)^{\flat}\wedge(d\xi_2)^{\flat}(W)\big)^{\flat}\right|_{T\mathcal{F}}\nonumber\\
	&=\text{pr}_{T^{*}\mathcal{F}}\left.\big(\mathcal{K}(\iota_{W})_{2}(d\xi_1\odot d\xi_2)\big)^{\flat}\right|_{T\mathcal{F}}\nonumber\\
	&=-~\text{pr}_{T^{*}\mathcal{F}}\left.\left((d\xi_1)^{\flat}W^{\sharp}(d\xi_2)^{\flat}+(d\xi_2)^{\flat}W^{\sharp}(d\xi_1)^{\flat}\right)\right|_{T\mathcal{F}},
\end{align}
using Lemma~\ref{lem:koszul-bracket} in the second equality and equation \eqref{eq:two-forms} in the last equality. The bundle maps $(d\xi_1)^{\flat}:TC\rightarrow T^{*}C$ and $(d\xi_2)^{\flat}:TC\rightarrow T^{*}C$ can be represented by block matrices with respect to the decompositions $TC=T\mathcal{F}\oplus G$ and $T^{*}C=T^{*}\mathcal{F}\oplus G^{*}$. As shown in the proof of \cite[Cor.~1.23]{coiso-presI}, these matrices are given by

\begin{minipage}{0.5\textwidth}
\vspace{0.2cm}
\[
\begin{blockarray}{ccc}
	& T\mathcal{F} & G \\
	\begin{block}{c(cc)}
		T^{*}\mathcal{F} & (d_{\mathcal{F}}\xi_1)^{\flat} & (d_{1,0}\xi_1)^{\flat} \\
		G^{*} & -\tau(d_{1,0}\xi_1)^{\flat} &  (d_{2,-1}\xi_1)^{\flat}\\
	\end{block}
\end{blockarray}~,
\]
\end{minipage}
\begin{minipage}{0.3\textwidth}
	\[
	\begin{blockarray}{ccc}
		& T\mathcal{F} & G \\
		\begin{block}{c(cc)}
			T^{*}\mathcal{F} & (d_{\mathcal{F}}\xi_2)^{\flat} & (d_{1,0}\xi_2)^{\flat} \\
			G^{*} & -\tau(d_{1,0}\xi_2)^{\flat} &  (d_{2,-1}\xi_2)^{\flat}\\
		\end{block}
	\end{blockarray}~.
	\]
\end{minipage}

\noindent
It follows that the equality \eqref{eq:pr} is in fact given by
\[
\big((d_{1,0}\xi_1)^{\flat}\wedge(d_{1,0}\xi_2)^{\flat}(W)\big)^{\flat}=(d_{1,0}\xi_1)^{\flat}W^{\sharp}(\tau(d_{1,0}\xi_2))^{\flat}+(d_{1,0}\xi_2)^{\flat}W^{\sharp}(\tau(d_{1,0}\xi_1))^{\flat}.\qedhere
\]
\end{proof}

\begin{proof}[Proof of Cor.~\ref{cor:convergence}]
We use the formulas from Thm.~\ref{thm:second-formulas} to analyse the Maurer-Cartan series
\[
MC(\alpha)=\sum_{k\geq 1}\frac{1}{k!}\lambda_{k}(\alpha\odot\cdots\odot\alpha).
\]
\begin{enumerate}
	\item Since $\lambda_1=-d_{\mathcal{F}}$, we have
	\begin{equation}\label{eq:unary-bracket}
	\lambda_1(\alpha)^{\flat}=-(d_{\mathcal{F}}\alpha)^{\flat}.
	\end{equation}
	\item Next, using Lemma~\ref{lem:flat} we have
	\begin{align}\label{eq:binary-bracket}
	\frac{1}{2}\lambda_{2}(\alpha\odot\alpha)^{\flat}&=\Big(\frac{1}{2}(d_{1,0}\alpha)^{\flat}\wedge(d_{1,0}\alpha)^{\flat}(Z)\Big)^{\flat}\nonumber\\
	&=(d_{1,0}\alpha)^{\flat}Z^{\sharp}(\tau(d_{1,0}\alpha))^{\flat}.
	\end{align}
	\item For $k\geq 3$, we have
	\begin{align}\label{eq:higher-brackets}
	&\frac{1}{k!}\lambda_{k}(\alpha\odot\cdots\odot\alpha)^{\flat}\nonumber\\
	&\hspace{0.5cm}=\frac{(-1)^{k}}{k!}\binom{k}{2}\left((d_{1,0}\alpha)^{\flat}\wedge(d_{1,0}\alpha)^{\flat}\left(\wedge^{2}Z^{\sharp}\big(e^{R_Z}\big)_{k-2}(d_{2,-1}\alpha\odot\cdots\odot d_{2,-1}\alpha)\right)\right)^{\flat}\nonumber\\
	&\hspace{0.5cm}=\frac{(-1)^{k}}{(k-2)!}(d_{1,0}\alpha)^{\flat}\left(\wedge^{2}Z^{\sharp}\big(e^{R_Z}\big)_{k-2}(d_{2,-1}\alpha\odot\cdots\odot d_{2,-1}\alpha)\right)^{\sharp}(\tau(d_{1,0}\alpha))^{\flat}\nonumber\\
	&\hspace{0.5cm}=\frac{(-1)^{k+1}}{(k-2)!}(d_{1,0}\alpha)^{\flat}Z^{\sharp}\big(e^{R_Z}\big)_{k-2}(d_{2,-1}\alpha\odot\cdots\odot d_{2,-1}\alpha)^{\flat}Z^{\sharp}(\tau(d_{1,0}\alpha))^{\flat}\nonumber\\
	&\hspace{0.5cm}=(d_{1,0}\alpha)^{\flat}Z^{\sharp}(d_{2,-1}\alpha)^{\flat}Z^{\sharp}\cdots (d_{2,-1}\alpha)^{\flat}Z^{\sharp}(d_{2,-1}\alpha)^{\flat}Z^{\sharp}(\tau(d_{1,0}\alpha))^{\flat}\nonumber\\
	&\hspace{0.5cm}=(d_{1,0}\alpha)^{\flat}\big(Z^{\sharp}(d_{2,-1}\alpha)^{\flat}\big)^{k-2}Z^{\sharp}(\tau(d_{1,0}\alpha))^{\flat},
	\end{align}
	using Lemma~\ref{lem:flat} in the second equality and equation \eqref{eq:two-forms} in the fourth equality.
\end{enumerate}
We now sum the contributions in \eqref{eq:unary-bracket}, \eqref{eq:binary-bracket} and \eqref{eq:higher-brackets} at a point $x\in C$, under the assumption that $\alpha\in\Gamma(T^{*}\mathcal{F})$ satisfies
$
\rho\big(Z^{\sharp}_{x}(d_{2,-1}\alpha)_{x}^{\flat}\big)<1.
$
 Recall from \eqref{eq:convergence} that this assumption implies
\[
\sum_{k\geq0}\big(Z^{\sharp}_{x}(d_{2,-1}\alpha)_{x}^{\flat}\big)^{k}=\big(\text{Id}-Z^{\sharp}_{x}(d_{2,-1}\alpha)_{x}^{\flat}\big)^{-1}.
\] 
This in turn shows that the Maurer-Cartan series $MC(\alpha)$ is pointwise convergent. Its limit $MC(\alpha)\in\Gamma(\wedge^{2}T^{*}\mathcal{F})$ is determined by
\begin{align*}
MC(\alpha)^{\flat}&=-(d_{\mathcal{F}}\alpha)^{\flat}+(d_{1,0}\alpha)^{\flat}Z^{\sharp}(\tau(d_{1,0}\alpha))^{\flat}+\sum_{k\geq 3}(d_{1,0}\alpha)^{\flat}\big(Z^{\sharp}(d_{2,-1}\alpha)^{\flat}\big)^{k-2}Z^{\sharp}(\tau(d_{1,0}\alpha))^{\flat}\\
&=-(d_{\mathcal{F}}\alpha)^{\flat}+(d_{1,0}\alpha)^{\flat}Z^{\sharp}(\tau(d_{1,0}\alpha))^{\flat}+\sum_{k\geq 1}(d_{1,0}\alpha)^{\flat}\big(Z^{\sharp}(d_{2,-1}\alpha)^{\flat}\big)^{k}Z^{\sharp}(\tau(d_{1,0}\alpha))^{\flat}\\
&=-(d_{\mathcal{F}}\alpha)^{\flat}+(d_{1,0}\alpha)^{\flat}\Big(\sum_{k\geq 0}\big(Z^{\sharp}(d_{2,-1}\alpha)^{\flat}\big)^{k}\Big)Z^{\sharp}(\tau(d_{1,0}\alpha))^{\flat}\\
&=-(d_{\mathcal{F}}\alpha)^{\flat}+(d_{1,0}\alpha)^{\flat}\big(\text{Id}-Z^{\sharp}(d_{2,-1}\alpha)^{\flat}\big)^{-1}Z^{\sharp}(\tau(d_{1,0}\alpha))^{\flat}.\qedhere
\end{align*}
\end{proof}

\begin{remark}
i) If the complement $G$ is involutive, then the $L_{\infty}[1]$-algebra $\big(\Omega^{\bullet}(\mathcal{F})[1],\{\lambda_k\}\big)$ reduces to a dgL[1]a by Cor.~\ref{cor:involutive}. In that case, the Maurer-Cartan series $MC(\alpha)$ is a finite sum, hence convergence is guaranteed for all $\alpha\in\Gamma(T^{*}\mathcal{F})$. Note that $MC(\alpha)\in\Gamma(\wedge^{2}T^{*}\mathcal{F})$ is determined by the much simpler equation
\[
MC(\alpha)^{\flat}=-(d_{\mathcal{F}}\alpha)^{\flat}+(d_{1,0}\alpha)^{\flat}Z^{\sharp}(\tau(d_{1,0}\alpha))^{\flat}.
\]

\noindent
ii) Cor.~\ref{cor:convergence} is consistent with \cite[Cor.~1.24]{coiso-presI}. There we proved another result concerning the Maurer-Cartan equation of $\big(\Omega^{\bullet}(\mathcal{F})[1],\{\lambda_k\}\big)$, without having explicit knowledge of the multibrackets $\lambda_k$ but relying on deformation theory of the presymplectic form $\omega_C$ instead. We showed that for $\alpha\in\Gamma(T^{*}\mathcal{F})$ such that $\text{Graph}(-\alpha)\subset U$ and $\text{Id}-Z^{\sharp}(d_{2,-1}\alpha)^{\flat}$ is invertible,
\[
\alpha\in MC\big(\Omega^{\bullet}(\mathcal{F})[1],\{\lambda_k\}\big)\Leftrightarrow -(d_{\mathcal{F}}\alpha)^{\flat}+(d_{1,0}\alpha)^{\flat}\big(\text{Id}-Z^{\sharp}(d_{2,-1}\alpha)^{\flat}\big)^{-1}Z^{\sharp}(\tau(d_{1,0}\alpha))^{\flat}=0.
\]
\end{remark}

\section{Equivalence with the Oh-Park $L_{\infty}[1]$-algebra}\label{sec:three}

The previous section was devoted to the Cattaneo-Felder $L_{\infty}[1]$-algebra $(\Omega^{\bullet}(\mathcal{F})[1],\{\lambda_k\})$ of a coisotropic submanifold $C\subset(M,\omega)$. On the other hand, the work by Oh-Park \cite{oh-park} also assigns an $L_{\infty}[1]$-algebra $(\Omega^{\bullet}(\mathcal{F})[1],\{\mu_k\})$ to a coisotropic submanifold $C\subset(M,\omega)$. It seems widely accepted that these $L_{\infty}[1]$-algebras agree \cite{cattaneo-felder}, \cite{kieserman}, \cite{BFV},  \cite{fiberwise}, \cite{equivalences} but a proof is hard to find in the literature. The first ArXiv version of the paper \cite{jacobi} argues in Appendix D that the aforementioned $L_{\infty}[1]$-algebras coincide, via an involved computation in local coordinates. That argument however does not appear in the published version of \cite{jacobi}. Instead, in \cite[\S5 and Appendix B]{jacobi} a Cattaneo-Felder-like $L_{\infty}[1]$-algebra is assigned to certain coisotropic submanifolds in contact geometry and the authors show that its multibrackets can also be described by Oh-Park-like formulas. The proof in question is again an intricate computation in local coordinates. The aim of the present section is to prove in an invariant way that, given a coisotropic submanifold $C$ of a symplectic manifold $(M,\omega)$, the Cattaneo-Felder $L_{\infty}[1]$-algebra $(\Omega^{\bullet}(\mathcal{F})[1],\{\lambda_k\})$ agrees with the Oh-Park $L_{\infty}[1]$-algebra $(\Omega^{\bullet}(\mathcal{F})[1],\{\mu_k\})$. We hope this invariant interpretation of the coordinate computations carried out before will provide more insight into the matter. Along the way, we moreover pay close attention to the sign conventions that are needed in order to make sure that these $L_{\infty}[1]$-algebras coincide.

\subsection{The Oh-Park $L_{\infty}[1]$-algebra}
We recall how Oh-Park \cite{oh-park} attached an $L_{\infty}[1]$-algebra to a coisotropic submanifold $C\subset(M,\omega)$. Our standing assumptions are the same as in \S\ref{sec:one}. 

\vspace{0.1cm}
\boxed{
	\parbox{400pt}{
	Let $C\subset(M,\omega)$ be a coisotropic submanifold with presymplectic form $\omega_{C}\in\Omega^{2}(C)$ and characteristic foliation $\mathcal{F}$. Below, we use the following pieces of notation.
		\begin{itemize}
			\item $G$ is a complement to the characteristic distribution $T\mathcal{F}$, i.e. $TC=T\mathcal{F}\oplus G$.
			\item $p:(U,\Omega_G)\rightarrow C$ is the assocated Gotay local model.
			\item $Z\in\Gamma(\wedge^{2}G)$ is defined by $Z^{\sharp}:=-\big(\omega_C|_{G}^{\flat}\big)^{-1}$.
			\item $G^{\sharp}=\big((dp)^{-1}(T\mathcal{F})\big)^{\Omega_G}$ is a partial Ehresmann connection on $p:U\rightarrow (C,G)$.
		\end{itemize}
}} 
\vspace{0.1cm}

To define the multibrackets of the Oh-Park $L_{\infty}[1]$-algebra $(\Omega^{\bullet}(\mathcal{F})[1],\{\mu_k\})$, we need to introduce some additional concepts. The first one detects if the complement $G$ is involutive.

\begin{defi}
The curvature $F\in\Gamma(\wedge^{2}G^{*}\otimes T\mathcal{F})$ of the complement $G$ is given by
\[
F(Y_1,Y_2)=\text{pr}_{T\mathcal{F}}[Y_1,Y_2],\hspace{0.5cm} Y_1,Y_2\in\Gamma(G).
\]
Here $\text{pr}_{T\mathcal{F}}:TC\rightarrow T\mathcal{F}$ denotes the projection in the direct sum $TC=T\mathcal{F}\oplus G$.
\end{defi}

Clearly, the curvature $F$ vanishes exactly when the distribution $G$ is involutive. Rather than using $F$ directly, we will use a different tensor $F^{\sharp}$ obtained out of $F$ using $Z^{\sharp}:G^{*}\overset{\sim}{\rightarrow}G$.

\begin{defi}
We define $F^{\sharp}\in\Gamma(G\otimes G^{*}\otimes T\mathcal{F})$ by setting
\[
F^{\sharp}(\eta,Y)=F\big(Z^{\sharp}(\eta),Y\big),\hspace{0.5cm}\eta\in\Gamma(G^{*}), Y\in\Gamma(G).
\]
\end{defi}

\begin{remark}\label{rem:contraction}
We can contract leafwise de Rham forms with $F^{\sharp}$ as follows. For $\xi\in\Gamma(\wedge^{k}T^{*}\mathcal{F})$, we define the contraction $\iota_{F^{\sharp}}\xi\in\Gamma(G\otimes G^{*}\otimes\wedge^{k-1}T^{*}\mathcal{F})$ by setting
\[
(\iota_{F^{\sharp}}\xi)(\eta,Y,V_1,\ldots,V_{k-1})=\xi\big(F^{\sharp}(\eta,Y),V_1,\ldots,V_{k-1}\big),
\]
where $\eta\in\Gamma(G^{*}),Y\in\Gamma(G)$ and $V_1,\ldots,V_{k-1}\in\Gamma(T\mathcal{F})$.
\end{remark}

The reason for using $F^{\sharp}$ instead of $F$ is that we have the natural isomorphism
\begin{equation}\label{eq:iso-end}
G\otimes G^{*}\overset{\sim}{\longrightarrow}\text{End}(G^{*}):Y\otimes\eta\mapsto \Big(\alpha\mapsto \alpha(Y)\eta\Big).
\end{equation}
Transporting the composition on $\text{End}(G^{*})$ under this isomorphism  yields the following.

\begin{lemma}
There is a natural composition on $G\otimes G^{*}$ given by
\[
(Y_1\otimes\eta_1)\circ (Y_2\otimes\eta_2)=\eta_{2}(Y_1)Y_2\otimes\eta_1.
\]
\end{lemma}
\begin{proof}
The composition $(Y_1\otimes\eta_1)\circ (Y_2\otimes\eta_2)$ is the endomorphism of $G^{*}$ satisfying
\[
(Y_1\otimes\eta_1)\circ (Y_2\otimes\eta_2)(\alpha)=\alpha(Y_2)\eta_{2}(Y_1)\eta_1,\hspace{0.5cm}\alpha\in G^{*}.\qedhere
\]
\end{proof}

We extend the composition on $G\otimes G^{*}$ bilinearly over $\wedge^{\bullet}T^{*}\mathcal{F}$ to obtain the following.

\begin{defi}
For $\theta_1\in\Gamma(G\otimes G^{*}\otimes\wedge^{k}T^{*}\mathcal{F})$ and $\theta_2\in\Gamma(G\otimes G^{*}\otimes\wedge^{l}T^{*}\mathcal{F})$, we can define the composition $\theta_1\circ\theta_2\in\Gamma(G\otimes G^{*}\otimes\wedge^{k+l}T^{*}\mathcal{F})$ by setting
\[
(Y_1\otimes\eta_1\otimes\xi_1)\circ(Y_2\otimes\eta_2\otimes\xi_2)=\eta_2(Y_1)Y_2\otimes\eta_1\otimes(\xi_1\wedge\xi_2).
\]
\end{defi}

It is clear that $G\otimes G^{*}\cong\text{End}(G^{*})$ acts on $G^{*}$. We extend this action $\wedge^{\bullet}T^{*}\mathcal{F}$-bilinearly.

\begin{defi}
Given $\theta\in\Gamma(G\otimes G^{*}\otimes\wedge^{k}T^{*}\mathcal{F})$ and $\lambda\in\Gamma(G^{*}\otimes\wedge^{l}T^{*}\mathcal{F})$, we can define the evaluation $\theta(\lambda)\in\Gamma(G^{*}\otimes\wedge^{k+l}T^{*}\mathcal{F})$ by setting
\[
(Y\otimes\eta\otimes\xi_1)(\alpha\otimes\xi_2)=\alpha(Y)\eta\otimes(\xi_1\wedge\xi_2).
\]
\end{defi}

At last, we define the following pairing using the bivector field $Z\in\Gamma(\wedge^{2}G)$.

\begin{defi}
For $\lambda_1\in\Gamma(G^{*}\otimes\wedge^{k}T^{*}\mathcal{F})$ and $\lambda_2\in\Gamma(G^{*}\otimes\wedge^{l}T^{*}\mathcal{F})$, we introduce the pairing $\langle\lambda_1,\lambda_2\rangle_{Z}\in\Gamma(\wedge^{k+l}T^{*}\mathcal{F})$ by setting
\[
\langle \eta_1\otimes\xi_1,\eta_2\otimes\xi_2\rangle_{Z}=\eta_1\big(Z^{\sharp}(\eta_2)\big)\xi_1\wedge\xi_2.
\]
\end{defi}

All objects and operations introduced so far are defined globally on the coisotropic submanifold $C\subset(M,\omega)$. The last operation that is needed to introduce the Oh-Park $L_{\infty}[1]$-algebra $(\Omega^{\bullet}(\mathcal{F})[1],\{\mu_k\})$ is only defined locally. Choose coordinates $(q_1,\ldots,q_{n-k},y_1,\ldots,y_{2k})$ on $C$ which are adapted to the foliation $\mathcal{F}$, in the sense that
\[
T\mathcal{F}=\text{Span}\{\partial_{q_1},\ldots,\partial_{q_{n-k}}\}.
\]
Denoting by $(p_1,\ldots,p_{n-k})$ the conjugate coordinates of $(q_1,\ldots,q_{n-k})$ on $T^{*}\mathcal{F}$, we obtain a coordinate chart $(q_1,\ldots,q_{n-k},y_1,\ldots,y_{2k},p_1,\ldots,p_{n-k})$ on $T^{*}\mathcal{F}$. Recall from Lemma~\ref{lem:ehresmann} that the partial Ehresmann connection $G^{\sharp}$ on $p:U\rightarrow (C,G)$ gives rise to a direct sum
\[
TU=G^{\sharp}\oplus(dp)^{-1}(T\mathcal{F}).
\]
We introduce a subbundle $E^{\sharp}\subset TU$ which is only defined in the chart we are considering.

\begin{defi}
We define $E^{\sharp}\subset TU$ by setting
$
E^{\sharp}=\text{Span}\{\partial_{q_1},\ldots,\partial_{q_{n-k}}\}.
$
Note that
\[
TU=G^{\sharp}\oplus E^{\sharp}\oplus V,
\]
where $V$ is the vertical bundle of $p:T^{*}\mathcal{F}\rightarrow C$. Let $\pi_{V}:TU\rightarrow V$ be the vertical projection.
\end{defi}

We can now define the vertical derivative of sections $\alpha\in\Gamma(T^{*}\mathcal{F})$ for which $\text{Graph}(\alpha)\subset U$.

\begin{defi}\label{def:vertical-derivative}
For a section $\alpha\in\Gamma(T^{*}\mathcal{F})$ such that $\text{Graph}(\alpha)\subset U$, we set
\[
\nabla\alpha:TC\rightarrow V|_{\text{Graph}(\alpha)}:w\mapsto \pi_{V}\big((d\alpha)(w)\big).
\]
Here we view $\alpha\in\Gamma(T^{*}\mathcal{F})$ as a map $\alpha:C\rightarrow U$, and $d\alpha$ denotes the derivative of this map.
\end{defi}

\begin{remark}\label{rem:extend-nabla}
We can extend the vertical derivative to an operator
\[
\nabla:\Gamma(\wedge^{\bullet}T^{*}\mathcal{F})\rightarrow\Gamma(T^{*}C\otimes\wedge^{\bullet}T^{*}\mathcal{F})
\] 
\begin{enumerate}
	\item For $f\in C^{\infty}(C)$, we define $\nabla f=df\in\Gamma(T^{*}C)$.
	\item For $\alpha\in\Gamma(T^{*}\mathcal{F})$, we have that $\nabla\alpha\in\Gamma(T^{*}C\otimes T^{*}\mathcal{F})$ is defined as in Def.~\ref{def:vertical-derivative}.
	\item For $\alpha_1\wedge\cdots\wedge\alpha_k\in\Gamma(\wedge^{k}T^{*}\mathcal{F})$, we define $\nabla(\alpha_1\wedge\cdots\wedge\alpha_k)\in\Gamma(T^{*}C\otimes\wedge^{k}T^{*}\mathcal{F})$ via
	\[
	\nabla(\alpha_1\wedge\cdots\wedge\alpha_k)(X)=\sum_{i=1}^{k}\alpha_1\wedge\cdots\wedge\alpha_{i-1}\wedge(\nabla\alpha_{i})(X)\wedge\alpha_{i+1}\wedge\cdots\wedge\alpha_k.
	\]
\end{enumerate}
In principle, this operator is not defined on all of $\Gamma(\wedge^{\bullet}T^{*}\mathcal{F})$, but only on those leafwise de Rham forms which are decomposable into leafwise one-forms whose graphs lie inside $U$. We can ignore this issue for now, because we will prove in the next subsection that there exists an invariant description for the operator $\nabla$ which is defined on all elements of $\Gamma(\wedge^{\bullet}T^{*}\mathcal{F})$.
\end{remark}

Now all preliminaries are in place to define the Oh-Park $L_{\infty}[1]$-algebra $(\Omega^{\bullet}(\mathcal{F})[1],\{\mu_k\})$. The multibrackets $\mu_k$ are graded symmetrisations of certain maps $f_k$ which we now define.

\begin{defi}\label{def:oh-park-one}
For $\xi_1,\xi_2\in\Omega^{\bullet}(\mathcal{F})$, we define
\[
f_{2}(\xi_1,\xi_2)=(-1)^{|\xi_1|}\big\langle(\nabla\xi_1)|_{G},(\nabla\xi_2)|_{G}\big\rangle_{Z}.
\]
For $k\geq 3$ and $\xi_1,\ldots,\xi_k\in\Omega^{\bullet}(\mathcal{F})$, we define
\[
f_{k}(\xi_1,\ldots,\xi_k)=(-1)^{\sum_{j=1}^{k-1}|\xi_j|}\big\langle (\nabla\xi_1)|_{G},(\iota_{F^{\sharp}}\xi_2)\circ\cdots\circ(\iota_{F^{\sharp}}\xi_{k-1})(\nabla\xi_k)|_{G}\big\rangle_{Z}.
\]
In the formulas above, degrees are taken in the graded vector space $\Omega^{\bullet}(\mathcal{F})$.
\end{defi}

Now consider the graded symmetrisation of $f_k$ on the graded vector space $\Omega^{\bullet}(\mathcal{F})[1]$, i.e.
\[
(f_{k})_{sym}(\xi_1,\ldots,\xi_k)=\sum_{\sigma\in S_k}\epsilon(\sigma)f_{k}(\xi_{\sigma(1)},\ldots,\xi_{\sigma(k)}).
\]
We stress that Koszul signs $\epsilon(\sigma)$ are computed by viewing $\xi_1,\ldots,\xi_k$ as elements of $\Omega^{\bullet}(\mathcal{F})[1]$. Finally, we can define the multibrackets of the Oh-Park $L_{\infty}[1]$-algebra $(\Omega^{\bullet}(\mathcal{F})[1],\{\mu_k\})$

\begin{defi}\label{def:oh-park-two}
Let $C\subset(M,\omega)$ be coisotropic with characteristic foliation $\mathcal{F}$. Pick a distribution $G$ complementary to $T\mathcal{F}$. The multibrackets of the resulting Oh-Park $L_{\infty}[1]$-algebra $(\Omega^{\bullet}(\mathcal{F})[1],\{\mu_k\})$ are defined as follows.
\begin{enumerate}
	\item The unary bracket is given by
	\[
	\mu_{1}(\xi)=-d_{\mathcal{F}}\xi.
	\]
	\item The multibrackets of arity $k\geq 2$ are given by
	\[
	\mu_{k}(\xi_1\odot\cdots\odot\xi_k)=\frac{1}{2}(f_k)_{sym}(\xi_1,\ldots,\xi_k).
	\]
\end{enumerate}
\end{defi}

\begin{remark}
The multibrackets described here agree with the ones defined by Oh-Park \cite{oh-park}, up to signs and the normalisation factor $1/2$. These modifications are necessary to ensure that  $(\Omega^{\bullet}(\mathcal{F})[1],\{\mu_k\})$ coincides with the Cattaneo-Felder $L_{\infty}[1]$-algebra $(\Omega^{\bullet}(\mathcal{F})[1],\{\lambda_k\})$.
\end{remark}

\subsection{Invariant description of the Oh-Park $L_{\infty}[1]$-algebra}

The multibrackets of the Oh-Park $L_{\infty}[1]$-algebra depend on a choice of coordinates, because they involve the operator
\begin{equation}\label{eq:operator}
\Gamma(\wedge^{\bullet}T^{*}\mathcal{F})\rightarrow\Gamma(G^{*}\otimes\wedge^{\bullet}T^{*}\mathcal{F}):\xi\mapsto (\nabla\xi)|_{G}.
\end{equation}
Moreover, as already mentioned in Rem.~\ref{rem:extend-nabla}, this operator is actually not defined on the entire space $\Gamma(\wedge^{\bullet}T^{*}\mathcal{F})$.
The aim of this subsection is to show that the operator \eqref{eq:operator} agrees with the bi-homogeneous component $d_{1,0}$ of the de Rham differential, as introduced in \eqref{eq:components}. The latter does not depend on coordinates and is defined on the entire space $\Gamma(\wedge^{\bullet}T^{*}\mathcal{F})$.

\vspace{0.2cm}
Before we can establish this result, we need to recall some coordinate expressions from \cite{oh-park}. As in the previous subsection, we work in coordinates $(q_1,\ldots,q_{n-k},y_1,\ldots,y_{2k},p_1,\ldots,p_{n-k})$ on $T^{*}\mathcal{F}$, where $(q_1,\ldots,q_{n-k},y_1,\ldots,y_{2k})$ are coordinates on $C$ adapted to the foliation $\mathcal{F}$. Because the complement $G$ is transverse to the second summand in the direct sum
\[
TC=\text{Span}\{\partial_{y_1},\ldots,\partial_{y_{2k}}\}\oplus\text{Span}\{\partial_{q_1},\ldots,\partial_{q_{n-k}}\},
\]
there exist locally defined smooth functions $R_{1}^{1},\ldots,R_{1}^{n-k},\ldots,R_{2k}^{1},\ldots,R_{2k}^{n-k}$ on $C$ such that
\begin{equation}\label{eq:frame-G}
G=\text{Span}\Big\{\partial_{y_1}+\sum_{\alpha=1}^{n-k}R_{1}^{\alpha}\partial_{q_{\alpha}},\ldots,\partial_{y_{2k}}+\sum_{\alpha=1}^{n-k}R_{2k}^{\alpha}\partial_{q_{\alpha}}\Big\}.
\end{equation}
To express the operator \eqref{eq:operator} in coordinates, we need to study the vertical projection in
\[
TU=G^{\sharp}\oplus\text{Span}\{\partial_{q_1},\ldots,\partial_{q_{n-k}}\}\oplus\text{Span}\{\partial_{p_1},\ldots,\partial_{p_{n-k}}\}.
\]
This in turn requires a coordinate description for $G^{\sharp}$. By \cite[eq.~6.11]{oh-park}, we have
\[
G^{\sharp}=\text{Span}\Big\{\partial_{y_l}+\sum_{\alpha=1}^{n-k}R_{l}^{\alpha}\partial_{q_{\alpha}}-\sum_{j=1}^{n-k}\sum_{\alpha=1}^{n-k}p_{\alpha}\frac{\partial R_{l}^{\alpha}}{\partial q_{j}}\partial_{p_{j}}\Big\}_{1\leq l\leq 2k}.
\]
As a consequence, we obtain the following coordinate description for the vertical derivative $\nabla:\Gamma(T^{*}\mathcal{F})\rightarrow\Gamma(T^{*}C\otimes T^{*}\mathcal{F})$. This result can be found in \cite[eq.~7.3 and 7.4]{oh-park}.

\begin{lemma}\label{lem:vertical-derivative}
Assume that $\xi\in\Gamma(T^{*}\mathcal{F})$ with $\text{Graph}(\xi)\subset U$ is given by
$
\xi=\sum_{i=1}^{n-k}f_{i}dq_{i}.
$
The vertical derivative $\nabla\xi\in\Gamma(T^{*}C\otimes T^{*}\mathcal{F})$ is determined by the following:
\begin{enumerate}[i)]
\item $(\nabla\xi)(\partial_{q_i})=\sum_{j=1}^{n-k}\frac{\partial f_j}{\partial q_i}dq_j$,
\item $(\nabla\xi)(\partial_{y_l})=\sum_{j=1}^{n-k}\left(\frac{\partial f_j}{\partial y_l}+\sum_{\alpha=1}^{n-k}f_{\alpha}\frac{\partial R_{l}^{\alpha}}{\partial q_j}\right)dq_{j}$.
\end{enumerate}
\end{lemma}

We can now show that the operator \eqref{eq:operator} agrees with the bi-homogeneous component $d_{1,0}$.

\begin{prop}\label{prop:d10}
For $\xi\in\Gamma(\wedge^{k}T^{*}\mathcal{F})$, we have that $(\nabla\xi)|_{G}=d_{1,0}\xi$.
\end{prop}
\begin{proof}
First, it is clear that the equality holds for functions $f\in C^{\infty}(C)$ since
\[
(\nabla f)|_{G}=(df)|_{G}=d_{1,0}f.
\]
Next, we check that the equality holds for  $\xi\in\Gamma(T^{*}\mathcal{F})$. We assume that $
\xi=\sum_{i=1}^{n-k}f_{i}dq_{i}
$. Recall that a local frame for $G$ is described in \eqref{eq:frame-G}. Using Lemma~\ref{lem:vertical-derivative}, we have 
\begin{align*}
\left\langle(\nabla\xi)\Big(\partial_{y_l}+\sum_{\alpha=1}^{n-k}R_{l}^{\alpha}\partial_{q_{\alpha}}\Big),\partial_{q_i}\right\rangle&=\frac{\partial f_i}{\partial y_l}+\sum_{\alpha=1}^{n-k}f_{\alpha}\frac{\partial R_{l}^{\alpha}}{\partial q_i}+\sum_{\alpha=1}^{n-k}R_{l}^{\alpha}\frac{\partial f_i}{\partial q_{\alpha}}.
\end{align*}
On the other hand, we have
\begin{align*}
\left\langle(d_{1,0}\xi)\Big(\partial_{y_l}+\sum_{\alpha=1}^{n-k}R_{l}^{\alpha}\partial_{q_{\alpha}}\Big),\partial_{q_i}\right\rangle&=\Big(\partial_{y_l}+\sum_{\alpha=1}^{n-k}R_{l}^{\alpha}\partial_{q_{\alpha}}\Big)(f_i)-\xi\left(\text{pr}_{T\mathcal{F}}\Big[\partial_{y_l}+\sum_{\alpha=1}^{n-k}R_{l}^{\alpha}\partial_{q_{\alpha}},\partial_{q_i}\Big]\right)\\
&=\frac{\partial f_i}{\partial y_l}+\sum_{\alpha=1}^{n-k}R_{l}^{\alpha}\frac{\partial f_i}{\partial q_{\alpha}}+\xi\left(\sum_{\alpha=1}^{n-k}\frac{\partial R_{l}^{\alpha}}{\partial q_i}\partial_{q_{\alpha}}\right)\\
&=\frac{\partial f_i}{\partial y_l}+\sum_{\alpha=1}^{n-k}R_{l}^{\alpha}\frac{\partial f_i}{\partial q_{\alpha}}+\sum_{\alpha=1}^{n-k}f_{\alpha}\frac{\partial R_{l}^{\alpha}}{\partial q_i}.
\end{align*}
At last, we check the statement for $\xi_1\wedge\cdots\wedge\xi_k\in\Gamma(\wedge^{k}T^{*}\mathcal{F})$, where $\xi_1,\ldots,\xi_k\in\Gamma(T^{*}\mathcal{F})$. For $Y\in\Gamma(G)$, we have on one hand
\begin{align}\label{eq:nabla}
\nabla (\xi_1\wedge\cdots\wedge\xi_k)(Y)&=\sum_{i=1}^{k}\xi_1\wedge\cdots\wedge\xi_{i-1}\wedge(\nabla\xi_{i})(Y)\wedge\xi_{i+1}\wedge\cdots\wedge\xi_k\nonumber\\
&=\sum_{i=1}^{k}\xi_1\wedge\cdots\wedge\xi_{i-1}\wedge(d_{1,0}\xi_i)(Y)\wedge\xi_{i+1}\wedge\cdots\wedge\xi_k\nonumber\\
&=\sum_{i=1}^{k}(-1)^{i-1}(d_{1,0}\xi_i)(Y)\wedge\xi_1\wedge\cdots\wedge\widehat{\xi_i}\wedge\cdots\wedge\xi_k.
\end{align}
On the other hand, note that
\begin{align*}
	d_{1,0}(\xi_1\wedge\cdots\wedge\xi_k)&=\text{pr}_{G^{*}\otimes \wedge^{k}T^{*}\mathcal{F}}\hspace{0.1cm}d(\xi_1\wedge\cdots\wedge\xi_k)\\
	&=\text{pr}_{G^{*}\otimes \wedge^{k}T^{*}\mathcal{F}}\Big(\sum_{i=1}^{k}(-1)^{i-1}\xi_1\wedge\cdots\wedge\xi_{i-1}\wedge d\xi_{i}\wedge\xi_{i+1}\wedge\cdots\wedge\xi_k\Big)\\
	&=\text{pr}_{G^{*}\otimes \wedge^{k}T^{*}\mathcal{F}}\Big(\sum_{i=1}^{k}(-1)^{i-1}d\xi_{i}\wedge\xi_1\wedge\cdots\wedge\widehat{\xi_i}\wedge \cdots\wedge\xi_k\Big)\\
	&=\sum_{i=1}^{k}(-1)^{i-1}(d_{1,0}\xi_{i})\wedge\xi_1\wedge\cdots\wedge\widehat{\xi_i}\wedge \cdots\wedge\xi_k.
\end{align*}
This implies that for $Y\in\Gamma(G)$, we have
\begin{equation}\label{eq:d10}
d_{1,0}(\xi_1\wedge\cdots\wedge\xi_k)(Y)=\sum_{i=1}^{k}(-1)^{i-1}(d_{1,0}\xi_i)(Y)\wedge\xi_1\wedge\cdots\wedge\widehat{\xi_i}\wedge\cdots\wedge\xi_k.
\end{equation}
Upon comparing equations \eqref{eq:nabla} and \eqref{eq:d10}, we reach the conclusion of the proposition.
\end{proof}

As a consequence of Prop.~\ref{prop:d10}, we obtain that the Oh-Park $L_{\infty}[1]$-algebra $(\Omega^{\bullet}(\mathcal{F})[1],\{\mu_k\})$ can be described alternatively by the following formulas, which are completely invariant.

\begin{cor}\label{cor:oh-park-invariant}
Let $C\subset(M,\omega)$ be coisotropic with characteristic foliation $\mathcal{F}$ and pick a distribution $G$ complementary to $T\mathcal{F}$. The multibrackets of the resulting Oh-Park $L_{\infty}[1]$-algebra $(\Omega^{\bullet}(\mathcal{F})[1],\{\mu_k\})$ can be described as follows.
\begin{enumerate}
	\item The unary bracket is given by
	\[
	\mu_{1}(\xi)=-d_{\mathcal{F}}\xi.
	\]
	\item The multibrackets of arity $k\geq 2$ are given by
	\[
	\mu_{k}(\xi_1\odot\cdots\odot\xi_k)=\frac{1}{2}(f_k)_{sym}(\xi_1,\ldots,\xi_k).
	\]
\end{enumerate}
Here the map $f_{2}$ is given by
\[
f_{2}(\xi_1,\xi_2)=(-1)^{|\xi_1|}\big\langle d_{1,0}\xi_1,d_{1,0}\xi_2\big\rangle_{Z},
\]
while for $k\geq 3$, the map $f_{k}$ is given by
\[
f_{k}(\xi_1,\ldots,\xi_k)=(-1)^{\sum_{j=1}^{k-1}|\xi_j|}\big\langle d_{1,0}\xi_1,(\iota_{F^{\sharp}}\xi_2)\circ\cdots\circ(\iota_{F^{\sharp}}\xi_{k-1})(d_{1,0}\xi_k)\big\rangle_{Z}.
\]
\end{cor}

In what follows, we use the description from Cor.~\ref{cor:oh-park-invariant} to show that the Oh-Park $L_{\infty}[1]$-algebra $(\Omega^{\bullet}(\mathcal{F})[1],\{\mu_k\})$ agrees with the Cattaneo-Felder $L_{\infty}[1]$-algebra $(\Omega^{\bullet}(\mathcal{F})[1],\{\lambda_k\})$.

\subsection{Comparison with the Cattaneo-Felder $L_{\infty}[1]$-algebra}

We now proceed by showing that the multibrackets of the $L_{\infty}[1]$-algebras $(\Omega^{\bullet}(\mathcal{F})[1],\{\mu_k\})$ and $(\Omega^{\bullet}(\mathcal{F})[1],\{\lambda_k\})$ are the same. We already know that the unary brackets agree, since $\lambda_1=\mu_1=-d_{\mathcal{F}}$. It remains to show that also the binary brackets and the brackets of arity $k\geq 3$ agree.

\subsubsection{Binary brackets}\label{subsubsec:binary}
To show that the binary bracket of the Oh-Park $L_{\infty}[1]$-algebra agrees with the binary bracket of the Cattaneo-Felder $L_{\infty}[1]$-algebra, we need the following.

\begin{lemma}\label{lem:binary}
For $\xi_1,\xi_2\in\Omega^{\bullet}(\mathcal{F})$, we have
\[
\big\langle d_{1,0}\xi_1, d_{1,0}\xi_2\big\rangle_{Z}=-(d_{1,0}\xi_1)^{\flat}\wedge(d_{1,0}\xi_2)^{\flat}(Z).
\]
\end{lemma}
\begin{proof}
We may assume there are $\eta_1,\eta_2\in\Gamma(G^{*})$, $\alpha_1,\alpha_2\in\Gamma(\wedge^{\bullet}T^{*}\mathcal{F})$ and $Z_1,Z_2\in\Gamma(G)$ such that
\begin{align*}
	\left\{
	\begin{aligned}
		&d_{1,0}\xi_1=\eta_1\otimes\alpha_1,\\
		&d_{1,0}\xi_2=\eta_2\otimes\alpha_2,\\
		&Z=Z_1\wedge Z_2.
	\end{aligned}
	\right.
\end{align*}
It then follows from a straightforward computation that
\begin{align*}
\big\langle d_{1,0}\xi_1, d_{1,0}\xi_2\big\rangle_{Z}&=\big\langle \eta_1\otimes\alpha_1,\eta_2\otimes\alpha_2\big\rangle_{Z}\\
&=\eta_{1}\big(Z^{\sharp}(\eta_2)\big)\alpha_1\wedge\alpha_2\\
&=\eta_{1}\big(\eta_{2}(Z_1)Z_2-\eta_{2}(Z_2)Z_1\big)\alpha_1\wedge\alpha_2\\
&=\big(\eta_2(Z_1)\eta_1(Z_2)-\eta_2(Z_2)\eta_1(Z_1)\big)\alpha_1\wedge\alpha_2\\
&=-\big(\eta_1(Z_1)\eta_2(Z_2)-\eta_1(Z_2)\eta_2(Z_1)\big)\alpha_1\wedge\alpha_2\\
&=-(\eta_1\otimes\alpha_1)^{\flat}\wedge(\eta_2\otimes\alpha_2)^{\flat}(Z_1\wedge Z_2)\\
&=-(d_{1,0}\xi_1)^{\flat}\wedge(d_{1,0}\xi_2)^{\flat}(Z).\qedhere
\end{align*} 
\end{proof}

\begin{cor}
The binary bracket of the Oh-Park $L_{\infty}[1]$-algebra $(\Omega^{\bullet}(\mathcal{F})[1],\{\mu_k\})$ satisfies
\[
\mu_{2}(\xi_1\odot\xi_2)=(-1)^{|\xi_1|+1}(d_{1,0}\xi_1)^{\flat}\wedge(d_{1,0}\xi_2)^{\flat}(Z).
\]
Hence, it agrees with the binary bracket of the Cattaneo-Felder $L_{\infty}[1]$-algebra $(\Omega^{\bullet}(\mathcal{F})[1],\{\lambda_k\})$.
\end{cor}
\begin{proof}
For $\xi_1,\xi_2\in\Omega^{\bullet}(\mathcal{F})$, we first remark that
\[
\big\langle d_{1,0}\xi_2,d_{1,0}\xi_1\big\rangle_{Z}=-(-1)^{|\xi_1||\xi_2|}\big\langle d_{1,0}\xi_1,d_{1,0}\xi_2\big\rangle_{Z}.
\]
Using this, we compute
\begin{align*}
\mu_{2}(\xi_1\odot\xi_2)
&=\frac{1}{2}\Big(f_{2}(\xi_1,\xi_2)+(-1)^{(|\xi_1|-1)(|\xi_2|-1)}f_{2}(\xi_2,\xi_1)\Big)\\
&=\frac{1}{2}\Big((-1)^{|\xi_1|}\big\langle d_{1,0}\xi_1,d_{1,0}\xi_2\big\rangle_{Z}+(-1)^{(|\xi_1|-1)(|\xi_2|-1)}(-1)^{|\xi_2|}\big\langle d_{1,0}\xi_2,d_{1,0}\xi_1\big\rangle_{Z}\Big)\\
&=\frac{1}{2}\Big((-1)^{|\xi_1|}\big\langle d_{1,0}\xi_1,d_{1,0}\xi_2\big\rangle_{Z}+(-1)^{|\xi_1|}\big\langle d_{1,0}\xi_1,d_{1,0}\xi_2\big\rangle_{Z}\Big)\\
&=(-1)^{|\xi_1|}\big\langle d_{1,0}\xi_1,d_{1,0}\xi_2\big\rangle_{Z}\\
&=(-1)^{|\xi_1|+1}(d_{1,0}\xi_1)^{\flat}\wedge(d_{1,0}\xi_2)^{\flat}(Z),
\end{align*}
where we made use of Lemma~\ref{lem:binary} in the last equality. This proves the statement.
\end{proof}

\subsubsection{Higher multibrackets}\label{subsub:higher}

We now show that also the multibrackets of arity $k\geq 3$ of the Oh-Park $L_{\infty}[1]$-algebra agree with those of the Cattaneo-Felder $L_{\infty}[1]$-algebra, i.e.
\begin{equation}\label{eq:equality-higher-brackets}
\lambda_{k}(\xi_1\odot\cdots\odot\xi_k)=\mu_{k}(\xi_1\odot\cdots\odot\xi_k)
\end{equation}
for $k\geq 3$ and $\xi_1,\ldots,\xi_k\in\Omega^{\bullet}(\mathcal{F})$. To prove this equality, we will proceed in two steps.
\begin{enumerate}
	\item We first show that the graded symmetric operators $\lambda_k$ and $\mu_k$ on $\Omega^{\bullet}(\mathcal{F})[1]$ satisfy the same derivation rule with respect to the wedge product. This implies that the equality \eqref{eq:equality-higher-brackets} holds once we check it on arguments $\xi_1,\ldots,\xi_k$ in $C^{\infty}(C)$ or $\Omega^{1}(\mathcal{F})$.
	\item Note that both sides of equation \eqref{eq:equality-higher-brackets} are forms of degree $\sum_{j=1}^{k}|\xi_j|-k+2$, which vanishes whenever $\sum_{j=1}^{k}|\xi_j|\leq k-3$. This means that both sides of \eqref{eq:equality-higher-brackets} vanish when evaluated on a tuple $(\xi_1,\ldots,\xi_k)$ consisting of $k-j$ elements in $\Omega^{1}(\mathcal{F})$ and $j$ elements in $C^{\infty}(C)$ with $j\geq 3$. In conclusion, the equality \eqref{eq:equality-higher-brackets} holds as soon as we check it on tuples $(\xi_1,\ldots,\xi_k)$ belonging to any of the following sets:
	
	\vspace{0.1cm}
	\begin{itemize}
		\item $\Omega^{1}(\mathcal{F})\times\cdots\times\Omega^{1}(\mathcal{F})$,
		\item $\Omega^{1}(\mathcal{F})\times\cdots\times\Omega^{1}(\mathcal{F})\times C^{\infty}(C)$,
		\item $\Omega^{1}(\mathcal{F})\times\cdots\times\Omega^{1}(\mathcal{F})\times C^{\infty}(C)\times C^{\infty}(C)$.
	\end{itemize}
\end{enumerate}

\vspace{0.1cm}
\noindent
\underline{\emph{3.3.2 a) Derivation rules.}}
We address the first step described above, by showing that the multibrackets of the Cattaneo-Felder $L_{\infty}[1]$-algebra $(\Omega^{\bullet}(\mathcal{F})[1],\{\lambda_k\})$ and the multibrackets of the Oh-Park $L_{\infty}[1]$-algebra $(\Omega^{\bullet}(\mathcal{F})[1],\{\mu_k\})$ satisfy the same derivation rule with respect to the wedge product. The result we aim to prove below is the following.

\begin{thm}\label{thm:derivation}
Let $C\subset(M,\omega)$ be  coisotropic with characteristic foliation $\mathcal{F}$ and pick a distribution $G$ complementary to $T\mathcal{F}$. Let $(\Omega^{\bullet}(\mathcal{F})[1],\{\lambda_k\})$ and $(\Omega^{\bullet}(\mathcal{F})[1],\{\mu_k\})$ be the resulting Cattaneo-Felder and Oh-Park $L_{\infty}[1]$-algebra, respectively. For $k\geq 1$, we have
\[
\lambda_{k}(\xi_1\odot\cdots\odot\xi_{k-1}\odot\alpha\wedge\beta)=\lambda_{k}(\xi_1\odot\cdots\odot\xi_{k-1}\odot\alpha)\wedge\beta+(-1)^{|\alpha||\beta|}\lambda_{k}(\xi_1\odot\cdots\odot\xi_{k-1}\odot\beta)\wedge\alpha
\]
and similarly
\[
\mu_{k}(\xi_1\odot\cdots\odot\xi_{k-1}\odot\alpha\wedge\beta)=\mu_{k}(\xi_1\odot\cdots\odot\xi_{k-1}\odot\alpha)\wedge\beta+(-1)^{|\alpha||\beta|}\mu_{k}(\xi_1\odot\cdots\odot\xi_{k-1}\odot\beta)\wedge\alpha.
\]
\end{thm}

\begin{remark}
Using the terminology of \cite{cattaneo-felder}, the above result states that the $L_{\infty}[1]$-algebras $(\Omega^{\bullet}(\mathcal{F})[1],\{\lambda_k\})$ and $(\Omega^{\bullet}(\mathcal{F})[1],\{\mu_k\})$ are actually \emph{$\mathit{P_{\infty}[1]}$-algebras}, i.e. homotopy Poisson algebras. In \cite{xu}, these are also referred to as \emph{derived Poisson algebras of degree zero}.
\end{remark}

The fact that the multibrackets of the Cattaneo-Felder $L_{\infty}[1]$-algebra $(\Omega^{\bullet}(\mathcal{F})[1],\{\lambda_k\})$ satisfy the above derivation rule is well-known \cite{cattaneo-felder}. We provide a short proof for completeness.

\begin{lemma}\label{lem:cattaneo-felder}
The brackets of the Cattaneo-Felder $L_{\infty}[1]$-algebra $(\Omega^{\bullet}(\mathcal{F})[1],\{\lambda_k\})$ satisfy
\[
\lambda_{k}(\xi_1\odot\cdots\odot\xi_{k-1}\odot\alpha\wedge\beta)=\lambda_{k}(\xi_1\odot\cdots\odot\xi_{k-1}\odot\alpha)\wedge\beta+(-1)^{|\alpha||\beta|}\lambda_{k}(\xi_1\odot\cdots\odot\xi_{k-1}\odot\beta)\wedge\alpha.
\]
\end{lemma}
\begin{proof}
This is straightforward from the original description \eqref{eq:multibrackets} of the multibrackets $\lambda_k$
and the fact that the Schouten bracket $[-,-]:\mathfrak{X}^{k+1}(U)\times\mathfrak{X}^{l+1}(U)\rightarrow \mathfrak{X}^{k+l+1}(U)$ satisfies
\[
[\nu,\zeta\wedge\tau]=[\nu,\zeta]\wedge\tau+(-1)^{k(l+1)}\zeta\wedge[\nu,\tau]
\]
for $\nu\in\mathfrak{X}^{k+1}(U), \zeta\in\mathfrak{X}^{l+1}(U)$ and $\tau\in\mathfrak{X}^{m+1}(U)$. See for instance \cite[Thm.~2.8]{lectures}. We get
\begin{align*}
\lambda_{k}(\xi_1\odot\cdots\odot\xi_{k-1}\odot\alpha\wedge\beta)&=P\left([[\cdots[\Pi_G,\xi_1],\cdots,\xi_{k-1}],\alpha\wedge\beta]\right)\\
&=P\left([[\cdots[\Pi_G,\xi_1],\cdots,\xi_{k-1}],\alpha]\right)\wedge\beta\\
&\hspace{0.5cm}+(-1)^{|\alpha|(\sum_{j=1}^{k-1}|\xi_j|-(k-2))}\alpha\wedge P\left([[\cdots[\Pi_G,\xi_1],\cdots,\xi_{k-1}],\beta]\right)\\
&=\lambda_{k}(\xi_1\odot\cdots\odot\xi_{k-1}\odot\alpha)\wedge\beta\\
&\hspace{0.5cm}+(-1)^{|\alpha|(\sum_{j=1}^{k-1}|\xi_j|-(k-2))}\alpha\wedge\lambda_{k}(\xi_1\odot\cdots\odot\xi_{k-1}\odot\beta),
\end{align*}
where we used that $[\cdots[\Pi_G,\xi_1],\cdots,\xi_{k-1}]$ is of degree $\sum_{j=1}^{k-1}|\xi_j|-(k-2)+1$. Moreover,
\[
\alpha\wedge\lambda_{k}(\xi_1\odot\cdots\odot\xi_{k-1}\odot\beta)=(-1)^{|\alpha|(\sum_{j=1}^{k-1}|\xi_j|-(k-2)+|\beta|)}\lambda_{k}(\xi_1\odot\cdots\odot\xi_{k-1}\odot\beta)\wedge\alpha.
\]
It then follows that
\begin{align*}
\lambda_{k}(\xi_1\odot\cdots\odot\xi_{k-1}\odot\alpha\wedge\beta)&=\lambda_{k}(\xi_1\odot\cdots\odot\xi_{k-1}\odot\alpha)\wedge\beta\\
&\hspace{0.5cm}+(-1)^{|\alpha||\beta|}\lambda_{k}(\xi_1\odot\cdots\odot\xi_{k-1}\odot\beta)\wedge\alpha.\qedhere
\end{align*}
\end{proof}

The fact that the multibrackets of the Oh-Park $L_{\infty}[1]$-algebra $(\Omega^{\bullet}(\mathcal{F})[1],\{\mu_k\})$ satisfy the derivation rule from Thm.~\ref{thm:derivation} does not seem to appear in the literature. We already know that $\mu_1$ and $\mu_2$ satisfy the desired derivation rule, since they agree with the respective multibrackets $\lambda_1$ and $\lambda_2$ of the Cattaneo-Felder $L_{\infty}[1]$-algebra $(\Omega^{\bullet}(\mathcal{F})[1],\{\lambda_k\})$. Hence, in what follows we focus on the multibrackets $\mu_k$ for $k\geq 3$. Since they are defined as graded symmetrizations of certain maps $f_k$, as described in Cor.~\ref{cor:oh-park-invariant}, we will need to establish a derivation rule for $f_k$ in each of its entries. To do so, we need the following lemma.

\begin{lemma}\label{lem:aux-derivation}
For $\xi_1,\xi_2\in\Omega^{\bullet}(\mathcal{F})$, we have
\begin{enumerate}
\item $d_{1,0}(\xi_1\wedge\xi_2)=(d_{1,0}\xi_1)\wedge\xi_2+(-1)^{|\xi_1||\xi_2|}(d_{1,0}\xi_2)\wedge\xi_1,$
\item $\iota_{F^{\sharp}}(\xi_1\wedge\xi_2)=(\iota_{F^{\sharp}}\xi_1)\wedge\xi_2+(-1)^{|\xi_1||\xi_2|}(\iota_{F^{\sharp}}\xi_2)\wedge\xi_1$.
\end{enumerate}
\end{lemma}
\begin{proof}
For item $(1)$, we note that
\begin{align*}
d_{1,0}(\xi_1\wedge\xi_2)&=\text{pr}_{G^{*}\otimes\wedge^{\bullet}T^{*}\mathcal{F}}d(\xi_1\wedge\xi_2)\\
&=\text{pr}_{G^{*}\otimes\wedge^{\bullet}T^{*}\mathcal{F}}\big(d\xi_1\wedge\xi_2+(-1)^{|\xi_1|}\xi_1\wedge d\xi_2\big)\\
&=\text{pr}_{G^{*}\otimes\wedge^{\bullet}T^{*}\mathcal{F}}\big(d\xi_1\wedge\xi_2+(-1)^{|\xi_1||\xi_2|}d\xi_2\wedge\xi_1\big)\\
&=(d_{1,0}\xi_1)\wedge\xi_2+(-1)^{|\xi_1||\xi_2|}(d_{1,0}\xi_2)\wedge\xi_1.
\end{align*}
For item $(2)$, we take $\eta\in\Gamma(G^{*})$ and $Y\in\Gamma(G)$ and compute
\begin{align*}
\iota_{F^{\sharp}}(\xi_1\wedge\xi_2)(\eta,Y)&=\iota_{F^{\sharp}(\eta,Y)}(\xi_1\wedge\xi_2)\\
&=\big(\iota_{F^{\sharp}(\eta,Y)}\xi_1\big)\wedge\xi_2+(-1)^{|\xi_1|}\xi_1\wedge\big(\iota_{F^{\sharp}(\eta,Y)}\xi_2\big)\\
&=\big(\iota_{F^{\sharp}(\eta,Y)}\xi_1\big)\wedge\xi_2+(-1)^{|\xi_1||\xi_2|}\big(\iota_{F^{\sharp}(\eta,Y)}\xi_2\big)\wedge\xi_1\\
&=(\iota_{F^{\sharp}}\xi_1)(\eta,Y)\wedge\xi_2+(-1)^{|\xi_1||\xi_2|}(\iota_{F^{\sharp}}\xi_2)(\eta,Y)\wedge\xi_1.\qedhere
\end{align*}
\end{proof}

We can now establish the necessary derivation rules for $f_k$ in each of its entries.

\begin{prop}\label{prop:first}
Let $k\geq 3$ and take $\xi_1,\ldots,\xi_{k-1},\alpha,\beta\in\Omega^{\bullet}(\mathcal{F})$. We then have
\[
f_{k}(\xi_1,\ldots,\xi_{k-1},\alpha\wedge\beta)=f_{k}(\xi_1,\ldots,\xi_{k-1},\alpha)\wedge\beta+(-1)^{|\alpha||\beta|}f_{k}(\xi_1,\ldots,\xi_{k-1},\beta)\wedge\alpha.
\]
\end{prop}
\begin{proof}
Using item $(1)$ of Lemma~\ref{lem:aux-derivation}, we have
\begin{align*}
&f_{k}(\xi_1,\ldots,\xi_{k-1},\alpha\wedge\beta)\\
&\hspace{1cm}=(-1)^{\sum_{j=1}^{k-1}|\xi_j|}\big\langle d_{1,0}\xi_1,(\iota_{F^{\sharp}}\xi_2)\circ\cdots\circ(\iota_{F^{\sharp}}\xi_{k-1})\big(d_{1,0}(\alpha\wedge\beta)\big)\big\rangle_{Z}\\
&\hspace{1cm}=(-1)^{\sum_{j=1}^{k-1}|\xi_j|}\big\langle d_{1,0}\xi_1,(\iota_{F^{\sharp}}\xi_2)\circ\cdots\circ(\iota_{F^{\sharp}}\xi_{k-1})\big((d_{1,0}\alpha)\wedge\beta)\big)\big\rangle_{Z}\\
&\hspace{1.5cm}+(-1)^{|\alpha||\beta|}(-1)^{\sum_{j=1}^{k-1}|\xi_j|}\big\langle d_{1,0}\xi_1,(\iota_{F^{\sharp}}\xi_2)\circ\cdots\circ(\iota_{F^{\sharp}}\xi_{k-1})\big((d_{1,0}\beta)\wedge\alpha)\big)\big\rangle_{Z}\\
&\hspace{1cm}=(-1)^{\sum_{j=1}^{k-1}|\xi_j|}\big\langle d_{1,0}\xi_1,(\iota_{F^{\sharp}}\xi_2)\circ\cdots\circ(\iota_{F^{\sharp}}\xi_{k-1})(d_{1,0}\alpha)\big\rangle_{Z}\wedge\beta\\
&\hspace{1.5cm}+(-1)^{|\alpha||\beta|}(-1)^{\sum_{j=1}^{k-1}|\xi_j|}\big\langle d_{1,0}\xi_1,(\iota_{F^{\sharp}}\xi_2)\circ\cdots\circ(\iota_{F^{\sharp}}\xi_{k-1})(d_{1,0}\beta)\big\rangle_{Z}\wedge\alpha\\
&\hspace{1cm}=f_{k}(\xi_1,\ldots,\xi_{k-1},\alpha)\wedge\beta+(-1)^{|\alpha||\beta|}f_{k}(\xi_1,\ldots,\xi_{k-1},\beta)\wedge\alpha.\qedhere
\end{align*}
\end{proof}

\begin{prop}\label{prop:second}
Let $k\geq 3$ and $2\leq j\leq k-1$. If $\xi_1,\ldots,\xi_{j-1},\xi_{j+1},\ldots,\xi_k,\alpha,\beta\in\Omega^{\bullet}(\mathcal{F})$, 
then we have
\begin{align*}
&f_{k}(\xi_1,\ldots,\xi_{j-1},\alpha\wedge\beta,\xi_{j+1},\ldots,\xi_k)\\
&\hspace{1cm}=(-1)^{|\beta|(|\xi_{j+1}|-1+\cdots+|\xi_k|-1)}f_{k}(\xi_1,\ldots,\xi_{j-1},\alpha,\xi_{j+1},\ldots,\xi_k)\wedge\beta\\
&\hspace{1.5cm}+(-1)^{|\alpha||\beta|}(-1)^{|\alpha|(|\xi_{j+1}|-1+\cdots+|\xi_k|-1)}f_{k}(\xi_1,\ldots,\xi_{j-1},\beta,\xi_{j+1},\ldots,\xi_k)\wedge\alpha.
\end{align*}
\end{prop}
\begin{proof}
Using item $(2)$ of Lemma~\ref{lem:aux-derivation}, we have
\begin{align*}
&f_{k}(\xi_1,\ldots,\xi_{j-1},\alpha\wedge\beta,\xi_{j+1},\ldots,\xi_k)\\
&=(-1)^{|\xi_1|+\cdots+\widehat{|\xi_j|}+\cdots+|\xi_{k-1}|+|\alpha|+|\beta|}\\
&\hspace{1cm}\big\langle d_{1,0}\xi_1,(\iota_{F^{\sharp}}\xi_2)\circ\cdots\circ(\iota_{F^{\sharp}}\xi_{j-1})\circ((\iota_{F^{\sharp}}\alpha)\wedge\beta)\circ(\iota_{F^{\sharp}}\xi_{j+1})\circ\cdots\circ(\iota_{F^{\sharp}}\xi_{k-1})(d_{1,0}\xi_k)\big\rangle_{Z}\\
&\hspace{0.2cm}+(-1)^{|\alpha||\beta|}(-1)^{|\xi_1|+\cdots+\widehat{|\xi_j|}+\cdots+|\xi_{k-1}|+|\alpha|+|\beta|}\\
&\hspace{1cm}\big\langle d_{1,0}\xi_1,(\iota_{F^{\sharp}}\xi_2)\circ\cdots\circ(\iota_{F^{\sharp}}\xi_{j-1})\circ((\iota_{F^{\sharp}}\beta)\wedge\alpha)\circ(\iota_{F^{\sharp}}\xi_{j+1})\circ\cdots\circ(\iota_{F^{\sharp}}\xi_{k-1})(d_{1,0}\xi_k)\big\rangle_{Z}\\
&=(-1)^{|\xi_1|+\cdots+\widehat{|\xi_j|}+\cdots+|\xi_{k-1}|+|\alpha|+|\beta|}(-1)^{|\beta|(|\xi_{j+1}|-1+\cdots+|\xi_{k-1}|-1+|\xi_k|)}\\
&\hspace{1cm}\big\langle d_{1,0}\xi_1,(\iota_{F^{\sharp}}\xi_2)\circ\cdots\circ(\iota_{F^{\sharp}}\xi_{j-1})\circ(\iota_{F^{\sharp}}\alpha)\circ(\iota_{F^{\sharp}}\xi_{j+1})\circ\cdots\circ(\iota_{F^{\sharp}}\xi_{k-1})(d_{1,0}\xi_k)\big\rangle_{Z}\wedge\beta\\
&\hspace{0.2cm}+(-1)^{|\alpha||\beta|}(-1)^{|\xi_1|+\cdots+\widehat{|\xi_j|}+\cdots+|\xi_{k-1}|+|\alpha|+|\beta|}(-1)^{|\alpha|(|\xi_{j+1}|-1+\cdots+|\xi_{k-1}|-1+|\xi_k|)}\\
&\hspace{1cm}\big\langle d_{1,0}\xi_1,(\iota_{F^{\sharp}}\xi_2)\circ\cdots\circ(\iota_{F^{\sharp}}\xi_{j-1})\circ(\iota_{F^{\sharp}}\beta)\circ(\iota_{F^{\sharp}}\xi_{j+1})\circ\cdots\circ(\iota_{F^{\sharp}}\xi_{k-1})(d_{1,0}\xi_k)\big\rangle_{Z}\wedge\alpha\\
&=(-1)^{|\beta|(|\xi_{j+1}|-1+\cdots+|\xi_k|-1)}f_{k}(\xi_1,\ldots,\xi_{j-1},\alpha,\xi_{j+1},\ldots,\xi_k)\wedge\beta\\
&\hspace{1cm}+(-1)^{|\alpha||\beta|}(-1)^{|\alpha|(|\xi_{j+1}|-1+\cdots+|\xi_k|-1)}f_{k}(\xi_1,\ldots,\xi_{j-1},\beta,\xi_{j+1},\ldots,\xi_k)\wedge\alpha.\qedhere
\end{align*}
\end{proof}

\begin{prop}\label{prop:third}
Let $k\geq 3$ and take $\xi_1,\ldots,\xi_{k-1},\alpha,\beta\in\Omega^{\bullet}(\mathcal{F})$. We then have
\begin{align*}
&f_{k}(\alpha\wedge\beta,\xi_1,\ldots,\xi_{k-1})\\
&\hspace{1cm}=(-1)^{|\beta|(|\xi_1|-1+\cdots+|\xi_{k-1}|-1)}f_{k}(\alpha,\xi_1,\ldots,\xi_{k-1})\wedge\beta\\
&\hspace{1.5cm}+(-1)^{|\alpha||\beta|}(-1)^{|\alpha|(|\xi_1|-1+\cdots+|\xi_{k-1}|-1)}f_{k}(\beta,\xi_1,\ldots,\xi_{k-1})\wedge\alpha.
\end{align*}
\end{prop}
\begin{proof}
Using item $(1)$ of Lemma~\ref{lem:aux-derivation}, we have
\begin{align*}
&f_{k}(\alpha\wedge\beta,\xi_1,\ldots,\xi_{k-1})\\
&\hspace{1cm}=(-1)^{|\alpha|+|\beta|+|\xi_1|+\cdots+|\xi_{k-2}|}\big\langle (d_{1,0}\alpha)\wedge\beta,(\iota_{F^{\sharp}}\xi_1)\circ\cdots\circ(\iota_{F^{\sharp}}\xi_{k-2})(d_{1,0}\xi_{k-1})\big\rangle_{Z}\\
&\hspace{1.2cm}+(-1)^{|\alpha||\beta|}(-1)^{|\alpha|+|\beta|+|\xi_1|+\cdots+|\xi_{k-2}|}\big\langle (d_{1,0}\beta)\wedge\alpha,(\iota_{F^{\sharp}}\xi_1)\circ\cdots\circ(\iota_{F^{\sharp}}\xi_{k-2})(d_{1,0}\xi_{k-1})\big\rangle_{Z}\\
&\hspace{1cm}=(-1)^{|\alpha|+|\beta|+|\xi_1|+\cdots+|\xi_{k-2}|}(-1)^{|\beta|(|\xi_1|-1+\cdots+|\xi_{k-2}|-1+|\xi_{k-1}|)}\\
&\hspace{3.5cm}\big\langle d_{1,0}\alpha,(\iota_{F^{\sharp}}\xi_1)\circ\cdots\circ(\iota_{F^{\sharp}}\xi_{k-2})(d_{1,0}\xi_{k-1})\big\rangle_{Z}\wedge\beta\\
&\hspace{1.2cm}+(-1)^{|\alpha||\beta|}(-1)^{|\alpha|+|\beta|+|\xi_1|+\cdots+|\xi_{k-2}|}(-1)^{|\alpha|(|\xi_1|-1+\cdots+|\xi_{k-2}|-1+|\xi_{k-1}|)}\\
&\hspace{3.5cm}\big\langle d_{1,0}\beta,(\iota_{F^{\sharp}}\xi_1)\circ\cdots\circ(\iota_{F^{\sharp}}\xi_{k-2})(d_{1,0}\xi_{k-1})\big\rangle_{Z}\wedge\alpha\\
&\hspace{1cm}=(-1)^{|\beta|(|\xi_1|-1+\cdots+|\xi_{k-1}|-1)}f_{k}(\alpha,\xi_1,\ldots,\xi_{k-1})\wedge\beta\\
&\hspace{1.2cm}+(-1)^{|\alpha||\beta|}(-1)^{|\alpha|(|\xi_1|-1+\cdots+|\xi_{k-1}|-1)}f_{k}(\beta,\xi_1,\ldots,\xi_{k-1})\wedge\alpha.\qedhere
\end{align*}
\end{proof}

Combining Prop.~\ref{prop:first}, Prop.~\ref{prop:second} and Prop.~\ref{prop:third}, we obtain the following result.

\begin{cor}\label{cor:derivation-f-k}
Let $k\geq 3$ and take $\xi_1,\ldots,\xi_{k-1},\alpha,\beta\in\Omega^{\bullet}(\mathcal{F})$. We then have
\begin{align*}
&(f_{k})_{sym}(\xi_1,\ldots,\xi_{k-1},\alpha\wedge\beta)\\
&\hspace{1cm}=(f_{k})_{sym}(\xi_1,\ldots,\xi_{k-1},\alpha)\wedge\beta+(-1)^{|\alpha||\beta|}(f_{k})_{sym}(\xi_1,\ldots,\xi_{k-1},\beta)\wedge\alpha.
\end{align*}
\end{cor}
\begin{proof}
We first note that
\begin{align}\label{eq:f-k-sym}
&(f_{k})_{sym}(\xi_1,\ldots,\xi_{k-1},\alpha\wedge\beta)\nonumber\\
&\hspace{1cm}=(-1)^{(|\alpha|+|\beta|-1)(|\xi_1|-1+\cdots+|\xi_{k-1}|-1)}\sum_{\sigma\in S_{k-1}}\epsilon(\sigma)f_{k}(\alpha\wedge\beta,\xi_{\sigma(1)},\ldots,\xi_{\sigma(k-1)})\nonumber\\
&\hspace{1cm}+\sum_{j=2}^{k-1}\sum_{\sigma\in S_{k-1}}\epsilon(\sigma)(-1)^{(|\alpha|+|\beta|-1)(|\xi_{\sigma(j)}|-1+\cdots+|\xi_{\sigma(k-1)}|-1)}\nonumber\\[-10pt]
&\hspace{5.5cm}f_{k}(\xi_{\sigma(1)},\ldots,\xi_{\sigma(j-1)},\alpha\wedge\beta,\xi_{\sigma(j)},\ldots,\xi_{\sigma(k-1)})\nonumber\\
&\hspace{1cm}+\sum_{\sigma\in S_{k-1}}\epsilon(\sigma)f_{k}(\xi_{\sigma(1)},\ldots,\xi_{\sigma(k-1)},\alpha\wedge\beta).
\end{align}
We investigate the sums appearing above, using the appropriate derivation rules for $f_{k}$.

 For the first sum, we use Prop.~\ref{prop:third} to get
	\begin{align*}
	&(-1)^{(|\alpha|+|\beta|-1)(|\xi_1|-1+\cdots+|\xi_{k-1}|-1)}\sum_{\sigma\in S_{k-1}}\epsilon(\sigma)f_{k}(\alpha\wedge\beta,\xi_{\sigma(1)},\ldots,\xi_{\sigma(k-1)})\\
	&=(-1)^{(|\alpha|+|\beta|-1)(|\xi_1|-1+\cdots+|\xi_{k-1}|-1)}\\
	&\hspace{1cm}\sum_{\sigma\in S_{k-1}}\epsilon(\sigma)
	\Big((-1)^{|\beta|(|\xi_1|-1+\cdots+|\xi_{k-1}|-1)}f_{k}(\alpha,\xi_{\sigma(1)},\ldots,\xi_{\sigma(k-1)})\wedge\beta\\[-5pt]
	&\hspace{3cm}+(-1)^{|\alpha||\beta|}(-1)^{|\alpha|(|\xi_1|-1+\cdots+|\xi_{k-1}|-1)}f_{k}(\beta,\xi_{\sigma(1)},\ldots,\xi_{\sigma(k-1)})\wedge\alpha\Big)\\
	&=(-1)^{(|\alpha|-1)(|\xi_1|-1+\cdots+|\xi_{k-1}|-1)}\sum_{\sigma\in S_{k-1}}\epsilon(\sigma)f_{k}(\alpha,\xi_{\sigma(1)},\ldots,\xi_{\sigma(k-1)})\wedge\beta\\
	&\hspace{1cm}+(-1)^{|\alpha||\beta|}(-1)^{(|\beta|-1)(|\xi_1|-1+\cdots+|\xi_{k-1}|-1)}\sum_{\sigma\in S_{k-1}}\epsilon(\sigma)f_{k}(\beta,\xi_{\sigma(1)},\ldots,\xi_{\sigma(k-1)})\wedge\alpha.
	\end{align*}
For the second sum, we use Prop.~\ref{prop:second} to get
\begin{align*}
&\sum_{j=2}^{k-1}\sum_{\sigma\in S_{k-1}}\epsilon(\sigma)(-1)^{(|\alpha|+|\beta|-1)(|\xi_{\sigma(j)}|-1+\cdots+|\xi_{\sigma(k-1)}|-1)}\\[-10pt]
&\hspace{3.5cm}f_{k}(\xi_{\sigma(1)},\ldots,\xi_{\sigma(j-1)},\alpha\wedge\beta,\xi_{\sigma(j)},\ldots,\xi_{\sigma(k-1)})\\
&=\sum_{j=2}^{k-1}\sum_{\sigma\in S_{k-1}}\epsilon(\sigma)(-1)^{(|\alpha|+|\beta|-1)(|\xi_{\sigma(j)}|-1+\cdots+|\xi_{\sigma(k-1)}|-1)}\\[-5pt]
&\hspace{0.6cm}\Big((-1)^{|\beta|(|\xi_{\sigma(j)}|-1+\cdots+|\xi_{\sigma(k-1)}|-1)}f_{k}(\xi_{\sigma(1)},\ldots,\xi_{\sigma(j-1)},\alpha,\xi_{\sigma(j)},\ldots,\xi_{\sigma(k-1)})\wedge\beta\\
&\hspace{0.7cm}+(-1)^{|\alpha||\beta|}(-1)^{|\alpha|(|\xi_{\sigma(j)}|-1+\cdots+|\xi_{\sigma(k-1)}|-1)}f_{k}(\xi_{\sigma(1)},\ldots,\xi_{\sigma(j-1)},\beta,\xi_{\sigma(j)},\ldots,\xi_{\sigma(k-1)})\wedge\alpha\Big)\\
&=\sum_{j=2}^{k-1}\sum_{\sigma\in S_{k-1}}\epsilon(\sigma)(-1)^{(|\alpha|-1)(|\xi_{\sigma(j)}|-1+\cdots+|\xi_{\sigma(k-1)}|-1)}\\[-10pt]
&\hspace{3.5cm}f_{k}(\xi_{\sigma(1)},\ldots,\xi_{\sigma(j-1)},\alpha,\xi_{\sigma(j)},\ldots,\xi_{\sigma(k-1)})\wedge\beta\\
&+(-1)^{|\alpha||\beta|}\sum_{j=2}^{k-1}\sum_{\sigma\in S_{k-1}}\epsilon(\sigma)(-1)^{(|\beta|-1)(|\xi_{\sigma(j)}|-1+\cdots+|\xi_{\sigma(k-1)}|-1)}\\[-10pt]
&\hspace{4cm}f_{k}(\xi_{\sigma(1)},\ldots,\xi_{\sigma(j-1)},\beta,\xi_{\sigma(j)},\ldots,\xi_{\sigma(k-1)})\wedge\alpha.
\end{align*}
For the third sum, we use Prop.~\ref{prop:first} to get
\begin{align*}
&\sum_{\sigma\in S_{k-1}}\epsilon(\sigma)f_{k}(\xi_{\sigma(1)},\ldots,\xi_{\sigma(k-1)},\alpha\wedge\beta)\\
&=\sum_{\sigma\in S_{k-1}}\epsilon(\sigma)\Big(f_{k}(\xi_{\sigma(1)},\ldots,\xi_{\sigma(k-1)},\alpha)\wedge\beta+(-1)^{|\alpha||\beta|}f_{k}(\xi_{\sigma(1)},\ldots,\xi_{\sigma(k-1)},\beta)\wedge\alpha\Big)\\
&=\sum_{\sigma\in S_{k-1}}\epsilon(\sigma)f_{k}(\xi_{\sigma(1)},\ldots,\xi_{\sigma(k-1)},\alpha)\wedge\beta+(-1)^{|\alpha||\beta|}\sum_{\sigma\in S_{k-1}}\epsilon(\sigma)f_{k}(\xi_{\sigma(1)},\ldots,\xi_{\sigma(k-1)},\beta)\wedge\alpha.
\end{align*}
Inserting these expressions into equation \eqref{eq:f-k-sym}, we obtain
\begin{align*}
&(f_{k})_{sym}(\xi_1,\ldots,\xi_{k-1},\alpha\wedge\beta)\\
&=(-1)^{(|\alpha|-1)(|\xi_1|-1+\cdots+|\xi_{k-1}|-1)}\sum_{\sigma\in S_{k-1}}\epsilon(\sigma)f_{k}(\alpha,\xi_{\sigma(1)},\ldots,\xi_{\sigma(k-1)})\wedge\beta\\
&\hspace{0.5cm}+(-1)^{|\alpha||\beta|}(-1)^{(|\beta|-1)(|\xi_1|-1+\cdots+|\xi_{k-1}|-1)}\sum_{\sigma\in S_{k-1}}\epsilon(\sigma)f_{k}(\beta,\xi_{\sigma(1)},\ldots,\xi_{\sigma(k-1)})\wedge\alpha\\
&\hspace{0.5cm}+\sum_{j=2}^{k-1}\sum_{\sigma\in S_{k-1}}\epsilon(\sigma)(-1)^{(|\alpha|-1)(|\xi_{\sigma(j)}|-1+\cdots+|\xi_{\sigma(k-1)}|-1)}\\[-10pt]
&\hspace{3.5cm}f_{k}(\xi_{\sigma(1)},\ldots,\xi_{\sigma(j-1)},\alpha,\xi_{\sigma(j)},\ldots,\xi_{\sigma(k-1)})\wedge\beta\\
&\hspace{0.5cm}+(-1)^{|\alpha||\beta|}\sum_{j=2}^{k-1}\sum_{\sigma\in S_{k-1}}\epsilon(\sigma)(-1)^{(|\beta|-1)(|\xi_{\sigma(j)}|-1+\cdots+|\xi_{\sigma(k-1)}|-1)}\\[-10pt]
&\hspace{4.5cm}f_{k}(\xi_{\sigma(1)},\ldots,\xi_{\sigma(j-1)},\beta,\xi_{\sigma(j)},\ldots,\xi_{\sigma(k-1)})\wedge\alpha\\
&\hspace{0.5cm}+\sum_{\sigma\in S_{k-1}}\epsilon(\sigma)f_{k}(\xi_{\sigma(1)},\ldots,\xi_{\sigma(k-1)},\alpha)\wedge\beta\\
&\hspace{0.5cm}+(-1)^{|\alpha||\beta|}\sum_{\sigma\in S_{k-1}}\epsilon(\sigma)f_{k}(\xi_{\sigma(1)},\ldots,\xi_{\sigma(k-1)},\beta)\wedge\alpha.
\end{align*}
Collecting the terms that factor through $\alpha$ and those that factor through $\beta$, we get
\[
(f_{k})_{sym}(\xi_1,\ldots,\xi_{k-1},\alpha)\wedge\beta+(-1)^{|\alpha||\beta|}(f_{k})_{sym}(\xi_1,\ldots,\xi_{k-1},\beta)\wedge\alpha.\qedhere
\]
\end{proof}

Recall that the multibrackets of arity $k\geq 3$ of the Oh-Park $L_{\infty}[1]$-algebra $(\Omega^{\bullet}(\mathcal{F})[1],\{\mu_k\})$ are given by $\mu_k=\frac{1}{2}(f_{k})_{sym}$. Therefore, Cor.~\ref{cor:derivation-f-k} implies that the multibrackets $\mu_k$ for $k\geq 3$ satisfy the desired derivation rule. Since we already know that the same holds for the first two multibrackets $\mu_1$ and $\mu_2$, we have now proved the following.

\begin{cor}\label{cor:oh-park}
The multibrackets of the Oh-Park $L_{\infty}[1]$-algebra $(\Omega^{\bullet}(\mathcal{F})[1],\{\mu_k\})$ satisfy
\[
\mu_{k}(\xi_1\odot\cdots\odot\xi_{k-1}\odot\alpha\wedge\beta)=\mu_{k}(\xi_1\odot\cdots\odot\xi_{k-1}\odot\alpha)\wedge\beta+(-1)^{|\alpha||\beta|}\mu_{k}(\xi_1\odot\cdots\odot\xi_{k-1}\odot\beta)\wedge\alpha.
\]
\end{cor}

Combining Lemma~\ref{lem:cattaneo-felder} and Cor.~\ref{cor:oh-park}, we see that Thm.~\ref{thm:derivation} holds. This finishes our discussion about derivation rules for the $L_{\infty}[1]$-algebras $(\Omega^{\bullet}(\mathcal{F})[1],\{\mu_k\})$ and $(\Omega^{\bullet}(\mathcal{F})[1],\{\lambda_k\})$.

\vspace{0.2cm}
\noindent
\underline{\emph{3.3.2 b) Arguments in $\Omega^{1}(\mathcal{F})\times\cdots\times\Omega^{1}(\mathcal{F})$.}}
We now start addressing the second step outlined at the start of \S\ref{subsub:higher}. We prove the following result, showing that the multibrackets of arity $k\geq 3$ of the Oh-Park $L_{\infty}[1]$-algebra agree with those of the Cattaneo-Felder $L_{\infty}[1]$-algebra when evaluated on arguments belonging to $\Omega^{1}(\mathcal{F})\times\cdots\times\Omega^{1}(\mathcal{F})$.

\begin{thm}\label{thm:one-forms}
Let $C\subset(M,\omega)$ be coisotropic with characteristic foliation $\mathcal{F}$ and pick a distribution $G$ complementary to $T\mathcal{F}$. Let $(\Omega^{\bullet}(\mathcal{F})[1],\{\mu_k\})$ be the Oh-Park $L_{\infty}[1]$-algebra. For $k\geq 3$ and  $\xi_1,\ldots,\xi_k\in\Omega^{1}(\mathcal{F})$, we have
\[
\mu_{k}(\xi_1\odot\cdots\odot\xi_k)=(-1)^{k}\hspace{-0.3cm}\sum_{1\leq i<j\leq k}\big(e^{R_Z}\big)_{k}(d_{2,-1}\xi_1\odot\cdots\odot d_{1,0}\xi_i\odot\cdots\odot d_{1,0}\xi_j\odot\cdots\odot d_{2,-1}\xi_k).
\]
\end{thm}

Before proving Thm.~\ref{thm:one-forms}, we establish an auxiliary result which investigates the relation between the operator $d_{2,-1}$ and the curvature $F\in\Gamma(\wedge^{2}G^{*}\otimes T\mathcal{F})$. Since both measure the lack of involutivity of the complement $G$, one would expect that they are indeed related.

\begin{lemma}\label{lem:relation}
Let $\xi\in\Gamma(\wedge^{k}T^{*}\mathcal{F})$. Pick $\eta\in\Gamma(G^{*}),Y\in\Gamma(G)$ and $V_1,\ldots,V_{k-1}\in\Gamma(T\mathcal{F})$. Then $d_{2,-1}\xi\in\Gamma(\wedge^{2}G^{*}\otimes\wedge^{k-1}T^{*}\mathcal{F})$ is related with $\iota_{F^{\sharp}}\xi\in\Gamma(G\otimes G^{*}\otimes\wedge^{k-1}T^{*}\mathcal{F})$ via
\[
(d_{2,-1}\xi)(Z^{\sharp}(\eta),Y,V_1,\ldots,V_{k-1})=-(\iota_{F^{\sharp}}\xi)(\eta,Y,V_1,\ldots,V_{k-1}).
\]
\end{lemma}
\begin{proof}
On one hand, using the formula \eqref{eq:d2-1} for the operator $d_{2,-1}$, we have
\[
(d_{2,-1}\xi)(Z^{\sharp}(\eta),Y,V_1,\ldots,V_{k-1})=-\xi\big(\text{pr}_{T\mathcal{F}}[Z^{\sharp}(\eta),Y],V_1,\ldots,V_{k-1}\big).
\]
On the other hand, according to Rem.~\ref{rem:contraction} we have
\begin{align*}
(\iota_{F^{\sharp}}\xi)(\eta,Y,V_1,\ldots,V_{k-1})&=\xi\big(F^{\sharp}(\eta,Y),V_1,\ldots,V_{k-1}\big)\\
&=\xi\big(F(Z^{\sharp}(\eta),Y),V_1,\ldots,V_{k-1}\big)\\
&=\xi\big(\text{pr}_{T\mathcal{F}}[Z^{\sharp}(\eta),Y],V_1,\ldots,V_{k-1}\big).\qedhere
\end{align*}
\end{proof}

\begin{cor}\label{cor:endomorphism}
If $\xi\in\Omega^{1}(\mathcal{F})$, then we have the following equality in $\text{End}(G^{*})$:
\[
(d_{2,-1}\xi)^{\flat}Z^{\sharp}=-\iota_{F^{\sharp}}\xi.
\]
\end{cor}
\begin{proof}
Lemma~\ref{lem:relation} implies that for $\eta\in\Gamma(G^{*})$ and $Y\in\Gamma(G)$, we have
\[
(d_{2,-1}\xi)(Z^{\sharp}(\eta),Y)=-(\iota_{F^{\sharp}}\xi)(\eta,Y).\qedhere
\]
\end{proof}

With these auxiliary results in place, we can now proceed with the proof of Thm.~\ref{thm:one-forms}.

\begin{proof}[Proof of Thm.~\ref{thm:one-forms}]
Recall from Cor.~\ref{cor:oh-park-invariant} that
\begin{align*}
f_{k}(\xi_1,\ldots,\xi_k)&=(-1)^{k-1}\big\langle d_{1,0}\xi_1,(\iota_{F^{\sharp}}\xi_2)\circ\cdots\circ(\iota_{F^{\sharp}}\xi_{k-1})(d_{1,0}\xi_k)\big\rangle_{Z}\\
&=-\big\langle d_{1,0}\xi_1,(d_{2,-1}\xi_2)^{\flat}Z^{\sharp}\cdots(d_{2,-1}\xi_{k-1})^{\flat}Z^{\sharp}(d_{1,0}\xi_k)\big\rangle_{Z},
\end{align*}
where we used Cor.~\ref{cor:endomorphism} in the last equality. It follows that
\[
\mu_{k}(\xi_1\odot\cdots\odot\xi_k)=-\frac{1}{2}\sum_{\sigma\in S_k}\big\langle d_{1,0}\xi_{\sigma(1)},(d_{2,-1}\xi_{\sigma(2)})^{\flat}Z^{\sharp}\cdots(d_{2,-1}\xi_{\sigma(k-1)})^{\flat}Z^{\sharp}(d_{1,0}\xi_{\sigma(k)})\big\rangle_{Z}.
\]
We rewrite this expression as follows,
\begin{align}\label{eq:intermediate}
&-\frac{1}{2}\sum_{1\leq i<j\leq k}\sum_{\substack{\sigma\in S_k\\
\sigma(i)=i\\
\sigma(j)=j}}\big\langle d_{1,0}\xi_{i},(d_{2,-1}\xi_{\sigma(1)})^{\flat}Z^{\sharp}\cdots\widehat{(d_{2,-1}\xi_{\sigma(i)})^{\flat}Z^{\sharp}}\cdots\nonumber\\[-30pt]
&\hspace{5cm}\cdots\widehat{(d_{2,-1}\xi_{\sigma(j)})^{\flat}Z^{\sharp}}\cdots(d_{2,-1}\xi_{\sigma(k)})^{\flat}Z^{\sharp}(d_{1,0}\xi_{j})\big\rangle_{Z}\nonumber\\
&-\frac{1}{2}\sum_{1\leq i<j\leq k}\sum_{\substack{\sigma\in S_k\\
		\sigma(i)=i\\
		\sigma(j)=j}}\big\langle d_{1,0}\xi_{j},(d_{2,-1}\xi_{\sigma(1)})^{\flat}Z^{\sharp}\cdots\widehat{(d_{2,-1}\xi_{\sigma(i)})^{\flat}Z^{\sharp}}\cdots\nonumber\\[-30pt]
&\hspace{5cm}\cdots\widehat{(d_{2,-1}\xi_{\sigma(j)})^{\flat}Z^{\sharp}}\cdots(d_{2,-1}\xi_{\sigma(k)})^{\flat}Z^{\sharp}(d_{1,0}\xi_{i})\big\rangle_{Z}.
\end{align}

\vspace{0.3cm}
\noindent
\underline{Claim:} For fixed $1\leq i<j\leq k$, we have
\begin{align*}
&\sum_{\substack{\sigma\in S_k\\
		\sigma(i)=i\\
		\sigma(j)=j}}\big\langle d_{1,0}\xi_{i},(d_{2,-1}\xi_{\sigma(1)})^{\flat}Z^{\sharp}\cdots\widehat{(d_{2,-1}\xi_{\sigma(i)})^{\flat}Z^{\sharp}}\cdots\\[-30pt]
&\hspace{4cm}\cdots\widehat{(d_{2,-1}\xi_{\sigma(j)})^{\flat}Z^{\sharp}}\cdots(d_{2,-1}\xi_{\sigma(k)})^{\flat}Z^{\sharp}(d_{1,0}\xi_{j})\big\rangle_{Z}\\[10pt]
&\hspace{0.5cm}=(-1)^{k-1}\big(e^{R_Z}\big)_{k}(d_{2,-1}\xi_1\odot\cdots\odot d_{1,0}\xi_i\odot\cdots\odot d_{1,0}\xi_j\odot\cdots\odot d_{2,-1}\xi_k).
\end{align*}

\vspace{0.1cm}
\noindent
To prove the claim, we may assume that $d_{1,0}\xi_i=\eta_i\otimes\alpha_i$ and $d_{1,0}\xi_j=\eta_j\otimes\alpha_j$ for $\eta_i,\eta_j\in\Gamma(G^{*})$ and $\alpha_i,\alpha_j\in\Gamma(T^{*}\mathcal{F})$. We then have
\begin{align*}
&\sum_{\substack{\sigma\in S_k\\
		\sigma(i)=i\\
		\sigma(j)=j}}\big\langle d_{1,0}\xi_{i},(d_{2,-1}\xi_{\sigma(1)})^{\flat}Z^{\sharp}\cdots\widehat{(d_{2,-1}\xi_{\sigma(i)})^{\flat}Z^{\sharp}}\cdots\\[-30pt]
&\hspace{4cm}\cdots\widehat{(d_{2,-1}\xi_{\sigma(j)})^{\flat}Z^{\sharp}}\cdots(d_{2,-1}\xi_{\sigma(k)})^{\flat}Z^{\sharp}(d_{1,0}\xi_{j})\big\rangle_{Z}\\[10pt]
&\hspace{0.5cm}=\sum_{\substack{\sigma\in S_k\\
		\sigma(i)=i\\
		\sigma(j)=j}}\big\langle \eta_i\otimes\alpha_i,(d_{2,-1}\xi_{\sigma(1)})^{\flat}Z^{\sharp}\cdots\widehat{(d_{2,-1}\xi_{\sigma(i)})^{\flat}Z^{\sharp}}\cdots\\[-30pt]
&\hspace{4cm}\cdots\widehat{(d_{2,-1}\xi_{\sigma(j)})^{\flat}Z^{\sharp}}\cdots(d_{2,-1}\xi_{\sigma(k)})^{\flat}Z^{\sharp}(\eta_j)\otimes\alpha_j)\big\rangle_{Z}\\[10pt]
&\hspace{0.5cm}=\sum_{\substack{\sigma\in S_k\\
		\sigma(i)=i\\
		\sigma(j)=j}}\eta_{i}\big(Z^{\sharp}(d_{2,-1}\xi_{\sigma(1)})^{\flat}Z^{\sharp}\cdots\widehat{(d_{2,-1}\xi_{\sigma(i)})^{\flat}Z^{\sharp}}\cdots\\[-30pt]
	&\hspace{4cm}\cdots\widehat{(d_{2,-1}\xi_{\sigma(j)})^{\flat}Z^{\sharp}}\cdots(d_{2,-1}\xi_{\sigma(k)})^{\flat}Z^{\sharp}(\eta_j)\big)\alpha_i\wedge\alpha_j\\[10pt]
&\hspace{0.5cm}=(-1)^{k}\big(e^{R_Z}\big)_{k}(\eta_i\odot\eta_j\odot d_{2,-1}\xi_1\odot\cdots\odot\widehat{d_{2,-1}\xi_i}\odot\cdots\odot\widehat{d_{2,-1}\xi_j}\odot\cdots\odot d_{2,-1}\xi_k)\alpha_i\wedge\alpha_j,
\end{align*}
where we used equation \eqref{eq:one-one-two} in the last equality. Now using Claim~2 in Rem.~\ref{rem:second}, we obtain
\begin{align*}
&(-1)^{k-1}\big(e^{R_Z}\big)_{k}\big((\eta_i\otimes\alpha_i)\odot(\eta_j\otimes\alpha_j)\odot d_{2,-1}\xi_1\odot\cdots\odot\widehat{d_{2,-1}\xi_i}\odot\cdots\odot\widehat{d_{2,-1}\xi_j}\odot\cdots\odot d_{2,-1}\xi_k\big)\\
&\hspace{0.5cm}=(-1)^{k-1}\big(e^{R_Z}\big)_{k}(d_{1,0}\xi_i\odot d_{1,0}\xi_j\odot d_{2,-1}\xi_1\odot\cdots\odot\widehat{d_{2,-1}\xi_i}\odot\cdots\odot\widehat{d_{2,-1}\xi_j}\odot\cdots\odot d_{2,-1}\xi_k)\\
&\hspace{0.5cm}=(-1)^{k-1}\big(e^{R_Z}\big)_{k}(d_{2,-1}\xi_1\odot\cdots\odot d_{1,0}\xi_i\odot\cdots\odot d_{1,0}\xi_j\odot\cdots\odot d_{2,-1}\xi_k).
\end{align*}

\vspace{0.1cm}
\noindent
Having established the claim, we now return to the expression \eqref{eq:intermediate}. We obtain
\begin{align*}
&\mu_{k}(\xi_1\odot\cdots\odot\xi_k)\\
&\hspace{1cm}=\frac{(-1)^{k}}{2}\sum_{1\leq i <j\leq k}\big(e^{R_Z}\big)_{k}(d_{2,-1}\xi_1\odot\cdots\odot d_{1,0}\xi_i\odot\cdots\odot d_{1,0}\xi_j\odot\cdots\odot d_{2,-1}\xi_k)\\
&\hspace{1.5cm}+\frac{(-1)^{k}}{2}\sum_{1\leq i <j\leq k}\big(e^{R_Z}\big)_{k}(d_{2,-1}\xi_1\odot\cdots\odot d_{1,0}\xi_i\odot\cdots\odot d_{1,0}\xi_j\odot\cdots\odot d_{2,-1}\xi_k)\\
&\hspace{1cm}=(-1)^{k}\sum_{1\leq i <j\leq k}\big(e^{R_Z}\big)_{k}(d_{2,-1}\xi_1\odot\cdots\odot d_{1,0}\xi_i\odot\cdots\odot d_{1,0}\xi_j\odot\cdots\odot d_{2,-1}\xi_k).\qedhere
\end{align*}
\end{proof}

Upon comparing Thm.~\ref{thm:one-forms} with Thm.~\ref{thm:first-formulas}, we see that the multibrackets of arity $k\geq 3$ of the Oh-Park $L_{\infty}[1]$-algebra $(\Omega^{\bullet}(\mathcal{F})[1],\{\mu_k\})$ agree with those of the Cattaneo-Felder $L_{\infty}[1]$-algebra $(\Omega^{\bullet}(\mathcal{F})[1],\{\lambda_k\})$ when evaluated on tuples belonging to $\Omega^{1}(\mathcal{F})\times\cdots\times\Omega^{1}(\mathcal{F})$.

\vspace{0.2cm}
\noindent
\underline{\emph{3.3.2 c) Arguments in $\Omega^{1}(\mathcal{F})\times\cdots\times\Omega^{1}(\mathcal{F})\times C^{\infty}(C)$.}}
We continue addressing the second step outlined at the start of \S\ref{subsub:higher}. We prove the following result, showing that the multibrackets of arity $k\geq 3$ of the Oh-Park $L_{\infty}[1]$-algebra agree with those of the Cattaneo-Felder $L_{\infty}[1]$-algebra when evaluated on arguments belonging to $\Omega^{1}(\mathcal{F})\times\cdots\times\Omega^{1}(\mathcal{F})\times C^{\infty}(C)
$.

\begin{thm}\label{thm:arg2}
Let $C\subset(M,\omega)$ be coisotropic with characteristic foliation $\mathcal{F}$ and pick a distribution $G$ complementary to $T\mathcal{F}$. Let $(\Omega^{\bullet}(\mathcal{F})[1],\{\mu_k\})$ be the Oh-Park $L_{\infty}[1]$-algebra. For $k\geq 3$, take $\xi_1,\ldots,\xi_{k-1}\in\Omega^{1}(\mathcal{F})$ and $g\in C^{\infty}(C)$. We then have
\[
\mu_{k}(\xi_1\odot\cdots\odot\xi_{k-1}\odot g)=(-1)^{k}\sum_{i=1}^{k-1}\big(e^{R_Z}\big)_{k}\big(d_{1,0}g\odot d_{1,0}\xi_{i}\odot d_{2,-1}\xi_{1}\odot\cdots\odot\widehat{d_{2,-1}\xi_i}\odot\cdots\odot d_{2,-1}\xi_{k-1}\big).
\]
\end{thm} 
\begin{proof}
Using Cor.~\ref{cor:endomorphism}, we now have that
\begin{align*}
f_{k}(\xi_1,\ldots,\xi_{k-1},g)&=(-1)^{k-1}\big\langle d_{1,0}\xi_1,(\iota_{F^{\sharp}}\xi_2)\circ\cdots\circ(\iota_{F^{\sharp}}\xi_{k-1})(d_{1,0}g)\big\rangle_{Z}\\
&=-\big\langle d_{1,0}\xi_1,(d_{2,-1}\xi_2)^{\flat}Z^{\sharp}\cdots(d_{2,-1}\xi_{k-1})^{\flat}Z^{\sharp}(d_{1,0}g)\big\rangle_{Z}.
\end{align*}
Similarly, we have
\begin{align*}
f_{k}(g,\xi_1,\ldots,\xi_{k-1})&=(-1)^{k}\big\langle d_{1,0}g,(\iota_{F^{\sharp}}\xi_1)\circ\cdots\circ(\iota_{F^{\sharp}}\xi_{k-2})(d_{1,0}\xi_{k-1})\big\rangle_{Z}\\
&=\big\langle d_{1,0}g,(d_{2,-1}\xi_1)^{\flat}Z^{\sharp}\cdots(d_{2,-1}\xi_{k-2})^{\flat}Z^{\sharp}(d_{1,0}\xi_{k-1})\big\rangle_{Z},
\end{align*}
whereas $f_{k}(\xi_1,\ldots,g,\ldots,\xi_{k-1})$ vanishes. It then follows that
\begin{align}\label{eq:muk}
\mu_{k}(\xi_1\odot\cdots\odot\xi_{k-1}\odot g)&=-\frac{1}{2}\sum_{\sigma\in S_{k-1}}\big\langle d_{1,0}\xi_{\sigma(1)},(d_{2,-1}\xi_{\sigma(2)})^{\flat}Z^{\sharp}\cdots(d_{2,-1}\xi_{\sigma(k-1)})^{\flat}Z^{\sharp}(d_{1,0}g)\big\rangle_{Z}\nonumber\\
&\hspace{-1.4cm}+\frac{1}{2}\sum_{\sigma\in S_{k-1}}\big\langle d_{1,0}g,(d_{2,-1}\xi_{\sigma(1)})^{\flat}Z^{\sharp}\cdots(d_{2,-1}\xi_{\sigma(k-2)})^{\flat}Z^{\sharp}(d_{1,0}\xi_{\sigma(k-1)})\big\rangle_{Z}.
\end{align}

\vspace{0.1cm}
\noindent
\underline{Claim 1:} We have that
 \begin{align*}
 &\sum_{\sigma\in S_{k-1}}\big\langle d_{1,0}g,(d_{2,-1}\xi_{\sigma(1)})^{\flat}Z^{\sharp}\cdots(d_{2,-1}\xi_{\sigma(k-2)})^{\flat}Z^{\sharp}(d_{1,0}\xi_{\sigma(k-1)})\big\rangle_{Z}\\[-10pt]
 &\hspace{0.5cm}=(-1)^{k}\sum_{i=1}^{k-1}\big(e^{R_Z}\big)_{k}\big(d_{1,0}g\odot d_{1,0}\xi_{i}\odot d_{2,-1}\xi_{1}\odot\cdots\odot\widehat{d_{2,-1}\xi_i}\odot\cdots\odot d_{2,-1}\xi_{k-1}\big).
 \end{align*}
 
\noindent
To prove the claim, note that
\begin{align*}
&\sum_{\sigma\in S_{k-1}}\big\langle d_{1,0}g,(d_{2,-1}\xi_{\sigma(1)})^{\flat}Z^{\sharp}\cdots(d_{2,-1}\xi_{\sigma(k-2)})^{\flat}Z^{\sharp}(d_{1,0}\xi_{\sigma(k-1)})\big\rangle_{Z}\\
&=\sum_{i=1}^{k-1}\sum_{\substack{\sigma\in S_{k-1}\\ \sigma(i)=i}}\big\langle d_{1,0}g,(d_{2,-1}\xi_{\sigma(1)})^{\flat}Z^{\sharp}\cdots\widehat{(d_{2,-1}\xi_{\sigma(i)})^{\flat}Z^{\sharp}}\cdots(d_{2,-1}\xi_{\sigma(k-1)})^{\flat}Z^{\sharp}(d_{1,0}\xi_{i})\big\rangle_{Z}.
\end{align*}
Hence, Claim 1 follows as soon as we show that
\begin{align}\label{eq:to-show-claim}
&\sum_{\substack{\sigma\in S_{k-1}\\ \sigma(i)=i}}\big\langle d_{1,0}g,(d_{2,-1}\xi_{\sigma(1)})^{\flat}Z^{\sharp}\cdots\widehat{(d_{2,-1}\xi_{\sigma(i)})^{\flat}Z^{\sharp}}\cdots(d_{2,-1}\xi_{\sigma(k-1)})^{\flat}Z^{\sharp}(d_{1,0}\xi_{i})\big\rangle_{Z}\nonumber\\[-15pt]
&\hspace{1.5cm}=(-1)^{k}\big(e^{R_Z}\big)_{k}\big(d_{1,0}g\odot d_{1,0}\xi_{i}\odot d_{2,-1}\xi_{1}\odot\cdots\odot\widehat{d_{2,-1}\xi_i}\odot\cdots\odot d_{2,-1}\xi_{k-1}\big).
\end{align}

\vspace{0.1cm}
\noindent
To do so, we may assume that $d_{1,0}\xi_i=\eta_i\otimes\alpha_i$ for $\eta_i\in\Gamma(G^{*})$ and $\alpha_i\in\Gamma(T^{*}\mathcal{F})$. Then
\begin{align*}
&\sum_{\substack{\sigma\in S_{k-1}\\ \sigma(i)=i}}\big\langle d_{1,0}g,(d_{2,-1}\xi_{\sigma(1)})^{\flat}Z^{\sharp}\cdots\widehat{(d_{2,-1}\xi_{\sigma(i)})^{\flat}Z^{\sharp}}\cdots(d_{2,-1}\xi_{\sigma(k-1)})^{\flat}Z^{\sharp}(d_{1,0}\xi_{i})\big\rangle_{Z}\\
&=\sum_{\substack{\sigma\in S_{k-1}\\ \sigma(i)=i}}\big\langle d_{1,0}g,(d_{2,-1}\xi_{\sigma(1)})^{\flat}Z^{\sharp}\cdots\widehat{(d_{2,-1}\xi_{\sigma(i)})^{\flat}Z^{\sharp}}\cdots(d_{2,-1}\xi_{\sigma(k-1)})^{\flat}Z^{\sharp}(\eta_i)\otimes\alpha_i\big\rangle_{Z}\\
&=\sum_{\substack{\sigma\in S_{k-1}\\ \sigma(i)=i}}d_{1,0}g\big(Z^{\sharp}(d_{2,-1}\xi_{\sigma(1)})^{\flat}Z^{\sharp}\cdots\widehat{(d_{2,-1}\xi_{\sigma(i)})^{\flat}Z^{\sharp}}\cdots(d_{2,-1}\xi_{\sigma(k-1)})^{\flat}Z^{\sharp}(\eta_i)\big)\alpha_i\\
&=(-1)^{k}\big(e^{R_Z}\big)_{k}\big(d_{1,0}g\odot\eta_i\odot d_{2,-1}\xi_{1}\odot\cdots\odot\widehat{d_{2,-1}\xi_i}\odot\cdots\odot d_{2,-1}\xi_{k-1}\big)\alpha_i\\
&=(-1)^{k}\big(e^{R_Z}\big)_{k}\big(d_{1,0}g\odot(\eta_i\otimes\alpha_i)\odot d_{2,-1}\xi_{1}\odot\cdots\odot\widehat{d_{2,-1}\xi_i}\odot\cdots\odot d_{2,-1}\xi_{k-1}\big)\\
&=(-1)^{k}\big(e^{R_Z}\big)_{k}\big(d_{1,0}g\odot d_{1,0}\xi_i\odot d_{2,-1}\xi_{1}\odot\cdots\odot\widehat{d_{2,-1}\xi_i}\odot\cdots\odot d_{2,-1}\xi_{k-1}\big),
\end{align*}
using equation \eqref{eq:one-one-two} in the third equality and Claim 2 from Rem.~\ref{rem:second} in the fourth equality. This shows that the equation \eqref{eq:to-show-claim} holds, which in turn concludes the proof of Claim 1.

\vspace{0.2cm}
\noindent
\underline{Claim 2:} We have that
\begin{align*}
&\sum_{\sigma\in S_{k-1}}\big\langle d_{1,0}\xi_{\sigma(1)},(d_{2,-1}\xi_{\sigma(2)})^{\flat}Z^{\sharp}\cdots(d_{2,-1}\xi_{\sigma(k-1)})^{\flat}Z^{\sharp}(d_{1,0}g)\big\rangle_{Z}\\[-10pt]
&\hspace{0.5cm}=(-1)^{k-1}\sum_{i=1}^{k-1}\big(e^{R_Z}\big)_{k}\big(d_{1,0}g\odot d_{1,0}\xi_{i}\odot d_{2,-1}\xi_{1}\odot\cdots\odot\widehat{d_{2,-1}\xi_i}\odot\cdots\odot d_{2,-1}\xi_{k-1}\big).
\end{align*}

\noindent
The proof of Claim 2 is analogous to the proof of Claim 1. This time, we have
\begin{align*}
	&\sum_{\sigma\in S_{k-1}}\big\langle d_{1,0}\xi_{\sigma(1)},(d_{2,-1}\xi_{\sigma(2)})^{\flat}Z^{\sharp}\cdots(d_{2,-1}\xi_{\sigma(k-1)})^{\flat}Z^{\sharp}(d_{1,0}g)\big\rangle_{Z}\\
	&=\sum_{i=1}^{k-1}\sum_{\substack{\sigma\in S_{k-1}\\ \sigma(i)=i}}\big\langle d_{1,0}\xi_i,(d_{2,-1}\xi_{\sigma(1)})^{\flat}Z^{\sharp}\cdots\widehat{(d_{2,-1}\xi_{\sigma(i)})^{\flat}Z^{\sharp}}\cdots(d_{2,-1}\xi_{\sigma(k-1)})^{\flat}Z^{\sharp}(d_{1,0}g)\big\rangle_{Z}.
\end{align*}
Hence, Claim 2 follows as soon as we show that
\begin{align}\label{eq:to-show-claim2}
	&\sum_{\substack{\sigma\in S_{k-1}\\ \sigma(i)=i}}\big\langle d_{1,0}\xi_i,(d_{2,-1}\xi_{\sigma(1)})^{\flat}Z^{\sharp}\cdots\widehat{(d_{2,-1}\xi_{\sigma(i)})^{\flat}Z^{\sharp}}\cdots(d_{2,-1}\xi_{\sigma(k-1)})^{\flat}Z^{\sharp}(d_{1,0}g)\big\rangle_{Z}\nonumber\\[-15pt]
	&\hspace{1.2cm}=(-1)^{k-1}\big(e^{R_Z}\big)_{k}\big(d_{1,0}g\odot d_{1,0}\xi_{i}\odot d_{2,-1}\xi_{1}\odot\cdots\odot\widehat{d_{2,-1}\xi_i}\odot\cdots\odot d_{2,-1}\xi_{k-1}\big).
\end{align}

\vspace{0.1cm}
\noindent
To do so, we may assume that $d_{1,0}\xi_i=\eta_i\otimes\alpha_i$ for $\eta_i\in\Gamma(G^{*})$ and $\alpha_i\in\Gamma(T^{*}\mathcal{F})$. Then
\begin{align*}
&\sum_{\substack{\sigma\in S_{k-1}\\ \sigma(i)=i}}\big\langle d_{1,0}\xi_i,(d_{2,-1}\xi_{\sigma(1)})^{\flat}Z^{\sharp}\cdots\widehat{(d_{2,-1}\xi_{\sigma(i)})^{\flat}Z^{\sharp}}\cdots(d_{2,-1}\xi_{\sigma(k-1)})^{\flat}Z^{\sharp}(d_{1,0}g)\big\rangle_{Z}\\
&=\sum_{\substack{\sigma\in S_{k-1}\\ \sigma(i)=i}}\big\langle \eta_i\otimes\alpha_i,(d_{2,-1}\xi_{\sigma(1)})^{\flat}Z^{\sharp}\cdots\widehat{(d_{2,-1}\xi_{\sigma(i)})^{\flat}Z^{\sharp}}\cdots(d_{2,-1}\xi_{\sigma(k-1)})^{\flat}Z^{\sharp}(d_{1,0}g)\big\rangle_{Z}\\
&=\sum_{\substack{\sigma\in S_{k-1}\\ \sigma(i)=i}}\eta_{i}\big(Z^{\sharp}(d_{2,-1}\xi_{\sigma(1)})^{\flat}Z^{\sharp}\cdots\widehat{(d_{2,-1}\xi_{\sigma(i)})^{\flat}Z^{\sharp}}\cdots(d_{2,-1}\xi_{\sigma(k-1)})^{\flat}Z^{\sharp}(d_{1,0}g)\big)\alpha_{i}\\
&=(-1)^{k}\big(e^{R_Z}\big)_{k}\big(\eta_i\odot d_{1,0}g\odot d_{2,-1}\xi_1\odot\cdots\odot\widehat{d_{2,-1}\xi_i}\odot\cdots\odot d_{2,-1}\xi_{k-1}\big)\alpha_i\\
&=(-1)^{k-1}\big(e^{R_Z}\big)_{k}\big(d_{1,0}g\odot(\eta_i\otimes\alpha_i) \odot d_{2,-1}\xi_1\odot\cdots\odot\widehat{d_{2,-1}\xi_i}\odot\cdots\odot d_{2,-1}\xi_{k-1}\big)\\
&=(-1)^{k-1}\big(e^{R_Z}\big)_{k}\big(d_{1,0}g\odot d_{1,0}\xi_i \odot d_{2,-1}\xi_1\odot\cdots\odot\widehat{d_{2,-1}\xi_i}\odot\cdots\odot d_{2,-1}\xi_{k-1}\big),
\end{align*}
where we again used equation \eqref{eq:one-one-two} and Claim 2 from Rem.~\ref{rem:second}. We have now showed that equation \eqref{eq:to-show-claim2} holds, which in turn concludes the proof of Claim 2.

\vspace{0.1cm}
\noindent
Having established Claim 1 and Claim 2, we now return to the expression \eqref{eq:muk}. We get
\begin{align*}
&\mu_{k}(\xi_1\odot\cdots\odot\xi_{k-1}\odot g)\\
&\hspace{1cm}=\frac{(-1)^{k}}{2}\sum_{i=1}^{k-1}\big(e^{R_Z}\big)_{k}\big(d_{1,0}g\odot d_{1,0}\xi_{i}\odot d_{2,-1}\xi_{1}\odot\cdots\odot\widehat{d_{2,-1}\xi_i}\odot\cdots\odot d_{2,-1}\xi_{k-1}\big)\\
&\hspace{1.5cm}+\frac{(-1)^{k}}{2}\sum_{i=1}^{k-1}\big(e^{R_Z}\big)_{k}\big(d_{1,0}g\odot d_{1,0}\xi_{i}\odot d_{2,-1}\xi_{1}\odot\cdots\odot\widehat{d_{2,-1}\xi_i}\odot\cdots\odot d_{2,-1}\xi_{k-1}\big)\\
&\hspace{1cm}=(-1)^{k}\sum_{i=1}^{k-1}\big(e^{R_Z}\big)_{k}\big(d_{1,0}g\odot d_{1,0}\xi_{i}\odot d_{2,-1}\xi_{1}\odot\cdots\odot\widehat{d_{2,-1}\xi_i}\odot\cdots\odot d_{2,-1}\xi_{k-1}\big).\qedhere
\end{align*}
\end{proof}

Upon comparing Thm.~\ref{thm:arg2} with Thm.~\ref{thm:first-formulas}, we see that the multibrackets of arity $k\geq 3$ of the Oh-Park $L_{\infty}[1]$-algebra $(\Omega^{\bullet}(\mathcal{F})[1],\{\mu_k\})$ agree with those of the Cattaneo-Felder $L_{\infty}[1]$-algebra $(\Omega^{\bullet}(\mathcal{F})[1],\{\lambda_k\})$ when evaluated on arguments in $\Omega^{1}(\mathcal{F})\times\cdots\times\Omega^{1}(\mathcal{F})\times C^{\infty}(C)$.

\vspace{0.2cm}
\noindent
\underline{\emph{3.3.2 d) Arguments in $\Omega^{1}(\mathcal{F})\times\cdots\times\Omega^{1}(\mathcal{F})\times C^{\infty}(C)\times C^{\infty}(C)$.}} We finish addressing the second step outlined at the start of \S\ref{subsub:higher}. We will now show that the multibrackets of arity $k\geq 3$ of the Oh-Park $L_{\infty}[1]$-algebra agree with those of the Cattaneo-Felder $L_{\infty}[1]$-algebra when evaluated on arguments belonging to $\Omega^{1}(\mathcal{F})\times\cdots\times\Omega^{1}(\mathcal{F})\times C^{\infty}(C)\times C^{\infty}(C)$.

\begin{thm}\label{thm:arg3}
	Let $C\subset(M,\omega)$ be coisotropic with characteristic foliation $\mathcal{F}$ and pick a distribution $G$ complementary to $T\mathcal{F}$. Let $(\Omega^{\bullet}(\mathcal{F})[1],\{\mu_k\})$ be the Oh-Park $L_{\infty}[1]$-algebra. For $k\geq 3$, take $\xi_1,\ldots,\xi_{k-2}\in\Omega^{1}(\mathcal{F})$ and $g,h\in C^{\infty}(C)$. We then have
	\[
	\mu_{k}(\xi_1\odot\cdots\odot\xi_{k-2}\odot g\odot h)=(-1)^{k}\big(e^{R_Z}\big)_{k}(d_{1,0}g\odot d_{1,0}h\odot d_{2,-1}\xi_1\odot\cdots\odot d_{2,-1}\xi_{k-2}).
	\]
\end{thm} 
\begin{proof}
We now have that
\begin{align*}
f_{k}(g,\xi_1,\ldots,\xi_{k-2},h)&=(-1)^{k}\big\langle d_{1,0}g,(\iota_{F^{\sharp}}\xi_1)\circ\cdots\circ(\iota_{F^{\sharp}}\xi_{k-2})(d_{1,0}h)\big\rangle_{Z}\\
&=\big\langle d_{1,0}g,(d_{2,-1}\xi_1)^{\flat}Z^{\sharp}\cdots(d_{2,-1}\xi_{k-2})^{\flat}Z^{\sharp}(d_{1,0}h)\big\rangle_{Z}.
\end{align*}
It follows that
\begin{align}\label{eq:muk-one-two}
\mu_{k}(\xi_1\odot\cdots\odot\xi_{k-2}\odot g\odot h)&=\frac{1}{2}\sum_{\sigma\in S_{k-2}}\big\langle d_{1,0}g,(d_{2,-1}\xi_{\sigma(1)})^{\flat}Z^{\sharp}\cdots(d_{2,-1}\xi_{\sigma(k-2)})^{\flat}Z^{\sharp}(d_{1,0}h)\big\rangle_{Z}\nonumber\\
&\hspace{-1cm}-\frac{1}{2}\sum_{\sigma\in S_{k-2}}\big\langle d_{1,0}h,(d_{2,-1}\xi_{\sigma(1)})^{\flat}Z^{\sharp}\cdots(d_{2,-1}\xi_{\sigma(k-2)})^{\flat}Z^{\sharp}(d_{1,0}g)\big\rangle_{Z}.
\end{align}
Next, we compute
\begin{align*}
&\sum_{\sigma\in S_{k-2}}\big\langle d_{1,0}g,(d_{2,-1}\xi_{\sigma(1)})^{\flat}Z^{\sharp}\cdots(d_{2,-1}\xi_{\sigma(k-2)})^{\flat}Z^{\sharp}(d_{1,0}h)\big\rangle_{Z}\\
&\hspace{1cm}=\sum_{\sigma\in S_{k-2}}(d_{1,0}g)\big(Z^{\sharp}(d_{2,-1}\xi_{\sigma(1)})^{\flat}Z^{\sharp}\cdots(d_{2,-1}\xi_{\sigma(k-2)})^{\flat}Z^{\sharp}(d_{1,0}h)\big)\\
&\hspace{1cm}=(-1)^{k}\big(e^{R_Z}\big)_{k}(d_{1,0}g\odot d_{1,0}h\odot d_{2,-1}\xi_1\odot\cdots\odot d_{2,-1}\xi_{k-2}),
\end{align*}
where we used equation \eqref{eq:one-one-two} in the last equality. For the same reason, we have
\begin{align*}
&\sum_{\sigma\in S_{k-2}}\big\langle d_{1,0}h,(d_{2,-1}\xi_{\sigma(1)})^{\flat}Z^{\sharp}\cdots(d_{2,-1}\xi_{\sigma(k-2)})^{\flat}Z^{\sharp}(d_{1,0}g)\big\rangle_{Z}\\
&\hspace{1cm}=(-1)^{k}\big(e^{R_Z}\big)_{k}(d_{1,0}h\odot d_{1,0}g\odot d_{2,-1}\xi_1\odot\cdots\odot d_{2,-1}\xi_{k-2})\\
&\hspace{1cm}=(-1)^{k-1}\big(e^{R_Z}\big)_{k}(d_{1,0}g\odot d_{1,0}h\odot d_{2,-1}\xi_1\odot\cdots\odot d_{2,-1}\xi_{k-2}).
\end{align*}
Returning to the expression \eqref{eq:muk-one-two}, we obtain
\begin{align*}
\mu_{k}(\xi_1\odot\cdots\odot\xi_{k-2}\odot g\odot h)&=\frac{(-1)^{k}}{2}\big(e^{R_Z}\big)_{k}(d_{1,0}g\odot d_{1,0}h\odot d_{2,-1}\xi_1\odot\cdots\odot d_{2,-1}\xi_{k-2})\\
&\hspace{0.5cm}+\frac{(-1)^{k}}{2}\big(e^{R_Z}\big)_{k}(d_{1,0}g\odot d_{1,0}h\odot d_{2,-1}\xi_1\odot\cdots\odot d_{2,-1}\xi_{k-2})\\
&=(-1)^{k}\big(e^{R_Z}\big)_{k}(d_{1,0}g\odot d_{1,0}h\odot d_{2,-1}\xi_1\odot\cdots\odot d_{2,-1}\xi_{k-2}).\qedhere
\end{align*}
\end{proof}

Upon comparing Thm.~\ref{thm:arg3} with Thm.~\ref{thm:first-formulas}, we see that the multibrackets of arity $k\geq 3$ of the Oh-Park $L_{\infty}[1]$-algebra $(\Omega^{\bullet}(\mathcal{F})[1],\{\mu_k\})$ agree with those of the Cattaneo-Felder $L_{\infty}[1]$-algebra $(\Omega^{\bullet}(\mathcal{F})[1],\{\lambda_k\})$ when evaluated on tuples in $\Omega^{1}(\mathcal{F})\times\cdots\times\Omega^{1}(\mathcal{F})\times C^{\infty}(C)\times C^{\infty}(C)$.

\subsubsection{Conclusion}
We now showed that the Oh-Park $L_{\infty}[1]$-algebra $(\Omega^{\bullet}(\mathcal{F})[1],\{\mu_k\})$ agrees with the Cattaneo-Felder $L_{\infty}[1]$-algebra $(\Omega^{\bullet}(\mathcal{F})[1],\{\lambda_k\})$. Indeed, the unary brackets coincide by definition. The binary brackets were shown to agree in \S\ref{subsubsec:binary}, whereas the multibrackets of higher arity were shown to agree in \S\ref{subsub:higher}. In summary, we proved the following.

\begin{cor}\label{cor:agree}
Let $C\subset(M,\omega)$ be coisotropic with characteristic foliation $\mathcal{F}$ and pick a complement $G$ to $T\mathcal{F}$. The associated Oh-Park and Catteneo-Felder $L_{\infty}[1]$-algebras agree.
\end{cor}

\section*{Appendix}
We recall the basics of $L_{\infty}[1]$-algebras. Below, let $V=\bigoplus_{i\in\mathbb{Z}}V^i$ be a graded vector space.

\begin{itemize}
	\item For each $k\in\mathbb{Z}$, we denote by $V[k]$ the graded vector space whose component $(V[k])^{i}$ in degree $i\in\mathbb{Z}$ is given by $V^{k+i}$.
	\item Consider the symmetric group $S_n$. Given an ordered partition $i_1+\cdots+i_k=n$, we denote by $S_{(i_1,\ldots,i_k)}\subset S_n$ the set of permutations $\sigma\in S_n$ satisfying $\sigma(i)<\sigma(i+1)$ for all $i\neq i_1,i_1+i_2,\ldots,i_1+i_2+\cdots+i_{k-1}$. These are the so-called $(i_1,\ldots,i_k)$-shuffles.
	\item 
	For all $n\geq 1$, the symmetric group $S_n$ acts on $V^{\otimes n}$ via the formula 
	\[
	\sigma(v_1\otimes\cdots\otimes v_n)=\epsilon(\sigma)v_{\sigma(1)}\otimes\cdots\otimes v_{\sigma(n)}.
	\]
	Here $\epsilon(\sigma):=\epsilon(\sigma,v_1,\ldots,v_n)$ is the Koszul sign. We denote the space of coinvariants by $S^{n}V$ and we set $v_1\odot\cdots\odot v_n$ to be the image of $v_1\otimes\cdots\otimes v_n$ under the natural projection $V^{\otimes n}\rightarrow S^{n}V$. The space $\overline{S}V:=\bigoplus_{n\geq 1}S^{n}V$ is the reduced symmetric coalgebra of $V$, with coproduct $\overline{\Delta}$ defined by
	\[
	\hspace{1cm}\overline{\Delta}(v_1\odot\cdots\odot v_n)=\sum_{i=1}^{n-1}\sum_{\sigma\in S_{(i,n-i)}}\epsilon(\sigma)(v_{\sigma(1)}\odot\cdots\odot v_{\sigma(i)})\otimes (v_{\sigma(i+1)}\odot\cdots\odot v_{\sigma(n)}).
	\]	
	\item A degree $k$ coderivation of $(\overline{S}V,\overline{\Delta})$ is a linear map $Q:\overline{S}V\rightarrow \overline{S}V$ of degree $k$ such that the identity $\overline{\Delta}\circ Q = (Q\otimes\text{Id}+\text{Id}\otimes Q)\circ\overline{\Delta}$ holds true. There is a degree zero graded linear isomorphism
	\[
	\text{Coder}^{\bullet}(\overline{S}V)\longrightarrow\bigoplus_{n\geq 1}\text{Hom}^{\bullet}(S^{n}V,V):Q\mapsto \{Q_n\}_{n\geq 1}.
	\] 
	Here $Q_n$ is called the $n$-th Taylor coefficient of $Q$, which is defined by the composition
	\[
	S^{n}V\hookrightarrow \overline{S}V\overset{Q}{\longrightarrow}\overline{S}V\overset{\text{pr}_{1}}{\longrightarrow}V.
	\]
	We can reconstruct the coderivation $Q$ out of its Taylor coefficients $\{Q_n\}_{n\geq 1}$ via
	\begin{align*}
		\hspace{1cm}Q(v_1\odot\cdots\odot v_n)=\sum_{i=1}^n\sum_{\sigma\in S_{(i,n-i)}}\epsilon(\sigma)Q_i(v_{\sigma(1)}\odot\cdots\odot v_{\sigma(i)})\odot v_{\sigma(i+1)}\odot\cdots\odot v_{\sigma(n)}.
	\end{align*}
	\item An $L_{\infty}[1]$-algebra structure on $V$ is given by a codifferential $Q$ of the reduced symmetric coalgebra $(\overline{S}V,\overline{\Delta})$. That is, $Q$ is a degree one coderivation and $Q\circ Q=0$. Expressing this condition in terms of the Taylor coefficients $\{Q_n\}_{n\geq 1}$, we get
	\[
	\sum_{i=1}^{n}\sum_{\sigma\in S_{(i,n-i)}}\epsilon(\sigma)Q_{n-i+1}\left(Q_i(v_{\sigma(1)}\odot\cdots\odot v_{\sigma(i)})\odot v_{\sigma(i+1)}\odot\cdots\odot v_{\sigma(n)}\right)=0
	\]
	for each $n\geq 1$. In particular, the first Taylor coefficient $Q_1$ is a differential on $V$.
	\item A dgL[1]a is an $L_{\infty}[1]$-algebra $(V,Q)$ for which $Q_n=0$ whenever $n\geq 3$.
	\item Let $V$ and $W$ be graded vector spaces. A coalgebra morphism between the reduced symmetric coalgebras $(\overline{S}V,\overline{\Delta}_V)$ and $(\overline{S}W,\overline{\Delta}_W)$ is a degree zero graded linear map $F:\overline{S}V\rightarrow \overline{S}W$ satisfying $(F\otimes F)\circ \overline{\Delta}_V=\overline{\Delta}_W\circ F$. There is a linear isomorphism
	\[
	\text{Hom}(\overline{S}V,\overline{S}W)\longrightarrow\bigoplus_{n\geq 1}\text{Hom}^{0}(S^{n}V,W):F\mapsto \{F_n\}_{n\geq 1}.
	\]
	Here $F_n$ is called the $n$-th Taylor coefficient of $F$, which is defined by the composition
	\[
	S^{n}V\hookrightarrow \overline{S}V\overset{F}{\longrightarrow}\overline{S}W\overset{\text{pr}_{1}}{\longrightarrow}W.
	\]
	We can reconstruct the morphism $F$ out of its Taylor coefficients $\{F_n\}_{n\geq 1}$ via
	\begin{align*}
		&\hspace{0.3cm}F(v_1\odot\cdots\odot v_n)\nonumber\\
		&\hspace{0.7cm}=\sum_{p\geq 1}\sum_{\substack{k_1+\cdots+k_p=n\\k_i\geq 1}}\sum_{\sigma\in S_{(k_1,\ldots,k_p)}}\frac{\epsilon(\sigma)}{p!}F_{k_1}(v_{\sigma(1)}\odot\cdots\odot v_{\sigma(k_1)})\odot\cdots\nonumber\\[-2.5ex]
		&\hspace{7cm}\cdots\odot F_{k_p}(v_{\sigma(n-k_p+1)}\odot\cdots\odot v_{\sigma(n)}).
	\end{align*}
	\item A morphism between  $L_{\infty}[1]$-algebras $(V,Q_V)$ and $(W,Q_W)$ is a coalgebra morphism $F:\overline{S}V\rightarrow\overline{S}W$ such that $F\circ Q_V = Q_W\circ F$. This relation implies in particular that the first Taylor coefficient is a chain map $F_1:\big(V,(Q_V)_{1}\big)\rightarrow \big(W,(Q_W)_{1}\big)$.
	
	-We say that the $L_{\infty}[1]$-morphism $F:(V,Q_V)\rightarrow(W,Q_W)$ is a quasi-isomorphism if its first Taylor coefficient $F_1$ induces an isomorphism in cohomology. 
	
	-We say that the $L_{\infty}[1]$-morphism $F:(V,Q_V)\rightarrow(W,Q_W)$ is an isomorphism if it is invertible as a coalgebra morphism. The inverse $F^{-1}$ automatically intertwines the codifferentials $Q_{V}$ and $Q_{W}$, hence it is a morphism of $L_{\infty}[1]$-algebras.
	
	- An $L_{\infty}[1]$-morphism $F:(V,Q_V)\rightarrow(W,Q_W)$ is strict if $F_n$ vanishes for $n\geq 2$.
	
	\item Given an $L_{\infty}[1]$-algebra $(V,Q)$, the Maurer-Cartan series of an element $v\in V^{0}$ is 
	\[
	\sum_{n\geq 1}\frac{1}{n!}Q_{n}(v\odot\cdots\odot v).
	\]
	We say that $v\in V^{0}$ is a Maurer-Cartan element of $(V,Q)$ if its Maurer-Cartan series converges to zero. A morphism of $L_{\infty}[1]$-algebras $F:(V,Q_V)\rightarrow(W,Q_W)$ induces, modulo convergence issues, a map at the level of Maurer-Cartan elements given by
	\[
	MC(V,Q_V)\rightarrow MC(W,Q_W):v\mapsto \sum_{n\geq 1}\frac{1}{n!}F_{n}(v\odot\cdots\odot v).
	\]
\end{itemize}

	\end{document}